\documentclass[11pt,reqno]{amsart}

\usepackage{soul,color}
\usepackage{graphicx}%
\usepackage{multirow}%
\usepackage{amsmath,amssymb,amsfonts}%
\usepackage{amsthm}%
\usepackage{mathrsfs}%
\usepackage[title]{appendix}%
\usepackage{xcolor}%
\usepackage{textcomp}%
\usepackage{manyfoot}%
\usepackage{booktabs}%
\usepackage{longtable}
\usepackage{algorithm}%
\usepackage{algorithmicx}%
\usepackage{algpseudocode}%
\usepackage{listings}%
\usepackage{comment}%

\usepackage{tikz}%
\usepackage{enumerate}
\usepackage[shortlabels]{enumitem}

\usepackage{makecell}

\usepackage{amsmath,amssymb,mathtools}
\usepackage[margin=1.05in]{geometry}
\usepackage{microtype}
\usepackage[hidelinks,bookmarks=false,hypertexnames=false]{hyperref}
\hypersetup{pdftitle={Vogan's conjecture on the heights of K-types of principal series},pdfauthor={ZHAO Xuanchen}}
\allowdisplaybreaks[2]
\newtheorem{theorem}{Theorem}[subsection]
\newtheorem{conjecture}[theorem]{Conjecture}
\newtheorem{proposition}[theorem]{Proposition}
\newtheorem{lemma}[theorem]{Lemma}

\theoremstyle{definition}
\newtheorem{definition}[theorem]{Definition}
\newtheorem{remark}[theorem]{Remark}
\newcommand{\g}{\mathfrak g}
\newcommand{\kfr}{\mathfrak k}
\newcommand{\p}{\mathfrak p}
\newcommand{\hc}{\mathfrak h^c}
\newcommand{\tc}{\mathfrak t^c}
\newcommand{\ac}{\mathfrak a^c}
\newcommand{\afr}{\mathfrak a}
\newcommand{\Kh}{\widehat K}
\newcommand{\Mh}{\widehat M}

\newcommand{\C}{\mathcal C}
\newcommand{\D}{\mathcal D}
\newcommand{\E}{\mathcal E}
\newcommand{\R}{\mathbb R}
\newcommand{\Z}{\mathbb Z}

\newcommand{\SL}{\operatorname{SL}}
\newcommand{\SO}{\operatorname{SO}}
\newcommand{\SU}{\operatorname{SU}}
\newcommand{\Sp}{\operatorname{Sp}}
\newcommand{\U}{\operatorname{U}}

\newcommand{\tri}{\mathrm{tri}}
\newcommand{\sgn}{\mathrm{sgn}}

\newcommand{\Mfull}{M_{\mathrm{full}}}
\newcommand{\Mpos}{M_{\mathrm{pos}}}
\newcommand{\pair}[2]{\langle #1,#2\rangle}

\newtheorem*{thm*}{Theorem}
\newtheorem*{prop*}{Proposition}
\newtheorem*{sum*}{Summary}
\newtheorem*{com*}{Comment}
\newtheorem{thm}{Theorem}[subsection]

\newtheorem{rmk}[thm]{Remark}%
\newtheorem{nota}[thm]{Notation}%

\newcommand{\bhp}{\begin{proof}[Hint of proof]}
\newcommand{\ehp}{\end{proof}}

\newcommand{\mr}[1]{\mathrm{#1}}
\newcommand{\mf}[1]{\mathfrak{#1}}
\newcommand{\mb}[1]{\mathbb{#1}}
\newcommand{\mc}[1]{\mathcal{#1}}
\newcommand{\wh}{\widehat}
\newcommand{\wt}{\widetilde}
\newcommand{\vs}{\vspace{0.3cm}}

\title[Vogan's conjecture on heights of $K$-types]{Vogan's conjecture on the heights\\of $K$-types of principal series}
\author{ZHAO Xuanchen}
\date{December 22, 2026}
\begin{document}
\begin{abstract}
We prove David Vogan's conjecture on the heights that occur among the $K$-types of principal series representations. Our proof uses the restrictions to $M$ of the $K$-types in certain sets $F_\lambda$, which we call fibers.
\end{abstract}
\maketitle

\section{Introduction}\label{sec: introduction}

% Basic settings about G
Let $G$ be one of the following connected quasi-split real simple Lie groups.
\begin{gather}
\SL(n,\R),\qquad \SU(p,q)\ (|p-q|\leq 1),\qquad
\SO_0(p,q)\ (|p-q|\leq 2),\qquad \Sp(2n,\R),\\
E_{6(6)},\quad E_{6(2)},\quad E_{7(7)},\quad E_{8(8)},\quad F_{4(4)},\quad G_{2(2)}.
\end{gather}
For each exceptional group, the weight lattice of $K$ given in Section~\ref{subsec: defining D_0} determines the global form of the group.\par
Fix a Cartan involution $\theta$ of $G$ and let $K=G^\theta$ be the corresponding maximal compact subgroup. Write $\g_0=\kfr_0\oplus\p_0$ and $\g=\kfr\oplus\p$ for the real and complexified Cartan decompositions, respectively.\par Choose a maximal abelian subspace $\afr_0\subseteq\p_0$ with complexification $\afr$. Set $A=\exp(\afr_0)$ and $M=Z_K(A)$. Since $G$ is quasi-split, $M$ is abelian. Let $P=MAN$ be a minimal parabolic subgroup of $G$ with unipotent radical $N$. Let $W(\g,\afr)=N_K(\afr)/M$ be the Weyl group. Write $Z(G)$ for the center of $G$ and set $Z:=Z(G)\cap M$.

\vs

% Defining M-type, fine M-type and the action of W(g,a)
\begin{definition}\label{def: fine-M-type}
An \emph{$M$-type} is an isomorphism class of irreducible complex representations of $M$. Since $M$ is compact and abelian, every $M$-type is a character. 
A \emph{fine} $M$-type is an $M$-type that is trivial on the identity component $M^\circ$ of $M$.
Let
\[
\wh{M}:=\operatorname{Hom}(M,\mathbb C^\times);\quad\wh{M}_f:=\{\delta\in\wh{M}|\delta\text{ is fine}\}
\]
denote the group of $M$-types and its subgroup of fine $M$-types, respectively. The group operation is pointwise multiplication of characters.

\vs

The group $G$ acts on itself by conjugation. Restricting this action gives an action of every subgroup of $G$ on $G$.
In particular, $N_K(A)$ preserves $M=Z_K(A)$ under conjugation. This gives an action of $W(\g,\afr)$ on $M$ because $M$ acts trivially on itself.
The action of $W(\g,\afr)$ on $M$ induces an action of $W(\g,\afr)$ on $\wh{M}$ given by $(w\cdot\delta)(m)=\delta(w^{-1}\cdot m)$ for $\delta\in\wh{M},w\in W(\g,\afr)$ and $m\in M$.
Since the action of $W(\g,\afr)$ on $M$ preserves $M^\circ$, the subgroup $\wh{M}_f$ is invariant under $W(\g,\afr)$.
\end{definition}

\vs

% Introduce principal series
For $\delta\in\wh{M}$ and $\nu\in\afr^*$, let
\[
I(\delta,\nu):=\operatorname{Ind}_P^G(\delta\otimes e^\nu\otimes\mathbf{1}_N)
\]
denote the corresponding principal series representation of $G$. Here $e^\nu(\exp H)=e^{\nu(H)}$ for $H\in\afr_0$, and $\mathbf{1}_N$ is the trivial representation of $N$.
We consider only those principal series representations for which $\delta$ is a fine $M$-type.

\vs

% Restriction of a principal series to K
The compact picture of parabolic induction gives
\[
I(\delta,\nu)|_K\simeq\operatorname{Ind}_M^K\delta.
\]
In particular, the restriction of $I(\delta,\nu)$ to $K$ depends only on the $W(\g,\afr)$-orbit of $\delta$. More precisely,
\begin{equation*}
    \delta_1=w\cdot\delta_2\text{ for some }w\in W(\g,\afr)\Longrightarrow I(\delta_1,\nu_1)|_K\cong I(\delta_2,\nu_2)|_K.
\end{equation*}

\vs 

% Introduce K-type and height
We study the $K$-types that occur in $I(\delta,\nu)$.
A $K$-type is an isomorphism class of irreducible finite-dimensional complex representations of $K$. We denote the set of all $K$-types by $\Kh$.
To each $K$-type $\tau$ we associate a nonnegative integer $h(\tau)$ called its \emph{height} (see Definition~\ref{def: height}).
Height and dimension give different measures of the size of a $K$-type.
In computations using the software package \texttt{atlas} \cite{AvLTV20},
an upper bound on height is often imposed to restrict the set of
$K$-types under consideration (see, for example, \cite{DDY20,DD23}).

\vs

% Definition of occur
\begin{definition}\label{def: occurs-in}
    Let $C$ be a compact Lie group. Let $\pi$ be an irreducible representation of $C$ (a $C$-type) and let $\eta$ be any representation of $C$, both considered up to isomorphism. We say that $\pi$ \emph{occurs in} $\eta$ if
    \begin{equation*}
        \mr{Hom}_C(\pi,\eta)\neq\{0\}.
    \end{equation*}
    Here we take $C$ to be $K$, $M$, or $Z$.
\end{definition}

\vs

% Introduce Vogan's Conjecture
The following conjecture is attributed to David Vogan~\cite{V2}.
\begin{conjecture}\label{conj: Conjecture-0}
Let $\delta_1$ and $\delta_2$ be fine $M$-types, and let $\nu_1,\nu_2\in\afr^*$. If $\delta_1|_Z=\delta_2|_Z$, then
\[
\{h(\tau_1):\tau_1\in\wh{K}\text{ occurs in }I(\delta_1,\nu_1)|_K\}
=\{h(\tau_2):\tau_2\in\wh{K}\text{ occurs in }I(\delta_2,\nu_2)|_K\}.
\]
\end{conjecture}
We prove Conjecture~\ref{conj: Conjecture-0} in this paper.

% SU cases
\begin{rmk}
The conjecture is immediate for $G=\SU(n,n)$ and $G=\SU(n+1,n)$. 
In the first case, there are exactly two $W(\g,\afr)$-orbits of fine $M$-types. The characters in different orbits have distinct restrictions to $Z$.
In the second case, there is only one such orbit.
\end{rmk}

\vs

% Definition of M-support
\begin{definition}\label{def: M-support}
The \emph{$M$-support} of a $K$-type $\tau\in\Kh$ consists of all \emph{fine} $M$-types that occur in $\tau|_M$. Thus
\[
\wh{M}_f(\tau):=\{\delta\in\wh{M}_f:\delta\text{ occurs in }\tau|_M\}.
\]
For a set $S\subseteq\Kh$ of $K$-types, we define its $M$-support by
\[
\wh{M}_f(S):=\{\delta\in\wh{M}_f:\delta\text{ occurs in }\tau|_M\text{ for some }\tau\in S\}
=\bigcup_{\tau\in S}\wh{M}_f(\tau).
\]
\end{definition}

% M-support is W(g,a) invariant
\begin{rmk}
The $M$-support of a $K$-type, or of a set of $K$-types, is $W(\g,\afr)$-invariant.
\end{rmk}

\vs

% Definition of Z-character
\begin{definition}\label{def: Z-character}
Let $\wh{Z}$ be the character group of $Z$.
For a $K$-type $\tau$ and an $M$-type $\delta$, let $\chi(\tau)$ and $\chi(\delta)$ be the characters of $Z$ determined by $\tau|_Z$ and $\delta|_Z$, respectively. We call each of these the \emph{$Z$-character} of the corresponding type, $\tau$ or $\delta$.

For $S\subseteq\wh{K}$, put
\[
\chi(S)=\{\chi(\tau):\tau\in S\}.
\]
For $\chi\in\wh{Z}$, set
\[
\wh{M}_f^\chi=\{\delta\in\wh{M}_f:\chi(\delta)=\chi\},\quad\wh{K}^\chi=\{\tau\in\wh{K}:\chi(\tau)=\chi\}
\]
%We will use $\tri$ to refer to the trivial $Z$-character.
\end{definition}

% Definition of having full M-support
\begin{definition}\label{def: full M-support}
Let $S\subseteq\wh{K}$ be a set of $K$-types. We say that $S$ has \emph{full $M$-support} if
\[
\Mh_f(S)=\bigcup_{\chi\in\chi(S)}\wh{M}_f^\chi,
\]
or equivalently, if
\[
\Mh_f(S\cap\wh{K}^\chi)=\wh{M}_f^\chi,\quad\text{ for all $\chi\in\chi(S)$}.
\]
We say a $K$-type $\tau$ has full $M$-support if the singleton $\{\tau\}\subset\wh{K}$ has full $M$-support.
\end{definition}

% \wh{M}_f^\chi can be empty
\begin{remark}
    When $G$ is not split, $\wh{M}_f^\chi$ may be empty. For example, if $G=E_{6(2)}$, then $M/M^\circ\cong(\mathbb{Z}/2\mathbb{Z})^2$, whereas $Z\cong\mathbb{Z}/3\mathbb{Z}$ is contained in $M^\circ$. Thus every fine $M$-type is trivial on $Z$, and $\wh{M}_f^\chi=\emptyset$ for every nontrivial $\chi$.
\end{remark}

% Conjecture 1 implies Conjecture 0
For a fine $M$-type $\delta$ and a $K$-type $\tau$, Frobenius reciprocity and the compact picture give
\begin{equation*}
    \text{$\tau$ occurs in $I(\delta,\nu)|_K$ $\Longleftrightarrow$ $\delta\in\Mh_f(\tau)$}. 
\end{equation*}
Thus, to prove Conjecture~\ref{conj: Conjecture-0}, it suffices to prove the following conjecture.
\begin{conjecture}\label{conj: conjecture-1}
For every $h$, the set
\[
\wh{K}(h):=\{\tau\in\wh{K}:h(\tau)=h\}
\]
has full $M$-support.
\end{conjecture}

\vs

% The content of each section
We now outline the proof of Conjecture~\ref{conj: conjecture-1}.
\begin{itemize}
    \item In Section~\ref{sec: lambda_a and height}, we define the parameter $\lambda_a(\tau)$ and the height $h(\tau)$ for each $\tau\in\wh{K}$. The height $h(\tau)$ depends only on $\lambda_a(\tau)$.
    \item In Section~\ref{sec: a special set F of K-types}, we choose a subset $F$ of $\wh{K}$ and define subsets $F_\lambda\subseteq F$, called \emph{fibers}. We reduce Conjecture~\ref{conj: conjecture-1} to the following assertion.
    \begin{equation*}
        \text{Every fiber $F_\lambda$ has full $M$-support}.
    \end{equation*}
    \item In Section~\ref{sec: translation}, we define translations $T_\sigma:\wh{K}\to\wh{K}$ and give a sufficient condition for the following implication. If a set $S$ of $K$-types has full $M$-support, then its translate $T_\sigma S$ also has full $M$-support.
    We use these translations in different ways to prove that fibers have full $M$-support for classical and exceptional groups.
    \item For each classical group, we apply the result of Section~\ref{sec: translation} directly to fibers. In Section~\ref{sec: classical groups fiber reduction}, we give a finite list of fibers from which every fiber can be obtained by translation.
    The proof that each of these fibers has full $M$-support appears in Section~\ref{sec: classical groups full M-support}. It follows that every fiber has full $M$-support.
    \item For exceptional groups, we apply the result of Section~\ref{sec: translation} to individual $K$-types (singletons in $\wh{K}$) with full $M$-support.
    In Section~\ref{sec: exceptional groups}, we show that all but finitely many $K$-types in $F$ have full $M$-support. We list the $K$-types that fail this condition.
    A fiber can lack full $M$-support only if it contains a $K$-type without full $M$-support. Thus we need to check only the fibers containing a $K$-type on the list. Each such fiber has full $M$-support, which proves the conjecture.
\end{itemize}

\vs

\clearpage

%%%%%%%%%%%%%%%%%%%%%%%%%%%%%%%%%%%%%%%%%%%%%%%%%%%%%%%%%%%%%%%%%%%%%%%%%%%%%

\section{The parameter $\lambda_a$ and the height of a $K$-type}\label{sec: lambda_a and height}

% settings about fundamental Cartan
We first describe the space in which we work with roots, weights, and parameters such as $\lambda_a(\tau)$.
Fix a group $G$ as in Section~1.
Let
\[
\hc=(\hc\cap\kfr)\oplus(\hc\cap\p)=\tc\oplus\ac
\]
be a complexified fundamental $\theta$-stable Cartan subalgebra. 
Write $\Delta(\g,\hc)$ and $\Delta(\kfr,\tc)$ for the corresponding root systems.
Let $\mf{h}^c_\mb{R}$ be the real subspace of $\mf{h}^c$ on which all roots in $\Delta(\mf{g},\mf{h}^c)$ take real values. Then $\mf{t}^c_\mb{R}:=\mf{h}^c_\mb{R}\cap\mf{t}^c$ is the subspace on which all roots in $\Delta(\mf{k},\mf{t}^c)$ take real values.
We equip the real weight space $(\mf{h}^c_\mb{R})^*$ with an invariant inner product $\langle\cdot,\cdot\rangle$.
\emph{When needed, we identify $(\mf{t}^c_\mb{R})^*$ with the subspace of $(\mf{h}^c_\mb{R})^*$ consisting of linear forms that vanish on $\mf{a}^c_\mb{R}$.}
Let $W(\mf{g},\mf{h}^c)$ and $W(\mf{k},\mf{t}^c)$ be the corresponding Weyl groups.
For a root $\gamma$ in $\Delta(\mf{g},\mf{h}^c)$ or $\Delta(\mf{k},\mf{t}^c)$, we write $\gamma^\vee:=2\gamma/\langle\gamma,\gamma\rangle$ for its coroot.

% settings about Weyl chambers for K
We use Weyl chambers to define and compute $\lambda_a(\tau)$. In Section~3, we choose a chamber for each group and use it for most computations.
Throughout the paper, all Weyl chambers are closed.
Fix a $K$-dominant Weyl chamber $\C$ for $\Delta(\kfr,\tc)$. Write $\Delta^+(\C)$ for the set of positive roots, $\Pi(\C)$ for the set of simple roots, and $\Gamma(\C)$ for the set of fundamental weights.
Let $\rho(\C)$ be half the sum of the roots in $\Delta^+(\C)$, or equivalently, the sum of the weights in $\Gamma(\C)$.

If $\Gamma(\C)=\{\omega^K_1,\cdots,\omega^K_l\}$, then $\mr{Span}_\mb{Z}\{\omega^K_1,\cdots,\omega^K_l\}$ is the full weight lattice of $\Delta(\mf{k},\mf{t}^c)$.
Let $T\leq K$ be the Cartan subgroup corresponding to $\mf{t}^c$.
The differentials of the characters of $T$ form a sublattice of $\mr{Span}_\mb{Z}\{\omega^K_1,\cdots,\omega^K_l\}$. We denote this sublattice by $L$.
Since $K$ is connected, the map $\mu:\wh{K}\to L_\C:=L\cap\C$ that sends each $K$-type to its highest weight is a bijection.

Recall that $Z=Z(G)\cap M\leq T$. For a $Z$-character $\chi$, let $L^\chi$ be the set of differentials of characters of $T$ whose restriction to $Z$ is $\chi$. Then $L^\tri$ is a sublattice of $L$, and each $L^\chi$ is a coset of $L^\tri$. The map $\mu$ restricts to a bijection between $\wh{K}^\chi$ and $L^\chi_\C:=L^\chi\cap\C$.

%Denote the highest weight of $\tau\in\wh{K}$ by $\mu(\tau)$ more generally, for any set $S$ of $K$-types, let $\mu(S):=\{\mu(\tau)|\tau\in S\}$ be the set of highest weights.
%We regard a functional on $\tc$ as a functional on $\hc$ by extending it trivially on $\ac$.

% setting about Weyl chambers for G
For a Weyl chamber $\E$ for $\Delta(\mf{g},\mf{h}^c)$, we define $\Delta^+(\E)$, $\Pi(\E)$, $\Gamma(\E)$, and $\rho(\E)$ in the same way.

% definition of lambda-a
For a fixed group $G$, each $K$-type $\tau$ has a $\lambda_a$-parameter $\lambda_a(\tau)$. This parameter is associated with the standard module of $G$ in which $\tau$ is a lowest $K$-type.
For the relation between the $\lambda_a$-parameter and cohomological induction, see Vogan's book~\cite{V1}.
\begin{definition}\label{def: lambda-a}
For $\tau\in\Kh$, choose a Weyl chamber $\E$ for $\Delta(\g,\hc)$ that contains $\mu(\tau)+2\rho(\C)$. Define
\[
\lambda_a(\tau)=P_{\E}(\mu(\tau)+2\rho(\C)-\rho(\E)),
\]
where $P_{\E}$ denotes orthogonal projection onto $\E$.
Although $\mu(\tau)+2\rho(\C)$ may lie in several Weyl chambers, the parameter is independent of the choice of $\E$.
\end{definition}

% definition of height
For fixed $G$, we assign to each $K$-type $\tau$ a nonnegative integer $h(\tau)$ called the \emph{height} of $\tau$.
The following definition shows that $h(\tau)$ depends only on $\lambda_a(\tau)$. In particular, $K$-types with the same $\lambda_a$-parameter have the same height.
\begin{definition}\label{def: height}
Let $\gamma^\vee$ be the coroot of a root $\gamma$. We define the \emph{height} of $\tau\in\Kh$ by
\[
h(\tau)=\frac12\sum_{\gamma\in\Delta(\g,\hc)}\bigl|\pair{\gamma^\vee}{\lambda_a(\tau)}\bigr|.
\]
More generally, for $\lambda\in(\hc)^*$, we write
\[
h(\lambda)=\frac12\sum_{\gamma\in\Delta(\g,\hc)}\bigl|\pair{\gamma^\vee}{\lambda}\bigr|.
\]
\end{definition}

% ht is invariant under the action of Weyl group
\begin{rmk}
    Both the set of coroots $\Delta^\vee(\mf{g},\mf{h}^c):=\{\gamma^\vee|\gamma\in\Delta(\mf{g},\mf{h}^c)\}$ and the inner product $\langle\cdot,\cdot\rangle$ are invariant under $W(\mf{g},\mf{h}^c)$.
    Thus $h(w\cdot\lambda)=h(\lambda)$ for every $w\in W(\mf{g},\mf{h}^c)$.
    It follows that two $K$-types have the same height whenever their $\lambda_a$-parameters lie in the same $W(\mf{g},\mf{h}^c)$-orbit.
\end{rmk}

\vs

%%%%%%%%%%%%%%%%%%%%%%%%%%%%%%%%%%%%%%%%%

\subsection{Computing $\lambda_a$-parameters in $(\mf{t}^c_\mb{R})^*$}

% definitions about Weyl chambers for restricted root system
To study $K$-types, it is convenient to work in $(\mf{t}^c_\mb{R})^*$, the space of roots and weights for $K$.
We can compute $\lambda_a(\tau)$ entirely in $(\mf{t}^c_\mb{R})^*$
by using restricted roots.
The definition of $\lambda_a(\tau)$ above uses Weyl chambers for $\Delta(\mf{g},\mf{h}^c)$. We now give an equivalent definition using chambers for $\Delta(\mf{g},\mf{t}^c)$.
\begin{definition}\label{def: Weyl chamber for restricted roots}~
\begin{itemize}[leftmargin=*]
\item The set of restricted roots is
\[
\Delta(\g,\tc)=\{\gamma|_{\tc}:\gamma\in\Delta(\g,\hc)\}.
\]
This root system need not be reduced.
The set $\Delta(\g,\tc)$ lists each root once. We assign the multiplicity
\[
\mr{mult}(\alpha)=|\{\gamma\in\Delta(\g,\hc):\gamma|_{\tc}=\alpha\}|
\]
to each $\alpha\in\Delta(\g,\tc)$.

\item Just as $\Delta(\mf{g},\mf{h}^c)$ defines Weyl chambers in $(\mf{h}^c_\mb{R})^*$, so $\Delta(\mf{g},\mf{t}^c)$ defines Weyl chambers in $(\mf{t}^c_\mb{R})^*$.
Each Weyl chamber for $\Delta(\kfr,\tc)$ is a union of Weyl chambers for $\Delta(\g,\tc)$.

\item The bijection between chambers for $\Delta(\mf{g},\mf{t}^c)$ and $\theta$-stable chambers for $\Delta(\mf{g},\mf{h}^c)$ is given by
\begin{equation*}
    \E\mapsto\E\cap(\mf{t}^c_\mb{R})^*=\{v|_{\mf{t}^c_\mb{R}}|v\in\E\}.
\end{equation*}

\item For a chamber $\D$ for $\Delta(\mf{g},\mf{t}^c)$, let $\E$ be the corresponding $\theta$-stable chamber for $\Delta(\g,\hc)$. Thus $\D$ and $\E$ satisfy $\D=\E\cap(\mf{t}^c_\mb{R})^*$. Define
\begin{equation*}
\Delta^+(\D)=\{\alpha|_{\tc_\mb{R}}:\alpha\in\Delta^+(\E)\},
\quad\Pi(\D)=\{\alpha|_{\tc_\mb{R}}:\alpha\in\Pi(\E)\}.
\end{equation*}
Each root in $\Delta^+(\D)$ is a nonnegative integral linear combination of the roots in $\Pi(\D)$.

\item Since $\E$ is $\theta$-stable, the set $\Delta^+(\E)$ is also $\theta$-stable. Hence $\rho(\E)$ vanishes on $\mf{a}^c$. Set $\rho(\D):=\rho(\E)|_{\mf{t}^c_\mb{R}}$. Then $\rho(\D)=\rho(\E)$ if we view $\rho(\D)$ as an element of $(\mf{h}^c_\mb{R})^*$ by extending it by zero on $\mf{a}^c_\mb{R}$.

If $\gamma\in\Delta^+(\E)$, the stability of $\Delta^+(\E)$ under $\theta$ implies that $\gamma'\in\Delta^+(\E)$ whenever $\gamma'|_{\mf{t}^c_\mb{R}}=\gamma|_{\mf{t}^c_\mb{R}}$.
We can therefore compute $\rho(\D)$ by the formula
\begin{equation*}
\rho(\D)=\frac{1}{2}\sum_{\alpha\in\Delta^+(\D)}\mr{mult}(\alpha)\alpha.
\end{equation*}

\item Let $W(\mf{g},\mf{t}^c)$ be the group generated by the reflections $s_\alpha$ for $\alpha\in\Delta(\mf{g},\mf{t}^c)$.
Then
\[
W(\kfr,\tc)\leq W(\g,\tc)=W(\g,\hc)^\theta.
\]
Here $W(\mf{g},\mf{h}^c)^\theta$ is the subgroup of elements of $W(\mf{g},\mf{h}^c)$ that commute with $\theta$ on $\mf{h}^c$. The group $W(\mf{g},\mf{t}^c)$ acts simply transitively on the Weyl chambers for $\Delta(\mf{g},\mf{t}^c)$.
\end{itemize}
\end{definition}

% computation of \lambda_a can be done on t^c
We can now give an equivalent definition of $\lambda_a(\tau)$ in $(\tc_\mb{R})^*$. Recall that we view $(\mf{t}^c_\mb{R})^*$ as the subspace of $(\mf{h}^c_\mb{R})^*$ consisting of forms that vanish on $\mf{a}^c_\mb{R}$.
\begin{proposition}\label{prop: compute-lambda_a-on-t^c}
For $\tau\in\Kh$, let $\D$ be a chamber for $\Delta(\g,\tc)$ containing $\mu(\tau)+2\rho(\C)$. Then
\[
\lambda_a(\tau)=P_{\D}(\mu(\tau)+2\rho(\C)-\rho(\D)),
\]
where $P_{\D}$ denotes orthogonal projection onto $\D$.
If $\mu(\tau)+2\rho(\C)$ lies in several chambers for $\Delta(\g,\tc)$, the result is independent of the choice of $\D$.
\end{proposition}

\begin{proof}
Let $\E$ be the chamber for $\Delta(\mf{g},\mf{h}^c)$ corresponding to $\D$ in Definition~\ref{def: Weyl chamber for restricted roots}. Since $\mu(\tau)+2\rho(\C)\in\D=\E\cap(\mf{t}^c_\mb{R})^*$, we have $\mu(\tau)+2\rho(\C)\in\E$.

By Definition~\ref{def: Weyl chamber for restricted roots}, $\rho(\D)=\rho(\E)$ in $(\mf{h}^c_\mb{R})^*$. The vector $\mu(\tau)+2\rho(\C)-\rho(\D)=\mu(\tau)+2\rho(\C)-\rho(\E)\in(\mf{h}^c_\mb{R})^*$ vanishes on $\mf{a}^c_\mb{R}$ and hence lies in $(\mf{t}^c_\mb{R})^*$. Its nearest point in $\E$ therefore lies in $\D=\E\cap(\mf{t}^c_\mb{R})^*$. Thus its orthogonal projections onto $\E$ and $\D$ coincide, and the two definitions agree.
\end{proof}

For the general theory of $\lambda_a$-parameters, see \cite{V1} or
\cite{SRV98}. For an explicit computation of the $\lambda_a$-parameter
of a $K$-type in the case $G=U(p,q)$, see \cite{W24}.

\vs

%%%%%%%%%%%%%%%%%%%%%%%%%%%%%%%%%%%%%%%%%%%%%%%%%%%%%%%%%%%%%%%%%%%%%%%%%

\soulregister\ref7
\let\OriginalHL\hl
\protected\def\hl#1{\ifmmode\colorbox{yellow}{$\displaystyle #1$}\else\OriginalHL{#1}\fi}

\section{A reduced set $F$ of $K$-types}\label{sec: a special set F of K-types}

As outlined in Section~\ref{sec: introduction}, we choose a subset $F\subseteq\wh{K}$ and define fibers $F_\lambda\subseteq F$. We show that Conjecture~\ref{conj: conjecture-1} follows if every fiber $F_\lambda$ has full $M$-support.

% definition of F
For each group listed in Section~\ref{sec: introduction}, fix a dominant Weyl chamber $\C$ for $\Delta(\mf{k},\mf{t}^c)$. In Section~\ref{subsec: defining D_0} we choose a Weyl chamber $\D_0\subseteq\C$ for $\Delta(\mf{g},\mf{t}^c)$.
From now on, we write $\rho_K:=\rho(\C)$ and $\rho:=\rho(\D_0)$, as in Section~\ref{sec: lambda_a and height}. The chamber $\D_0$ determines the following set $F$ of $K$-types.
\begin{definition}\label{def: F}
$F=\{\tau\in\Kh:\mu(\tau)+2\rho_K\in\D_0\}$.
\end{definition}
\noindent The next proposition shows that whenever a height
and a $Z$-character occur together, they also occur together in $F$.
\begin{proposition}\label{prop: why can we reduce to F}
For every $\tau\in\Kh$, there exists $\tau'\in F$ such that
\[
h(\tau')=h(\tau),\qquad \chi(\tau')=\chi(\tau).
\]
Thus, if we write $F(h):=F\cap\wh{K}(h)$, then $\chi(F(h))=\chi(\Kh(h))$ for every $h$.
\end{proposition}
We prove Proposition~\ref{prop: why can we reduce to F} in Section~\ref{subsec: proof of prop Khat-to-F}.

\vs

% definition of fiber
We group the $K$-types in $F$ by their $\lambda_a$-parameters. We call the resulting sets \emph{fibers}.
\begin{definition}
    For $\lambda\in(\mf{t}^c_\mb{R})^*$, consider the set
    \begin{equation*}
        F_\lambda:=\{\tau\in F|\lambda_a(\tau)=\lambda\},
    \end{equation*}
    which we call the $\lambda$-\emph{fiber}.
    We have $F_\lambda=\varnothing$ if $\lambda\notin\D_0$, since $\lambda_a(\tau)\in\D_0$ for every $\tau\in F$.
\end{definition}
% Conjecture-1 to Conjecuture-2
\noindent The fibers give a sufficient condition for Conjecture~\ref{conj: conjecture-1}.
By Proposition~\ref{prop: why can we reduce to F}, we have $\chi(F(h))=\chi(\wh{K}(h))$. Hence
\begin{align*}
    F(h)\text{ has full $M$-support}&\Longrightarrow\wh{M}_f(\wh{K}(h))\supseteq\wh{M}_f(F(h))\supseteq\bigsqcup_{\chi\in\chi(F(h))}\wh{M}_f^\chi=\bigsqcup_{\chi\in\chi(\wh{K}(h))}\wh{M}_f^\chi\\
    &\Longrightarrow \wh{K}(h)\text{ has full $M$-support}.
\end{align*}

We also have
\[
F(h)=\bigsqcup_{h(\lambda)=h}F_\lambda,
\]
so $F(h)$ has full support if $F_\lambda$ has full $M$-support for every $\lambda$ with $h(\lambda)=h$.
Thus Conjecture~\ref{conj: conjecture-1} follows from the next conjecture.
\begin{conjecture}\label{conj: Conjecture-2}
For each $\lambda\in\D_0$, the fiber $F_\lambda$ has full $M$-support.
\end{conjecture}

\begin{rmk}
    Even for a fixed $K$-dominant chamber $\C$, several Weyl chambers for $\Delta(\mf{g},\mf{t}^c)$ may yield sets of $K$-types with the required property. One example is the set $F$ associated with $\D_0$.

    We expect such a chamber to contain $\mu(\tau)+2\rho_K$ for at least one lowest $K$-type $\tau$ of each principal series representation of $G$. In particular, it should contain $\rho_K$.
\end{rmk}

%For $\tau\in\Kh$, the weight $\mu(\tau)+2\rho_K$, and hence $\lambda_a(\tau)$, lies in a $(\g,\tc)$-chamber $\D\subseteq\C$. 
%Let $\D_0$ be the chamber specified in Section~\ref{subsec: defining D_0}.
%It determines a special set $F$ of $K$-types. Soon we will see that for in order to prove Conjecture \ref{conj: Conjecture-1} it suffices to consider only the $K$-types in $F$.

% prop: we can reduce to F

\vs

%%%%%%%%%%%%%%%%%%%%%%%%%%%%%%%%%%%%%%%%%%

\subsection{Choice of the chamber $\D_0$}\label{subsec: defining D_0}

We use the notation of Section~\ref{sec: lambda_a and height} and write
$\rho_K:=\rho(\C)$ and $\rho:=\rho(\D_0)$.
These half-sums determine $\C$ and $\D_0$, respectively. Indeed, we have
\[
\Delta^+(\D_0)=\{\alpha\in\Delta(\g,\tc):\langle\rho,\alpha\rangle>0\},
\qquad
\D_0=\{x:\langle x,\alpha\rangle\ge0\text{ for every }\alpha\in\Delta^+(\D_0)\}.
\]
Since $\rho$ is regular for $\Delta(\g,\tc)$, the chamber $\D_0$ is the unique restricted Weyl chamber for $\Delta(\g,\tc)$ that contains $\rho$.
The same construction with $\rho_K$ gives $\C$.

For each group in Section~\ref{sec: introduction}, we first describe $K$ and its dominant Weyl chamber $\C$. We list the root system $\Delta(\mf{k},\mf{t}^c)$, the simple roots $\Pi(\C)$, the fundamental weights $\Gamma(\C)$, and the half-sum of positive roots $\rho_K:=\rho(\C)$. We also give the actual weight lattice $L$ and the coset $L^\chi$ for each $\chi\in\wh{Z}$.
We then give the restricted root system $\Delta(\mf{g},\mf{t}^c)$ and specify the restricted Weyl chamber $\D_0$ by its simple roots $\Pi(\D_0)$ and the weighted half-sum of its positive roots $\rho:=\rho(\D_0)$.
We use the elements of $\Pi(\D_0)$ to label the vertices of the Dynkin diagram for $\Pi(\D_0)$.
For use in Lemma~\ref{lem: Ch3 Lemma 1}, we express the simple coroots for $\Pi(\C)$ in terms of those for $\Pi(\D_0)$.

\vs

\begin{definition}\label{def:chambers}
\leavevmode

\smallskip\noindent\textbf{(1)} $G=\SL(n,\R)$, $K\simeq\SO(n)$. Let $r:=\lfloor n/2\rfloor$.
\begin{itemize}
\item \textit{Even $n$.}\par\nobreak

\smallskip\noindent\textbf{Data for $K$ and $\C$.}
\[
\Delta(\kfr,\tc)=\{\pm e_i\pm e_j:1\le i<j\le r\}.
\]
For $r\ge2$, $\Pi(\C)$ consists of $\beta_i=e_i-e_{i+1}$ for $i=1,\cdots,r-1$ and $\beta_r=e_{r-1}+e_r$.
The fundamental weights in $\Gamma(\C)$ dual to the simple coroots $\beta_i^\vee$ are
\[
\omega_i^K=\sum_{j=1}^i e_j\quad(1\le i\le r-2),\quad
 \omega_{r-1}^K=\tfrac12\left(\sum_{j=1}^{r-1}e_j-e_r\right),\quad
 \omega_r^K=\tfrac12\sum_{j=1}^r e_j .
\]
Their sum is $\rho_K=(r-1,r-2,\ldots,1,0)$.

The characters of $T$ have integral coordinates in the $e_j$ basis. Thus we have
\[
 L=\left\{\sum_{i=1}^r a_i\omega_i^K:
 a_i\in\Z,\quad a_{r-1}+a_r\equiv0\pmod2\right\}.
\]

Here $Z=\{I,-I\}$ and $\wh Z=\{\tri,\sgn\}$. 
\[
 L^\tri=\left\{x\in L:\sum_{j=1}^r x_j\equiv0\pmod2\right\},
 \qquad L^\sgn=e_1+L^\tri.
\]

\smallskip\noindent\textbf{Data for the restricted root system and $\D_0$.}
\[
\Delta(\g,\tc)=\Delta(\kfr,\tc)\cup\{\pm2e_i:1\le i\le r\}.
\]
The roots in $\Delta(\kfr,\tc)$ have multiplicity two in $\Delta(\g,\tc)$. All other roots have multiplicity one.
$\Pi(\D_0)$ consists of $\alpha_i=e_i-e_{i+1}$ for $i=1,\cdots,r-1$ and $\alpha_r=2e_r$.
The weighted half-sum is $\rho=(2r-1,2r-3,\ldots,3,1)$.
\[
\begin{tikzpicture}[baseline=-.55ex,x=1.13cm,y=1cm,line width=.55pt,
  root/.style={circle,draw,fill=white,minimum size=6pt,inner sep=0pt}]
  \node[anchor=east] at (-.50,0) {$C_r$};
  \node[inner sep=0pt] at (2,0) {$\cdots$};
  \draw (0,0) -- (1,0);
  \draw (1,0) -- (1.76,0);
  \draw (2.24,0) -- (3,0);
  \draw (3,.045) -- (4,.045);
  \draw (3,-.045) -- (4,-.045);
  \draw (3.60,.14) -- (3.40,0) -- (3.60,-.14);
  \node[root,label=below:$\alpha_1$] at (0,0) {};
  \node[root,label=below:$\alpha_2$] at (1,0) {};
  \node[root,label=below:$\alpha_{r-1}$] at (3,0) {};
  \node[root,label=below:$\alpha_r$] at (4,0) {};
\end{tikzpicture}
\]\nopagebreak
The arrow points to the shorter root. \par\nobreak

\smallskip\noindent\textbf{Relations between simple coroots.}
\begin{align*}
\beta_i^\vee&=\alpha_i^\vee,\quad 1\le i\le r-1,\\
\beta_r^\vee&=\alpha_{r-1}^\vee+2\alpha_r^\vee.
\end{align*}

\item \textit{Odd $n$.}\par\nobreak

\smallskip\noindent\textbf{Data for $K$ and $\C$.}
\[
\Delta(\kfr,\tc)=\{\pm e_i\pm e_j:1\le i<j\le r\}
 \cup\{\pm e_i:1\le i\le r\}.
\]
$\Pi(\C)$ consists of
\begin{equation*}
    \beta_i=e_i-e_{i+1}~\text{for }i=1,\cdots,r-1;~\beta_r=e_r.
\end{equation*}
The fundamental weights in $\Gamma(\C)$ are
\[
 \omega_i^K=\sum_{j=1}^i e_j\quad(1\le i<r),\qquad
 \omega_r^K=\tfrac12\sum_{j=1}^r e_j.
\]
Their sum is $\rho_K=(r-\tfrac12,r-\tfrac32,\ldots,\tfrac12)$.

\[
 L=\left\{\sum_{i=1}^r a_i\omega_i^K:
 a_i\in\Z,\quad a_r\equiv0\pmod2\right\}.
\]
Here $Z=\{I\}$, $\wh Z=\{\tri\}$, and $L^\tri=L$.

\smallskip\noindent\textbf{Data for the restricted root system and $\D_0$.}
\[
\Delta(\g,\tc)=\Delta(\kfr,\tc)\cup\{\pm2e_i:1\le i\le r\}.
\]
Again, the compact roots have multiplicity two in $\Delta(\g,\tc)$. All other roots have multiplicity one.
$\Pi(\D_0)$ consists of
\begin{equation*}
    \alpha_i=e_i-e_{i+1}~\text{for }i=1,\cdots,r-1;~\alpha_r=e_r.\quad(\text{actually the same set as $\Pi(\C)$})
\end{equation*}
The weighted half-sum is $\rho=(2r,2r-2,\ldots,2)$.
\[
\begin{tikzpicture}[baseline=-.55ex,x=1.13cm,y=1cm,line width=.55pt,
  root/.style={circle,draw,fill=white,minimum size=6pt,inner sep=0pt}]
  \node[anchor=east] at (-.50,0) {$BC_r$};
  \node[inner sep=0pt] at (2,0) {$\cdots$};
  \draw (0,0) -- (1,0);
  \draw (1,0) -- (1.76,0);
  \draw (2.24,0) -- (3,0);
  \draw (3,.045) -- (4,.045);
  \draw (3,-.045) -- (4,-.045);
  \draw (3.40,.14) -- (3.60,0) -- (3.40,-.14);
  \node[root,label=below:$\alpha_1$] at (0,0) {};
  \node[root,label=below:$\alpha_2$] at (1,0) {};
  \node[root,label=below:$\alpha_{r-1}$] at (3,0) {};
  \node[root,label=below:$\alpha_r$] at (4,0) {};
  \draw (4,0) circle[radius=1.55pt];
\end{tikzpicture}
\]\nopagebreak
The double circle marks the simple root $\alpha_r$ for which
$2\alpha_r$ is also a root. \par\nobreak

\smallskip\noindent\textbf{Relations between simple coroots.}
\begin{align*}
\beta_i^\vee&=\alpha_i^\vee,\quad 1\le i\le r.
\end{align*}

\end{itemize}

\bigskip

% convention about blocks
\noindent\textit{Orthogonal groups.}
For $G=\SO_0(p,q)$, we have $K=\SO(p)\times\SO(q)$. Set $r=\lfloor p/2\rfloor$ and $s=\lfloor q/2\rfloor$.
A vector in $(\mf{t}^c_\mb{R})^*$ has coordinates
\[
(z_r^+,\cdots,z_1^+;z_s^-,\cdots,z_1^-).
\]
Let $e_i^+$ be the vector whose $z_i^+$ coordinate is 1 and whose other coordinates are 0. Define $e_j^-$ similarly.

\pagebreak[3]
\medskip\noindent\textbf{(2)} $G=\SO_0(n,n)$ or $G=\SO_0(n,n+2)$, where $n$ is even.\par\nobreak

\begin{samepage}
\smallskip\noindent\textbf{Data for $K$ and $\C$.}
\[
\Delta(\kfr,\tc)=\{\pm e_i^+\pm e_j^+:r\ge i>j\ge 1\}
\cup\{\pm e_i^-\pm e_j^-:s\ge i>j\ge 1\}.
\]
$\Pi(\C)$ consists of
\begin{align*}
    &\beta_i^+=e_i^+-e_{i-1}^+\text{ for }i=r,r-1,\cdots,2;\quad\beta^+_1=e_2^++e_1^+;\\
    &\beta_i^-=e_i^--e_{i-1}^-\text{ for }i=s,s-1,\cdots,2;\quad\beta^-_1=e_2^-+e_1^-.
\end{align*}
Write $\omega_i^{K,\pm}$ for the fundamental weight in $\Gamma(\C)$ corresponding to $\beta_i^\pm$.
Set $m=r$ for the $+$ part and $m=s$ for the $-$ part. For each part of rank $m\ge2$, we have
\[
 \omega_1^{K,\pm}=\tfrac12\sum_{j=1}^m e_j^\pm,\qquad
 \omega_2^{K,\pm}=\omega_1^{K,\pm}-e_1^\pm,\qquad
 \omega_i^{K,\pm}=\sum_{j=i}^m e_j^\pm\quad(3\le i\le m).
\]
The compact half-sum is
\[
\rho_K=\left(\frac p2-1,\frac p2-2,\cdots,\frac p2-r\Big|\frac q2-1,\frac q2-2,\cdots,\frac q2-s\right).
\]
\end{samepage}

Both parts must have integral coordinates. Hence
\[
 L=
 \left\{\sum_{i=1}^r a_i^+\omega_i^{K,+}+\sum_{i=1}^s a_i^-\omega_i^{K,-}:
 \begin{array}{l}
 a_i^\pm\in\Z,\\
 a_1^++a_2^+\equiv a_1^-+a_2^-\equiv0\pmod2
 \end{array}\right\}.
\]

Here $Z=\{(I_p,I_q),(-I_p,-I_q)\}$ and $\wh Z=\{\tri,\sgn\}$.
\[
 L^\tri=\left\{z\in L:\sum_{j=1}^r z_j^++\sum_{j=1}^s z_j^-\equiv0\pmod2\right\},
 \qquad L^\sgn=e_1^++L^\tri.
\]

\smallskip\noindent\textbf{Data for the restricted root system and $\D_0$.}
\[
\Delta(\g,\tc)=\Delta(\kfr,\tc)\cup\{\pm e_i^+\pm e_j^-:r\ge i\ge 1,~s\ge j\ge 1\}.
\]
Each restricted root has multiplicity one.
$\Pi(\D_0)$ consists of
\begin{align*}
    \alpha_1&=e_1^++e_1^-;\\
    \alpha_{2i}&=e_i^+-e_i^-\quad\text{ for }i=1,\cdots,r;\\
    \alpha_{2i+1}&=e_{i+1}^--e_i^+\quad\text{ for }i=1,\cdots,s-1.
\end{align*}
The weighted half-sum is $\rho=(2r-1,2r-3,\cdots,1|2s-2,2s-4,\cdots,0)$.
\[
\begin{tikzpicture}[baseline=-.55ex,x=1.13cm,y=1cm,line width=.55pt,
  root/.style={circle,draw,fill=white,minimum size=6pt,inner sep=0pt}]
  \node[anchor=east] at (-.50,0) {$D_{r+s}$};
  \node[inner sep=0pt] at (3,0) {$\cdots$};
  \draw (0,.46) -- (1,0);
  \draw (0,-.46) -- (1,0);
  \draw (1,0) -- (2,0);
  \draw (2,0) -- (2.76,0);
  \draw (3.24,0) -- (4,0);
  \node[root,label=left:$\alpha_1$] at (0,0.46) {};
  \node[root,label=left:$\alpha_2$] at (0,-0.46) {};
  \node[root,label=below:$\alpha_3$] at (1,0) {};
  \node[root,label=below:$\alpha_4$] at (2,0) {};
  \node[root,label=below:$\alpha_{r+s}$] at (4,0) {};
\end{tikzpicture}
\]\nopagebreak
\par\nobreak

\smallskip\noindent\textbf{Relations between simple coroots.}
\begin{align*}
    (\beta_i^+)^\vee&=\alpha_{2i-1}^\vee+\alpha_{2i}^\vee \qquad r\geq i\geq 2;&(\beta_1^+)^\vee&=\alpha_1^\vee+\alpha_2^\vee+\alpha_3^\vee+\alpha_4^\vee;\\
    (\beta_i^-)^\vee&=\alpha_{2i-2}^\vee+\alpha_{2i-1}^\vee \qquad s\geq i\geq 2;&(\beta_1^-)^\vee&=\alpha_1^\vee+\alpha_3^\vee.
\end{align*}
% don't forget to add the cases when n is small!!

\pagebreak[3]
\medskip\noindent\textbf{(3)} $G=\SO_0(n,n)$ or $G=\SO_0(n,n+2)$, where $n$ is odd.\par\nobreak

\smallskip\noindent\textbf{Data for $K$ and $\C$.}
\[
\begin{aligned}
\Delta(\kfr,\tc)&=\{\pm e_i^+\pm e_j^+:r\ge i>j\ge 1\}
\cup\{\pm e_i^-\pm e_j^-:s\ge i>j\ge 1\}\\
&\quad\cup\{\pm e_i^+:r\ge i\ge 1\}\cup\{\pm e_j^-:s\ge j\ge 1\}.
\end{aligned}
\]
$\Pi(\C)$ consists of
\begin{align*}
    &\beta_i^+=e_i^+-e_{i-1}^+\text{ for }i=r,r-1,\cdots,2;\quad\beta^+_1=e_1^+;\\
    &\beta_i^-=e_i^--e_{i-1}^-\text{ for }i=s,s-1,\cdots,1;\quad\beta^-_1=e_1^-.
\end{align*}
Set $m=r$ for the $+$ part and $m=s$ for the $-$ part. The fundamental weights in $\Gamma(\C)$ are
\[
 \omega_1^{K,\pm}=\tfrac12\sum_{j=1}^m e_j^\pm,\qquad
 \omega_i^{K,\pm}=\sum_{j=i}^m e_j^\pm\quad(2\le i\le m).
\]
The compact half-sum is
\[
\rho_K=\left(\frac p2-1,\frac p2-2,\cdots,\frac p2-r\Big|\frac q2-1,\frac q2-2,\cdots,\frac q2-s\right).
\]

Both parts must have integral coordinates. Thus
\[
 L=
 \left\{\sum_{i=1}^r a_i^+\omega_i^{K,+}+\sum_{i=1}^s a_i^-\omega_i^{K,-}:
 a_i^\pm\in\Z,\quad a_1^+\equiv a_1^-\equiv0\pmod2\right\}.
\]
Since both $p$ and $q$ are odd, $-I$ does not lie in $\SO_0(p,q)$.
Thus $Z=\{I\}$, $\wh Z=\{\tri\}$, and $L^\tri=L$.

\smallskip\noindent\textbf{Data for the restricted root system and $\D_0$.}
\[
\Delta(\g,\tc)=\Delta(\kfr,\tc)\cup\{\pm e_i^+\pm e_j^-:r\ge i\ge 1,~s\ge j\ge 1\}.
\]
The roots $\pm e_i^+$ and $\pm e_j^-$ have multiplicity two. All other restricted roots have multiplicity one.
$\Pi(\D_0)$ consists of
\begin{align*}
    \alpha_1&=e_1^-;\\
    \alpha_{2i}&=e_i^+-e_i^-\quad\text{ for }i=1,\cdots,r;\\
    \alpha_{2i+1}&=e_{i+1}^--e_i^+\quad\text{ for }i=1,\cdots,s-1.
\end{align*}
The weighted half-sum is $\rho=(2r,2r-2,\cdots,2|2s-1,2s-3,\cdots,1)$.
\[
\begin{tikzpicture}[baseline=-.55ex,x=1.13cm,y=1cm,line width=.55pt,
  root/.style={circle,draw,fill=white,minimum size=6pt,inner sep=0pt}]
  \node[anchor=east] at (-.50,0) {$B_{r+s}$};
  \node[inner sep=0pt] at (3,0) {$\cdots$};
  \draw (0,.045) -- (1,.045);
  \draw (0,-.045) -- (1,-.045);
  \draw (0.60,.14) -- (0.40,0) -- (0.60,-.14);
  \draw (1,0) -- (2,0);
  \draw (2,0) -- (2.76,0);
  \draw (3.24,0) -- (4,0);
  \node[root,label=below:$\alpha_1$] at (0,0) {};
  \node[root,label=below:$\alpha_2$] at (1,0) {};
  \node[root,label=below:$\alpha_3$] at (2,0) {};
  \node[root,label=below:$\alpha_{r+s}$] at (4,0) {};
\end{tikzpicture}
\]\par\nobreak

\smallskip\noindent\textbf{Relations between simple coroots.}
\begin{align*}
    (\beta_i^+)^\vee&=\alpha_{2i-1}^\vee+\alpha_{2i}^\vee \qquad r\geq i\geq 2;&(\beta_1^+)^\vee&=\alpha_1^\vee+2\alpha_2^\vee;\\
    (\beta_i^-)^\vee&=\alpha_{2i-2}^\vee+\alpha_{2i-1}^\vee \qquad s\geq i\geq 2;&(\beta_1^-)^\vee&=\alpha_1^\vee.
\end{align*}
% don't forget to add the cases when n is small!!

\pagebreak[3]
\medskip\noindent\textbf{(4)} $G=\SO_0(n+1,n)$ for even $n$ and $G=\SO_0(n,n+1)$ for odd $n$. Then $K\simeq\SO(n+1)\times\SO(n)$ or $\SO(n)\times\SO(n+1)$, respectively.\par\nobreak

\smallskip\noindent\textbf{Data for $K$ and $\C$.}
\[
\begin{aligned}
\Delta(\kfr,\tc)&=\{\pm e_i^+\pm e_j^+:r\ge i>j\ge 1\}
\cup\{\pm e_i^-\pm e_j^-:s\ge i>j\ge 1\}\\
&\quad\cup\{\pm e_i^+:r\ge i\ge 1\}.
\end{aligned}
\]
$\Pi(\C)$ consists of
\begin{align*}
    &\beta_i^+=e_i^+-e_{i-1}^+\text{ for }i=r,r-1,\cdots,2;\quad\beta^+_1=e_1^+;\\
    &\beta_i^-=e_i^--e_{i-1}^-\text{ for }i=s,s-1,\cdots,1;\quad\beta^-_1=e_2^-+e_1^-.
\end{align*}
Here $p$ is odd and $q$ is even. The fundamental weights in $\Gamma(\C)$ are
\[
\begin{aligned}
 \omega_1^{K,+}&=\tfrac12\sum_{j=1}^r e_j^+,&
 \omega_i^{K,+}&=\sum_{j=i}^r e_j^+\quad(2\le i\le r),\\
 \omega_1^{K,-}&=\tfrac12\sum_{j=1}^s e_j^-,&
 \omega_2^{K,-}&=\omega_1^{K,-}-e_1^-,\\
 &&\omega_i^{K,-}&=\sum_{j=i}^s e_j^-\quad(3\le i\le s).
\end{aligned}
\]
The compact half-sum is
\[
\rho_K=\left(\frac p2-1,\frac p2-2,\cdots,\frac p2-r\Big|\frac q2-1,\frac q2-2,\cdots,\frac q2-s\right).
\]

\[
 L=
 \left\{\sum_{i=1}^r a_i^+\omega_i^{K,+}+\sum_{i=1}^s a_i^-\omega_i^{K,-}:
 \begin{array}{l}
 a_i^\pm\in\Z,\\
 a_1^+\equiv a_1^-+a_2^-\equiv0\pmod2
 \end{array}\right\}.
\]
Here $Z=\{I\}$, $\wh Z=\{\tri\}$, and $L^\tri=L$.

\smallskip\noindent\textbf{Data for the restricted root system and $\D_0$.}
\[
\Delta(\g,\tc)=\Delta(\kfr,\tc)\cup\{\pm e_i^+\pm e_j^-:r\ge i\ge 1,~s\ge j\ge 1\}\cup\{\pm e_j^-:s\ge j\ge 1\}.
\]
Each restricted root has multiplicity one.
$\Pi(\D_0)$ consists of
\begin{align*}
    \alpha_1&=e_1^-;\\
    \alpha_{2i}&=e_i^+-e_i^-\quad\text{ for }i=1,\cdots,r;\\
    \alpha_{2i+1}&=e_{i+1}^--e_i^+\quad\text{ for }i=1,\cdots,s-1.
\end{align*}
The weighted half-sum is $\rho=(2r-\tfrac12,2r-\tfrac52,\cdots,\tfrac32|2s-\tfrac32,2s-\tfrac72,\cdots,\tfrac12)$.
\[
\begin{tikzpicture}[baseline=-.55ex,x=1.13cm,y=1cm,line width=.55pt,
  root/.style={circle,draw,fill=white,minimum size=6pt,inner sep=0pt}]
  \node[anchor=east] at (-.50,0) {$B_{r+s}$};
  \node[inner sep=0pt] at (3,0) {$\cdots$};
  \draw (0,.045) -- (1,.045);
  \draw (0,-.045) -- (1,-.045);
  \draw (0.60,.14) -- (0.40,0) -- (0.60,-.14);
  \draw (1,0) -- (2,0);
  \draw (2,0) -- (2.76,0);
  \draw (3.24,0) -- (4,0);
  \node[root,label=below:$\alpha_1$] at (0,0) {};
  \node[root,label=below:$\alpha_2$] at (1,0) {};
  \node[root,label=below:$\alpha_3$] at (2,0) {};
  \node[root,label=below:$\alpha_{r+s}$] at (4,0) {};
\end{tikzpicture}
\]\par\nobreak

\smallskip\noindent\textbf{Relations between simple coroots.}
\begin{align*}
    (\beta_i^+)^\vee&=\alpha_{2i-1}^\vee+\alpha_{2i}^\vee \qquad r\geq i\geq 2;&(\beta_1^+)^\vee&=\alpha_1^\vee+2\alpha_2^\vee;\\
    (\beta_i^-)^\vee&=\alpha_{2i-2}^\vee+\alpha_{2i-1}^\vee \qquad s\geq i\geq 2;&(\beta_1^-)^\vee&=\alpha_1^\vee+\alpha_2^\vee+\alpha_3^\vee.
\end{align*}
% don't forget to add the cases when n is small!!

\pagebreak[3]
\medskip\noindent\textbf{(5)} $G=\Sp(2n,\R)$, $K\simeq\U(n)$.\par\nobreak

\smallskip\noindent\textbf{Data for $K$ and $\C$.}
\[
\Delta(\kfr,\tc)=\{e_i-e_j:i\ne j\}.
\]
$\Pi(\C)$ consists of $\beta_i:=e_i-e_{i+1}$ for $i=1,\cdots,n-1$.
In the span of the compact roots, the fundamental weights in $\Gamma(\C)$ are
\[
 \omega_i^K=\sum_{j=1}^i e_j-\frac{i}{n}\sum_{j=1}^n e_j
 \qquad(1\le i<n).
\]
Their sum is
\begin{equation*}
    \rho_K=\left(\frac{n-1}{2},\frac{n-3}{2},\cdots,-\frac{n-3}{2},-\frac{n-1}{2}\right).
\end{equation*}
 
$L=\Z^n$. Here $Z=\{I,-I\}$ and $\wh Z=\{\tri,\sgn\}$. 
\[
 L^\tri=\left\{x\in L:a\equiv0\pmod2\right\},\qquad
 L^\sgn=\left\{x\in L:a\equiv1\pmod2\right\}=e_1+L^\tri,
\]
where $a$ is the sum of the coordinates of $x$.

\smallskip\noindent\textbf{Data for the restricted root system and $\D_0$.}
\[
\Delta(\g,\tc)=\{\pm e_i\pm e_j:i<j\}\cup\{\pm2e_i:1\le i\le n\}.
\]
All restricted roots have multiplicity one.
Let $r:=\lceil n/2\rceil$. $\Pi(\D_0)$ consists of $\alpha_1:=2(-1)^{n+1}e_{n-r+1}$ and 
\begin{align*}
    \alpha_i=
    \begin{cases}
        e_{\frac{n-i+2}{2}}+e_{\frac{n+i}{2}} & \text{when $n-i$ is even};\\
        -e_{\frac{n-i+3}{2}}-e_{\frac{n+i+1}{2}} & \text{when $n-i$ is odd},
    \end{cases}
\end{align*}
for $i=2,\dots,n$.
The weighted half-sum is
\begin{equation*}
    \rho=
    \begin{cases}
        (n,n-2,\cdots,4,2,-1,-3,\cdots,-(n-3),-(n-1)) & \text{ when $n$ is even;}\\
        (n,n-2,\cdots,3,1,-2,-4,\cdots,-(n-3),-(n-1)) & \text{ when $n$ is odd.}
    \end{cases}
\end{equation*}

\[
\begin{tikzpicture}[baseline=-.55ex,x=1.13cm,y=1cm,line width=.55pt,
  root/.style={circle,draw,fill=white,minimum size=6pt,inner sep=0pt}]
  \node[anchor=east] at (-.50,0) {$C_n$};
  \node[inner sep=0pt] at (3,0) {$\cdots$};
  \draw (0,.045) -- (1,.045);
  \draw (0,-.045) -- (1,-.045);
  \draw (0.40,.14) -- (0.60,0) -- (0.40,-.14);
  \draw (1,0) -- (2,0);
  \draw (2,0) -- (2.76,0);
  \draw (3.24,0) -- (4,0);
  \node[root,label=below:$\alpha_1$] at (0,0) {};
  \node[root,label=below:$\alpha_2$] at (1,0) {};
  \node[root,label=below:$\alpha_3$] at (2,0) {};
  \node[root,label=below:$\alpha_n$] at (4,0) {};
\end{tikzpicture}
\]\par\nobreak

\smallskip\noindent\textbf{Relations between simple coroots.}
\begin{equation*}
    \beta_i^\vee=
    \begin{cases}
        \alpha_{n-2i+1}^\vee+\alpha_{n-2i+2}^\vee & 1\leq i< r;\\
        2\alpha_1^\vee+\alpha_2^\vee & i=r<n;\\
        \alpha_{2i-n}^\vee+\alpha_{2i-n+1}^\vee & r< i\leq n-1.\\
    \end{cases}
\end{equation*}
% don't forget to add the cases when n is small!!

\pagebreak[3]
\medskip
\noindent\textit{Exceptional groups.}\par\nobreak
\medskip\noindent\textbf{(6)} $G=E_{6(2)}$, where $K$ is of type $A_5\times A_1$.\par\nobreak

\smallskip\noindent\textbf{Data for $K$ and $\C$.}
\[
\Delta(\kfr,\tc)=\{\pm(e_i-e_j):i\ne j,\ 1\le i,j\le6\}\cup\{\pm(e_7-e_8)\}.
\]
The elements of $\Pi(\C)$ are $\beta_i=e_i-e_{i+1}$ for $1\le i\le5$ and $\beta_6=e_7-e_8$.
The fundamental weights in $\Gamma(\C)$ are
\[
 \omega_i^K=\sum_{j=1}^i e_j-\frac{i}{6}\sum_{j=1}^6 e_j
 \quad(1\le i\le5),\qquad
 \omega_6^K=\tfrac12(e_7-e_8).
\]
Their sum is
\[
\rho_K=(\tfrac52,\tfrac32,\tfrac12,-\tfrac12,-\tfrac32,-\tfrac52;\tfrac12,-\tfrac12).
\]

For $K=(\SU(6)\times\SU(2))/\langle(-I_6,-I_2)\rangle$, 
\[
 L=\left\{\sum_{i=1}^6 a_i\omega_i^K:
 a_i\in\Z,\quad a_1+a_3+a_5+a_6\equiv0\pmod2\right\}.
\]

Taking $\zeta=e^{2\pi\mathrm i/3}$ and $z=[(\zeta I_6,I_2)]$, then
\[
 Z=\{1,z,z^2\},\qquad \wh Z=\{\tri,\chi,\chi^2\},\qquad \chi(z)=\zeta.
\]
For $j=0,1,2$,
\[
 L^{\chi^j}=\left\{\sum_{i=1}^6 a_i\omega_i^K\in L:
 a_1+2a_2+a_4+2a_5\equiv j\pmod3\right\}.
\]
\[
 L^\chi=(\omega_1^K+\omega_6^K)+L^\tri,\qquad
 L^{\chi^2}=\omega_2^K+L^\tri.
\]

\smallskip\noindent\textbf{Data for the restricted root system and $\D_0$.}
\[
\Delta(\g,\tc)=\Delta(\kfr,\tc)\cup\left\{\frac12\sum_{i=1}^8\epsilon_i e_i:\epsilon_i=\pm1,\ \sum_{i=1}^6\epsilon_i=0,\ \sum_{i=7}^8\epsilon_i=0\right\}.
\]
In the following list of elements of $\Pi(\D_0)$, each sign represents $+1$ or $-1$.
\begin{align*}
\alpha_1&=\tfrac12(+,+,-,-,-,+,-,+), & \alpha_2&=\tfrac12(-,+,+,-,-,+,+,-),\\
\alpha_3&=\tfrac12(-,+,-,+,+,-,+,-), & \alpha_4&=\tfrac12(+,-,+,-,+,-,-,+),\\
\alpha_5&=\tfrac12(+,-,-,+,-,+,+,-), & \alpha_6&=\tfrac12(-,+,+,+,-,-,-,+).
\end{align*}
The weighted half-sum is $\rho=(5,3,1,-1,-3,-5;2,-2)$.
\[
\begin{tikzpicture}[baseline=-.55ex,x=1.13cm,y=1cm,line width=.55pt,
  root/.style={circle,draw,fill=white,minimum size=6pt,inner sep=0pt}]
  \node[anchor=east] at (-.50,0) {$E_6$};
  \draw (2,0) -- (2,.75);
  \draw (0,0) -- (1,0);
  \draw (1,0) -- (2,0);
  \draw (2,0) -- (3,0);
  \draw (3,0) -- (4,0);
  \node[root,label=right:$\alpha_2$] at (2,0.75) {};
  \node[root,label=below:$\alpha_1$] at (0,0) {};
  \node[root,label=below:$\alpha_3$] at (1,0) {};
  \node[root,label=below:$\alpha_4$] at (2,0) {};
  \node[root,label=below:$\alpha_5$] at (3,0) {};
  \node[root,label=below:$\alpha_6$] at (4,0) {};
\end{tikzpicture}
\]\par\nobreak

\smallskip\noindent\textbf{Relations between simple coroots.}
\begin{align*}
\beta_1^\vee&=\alpha_4^\vee+\alpha_5^\vee,& \beta_2^\vee&=\alpha_1^\vee+\alpha_3^\vee,\\
\beta_3^\vee&=\alpha_2^\vee+\alpha_4^\vee,& \beta_4^\vee&=\alpha_5^\vee+\alpha_6^\vee,\\
\beta_5^\vee&=\alpha_3^\vee+\alpha_4^\vee,& \beta_6^\vee&=\alpha_2^\vee+\alpha_3^\vee+\alpha_4^\vee+\alpha_5^\vee.
\end{align*}

\pagebreak[3]
\medskip\noindent\textbf{(7)} $G=E_{6(6)}$, where $K$ is of type $C_4$.\par\nobreak

\smallskip\noindent\textbf{Data for $K$ and $\C$.}
\[
\Delta(\kfr,\tc)=\{\pm e_i\pm e_j\ne0:1\le i,j\le4\}.
\]
The elements of $\Pi(\C)$ are
\[
\beta_i=e_i-e_{i+1}\quad(1\le i\le3),\qquad \beta_4=2e_4.
\]
The fundamental weights in $\Gamma(\C)$ for the compact system of type $C_4$ are
\[
 \omega_i^K=\sum_{j=1}^i e_j\qquad(1\le i\le4).
\]
Their sum is
\[
\rho_K=(4,3,2,1).
\]

For $K=\Sp(4)/\{I,-I\}$, 
\[
 L=\left\{\sum_{i=1}^4 a_i\omega_i^K:
 a_i\in\Z,\quad a_1+a_3\equiv0\pmod2\right\}.
\]
Here $Z=\{1\}$, $\wh Z=\{\tri\}$, and $L^\tri=L$.

\smallskip\noindent\textbf{Data for the restricted root system and $\D_0$.}
\begin{align*}
\Delta(\g,\tc)&=\{\pm e_i\pm e_j:i\ne j,\ 1\le i,j\le4\}\cup\{\pm2e_k:1\le k\le4\}\\
&\quad\cup\left\{\sum_{i=1}^4\epsilon_i e_i:\epsilon_i=\pm1\right\}.
\end{align*}
The roots $\pm e_i\pm e_j$ with $i\ne j$ have multiplicity two in $\Delta(\g,\tc)$. All other roots have multiplicity one.
The elements of $\Pi(\D_0)$ are
\begin{align*}
\alpha_1&=e_2-e_3, & \alpha_2&=-e_1+e_2+e_3+e_4,\\
\alpha_3&=e_3-e_4, & \alpha_4&=e_1-e_2-e_3+e_4.
\end{align*}
The weighted half-sum is
\[
\rho=2\rho_K+2e_1=(10,6,4,2).
\]\nopagebreak
\[
\begin{tikzpicture}[baseline=-.55ex,x=1.13cm,y=1cm,line width=.55pt,
  root/.style={circle,draw,fill=white,minimum size=6pt,inner sep=0pt}]
  \node[anchor=east] at (-.50,0) {$F_4$};
  \draw (0,0) -- (1,0);
  \draw (1,.045) -- (2,.045);
  \draw (1,-.045) -- (2,-.045);
  \draw (1.60,.14) -- (1.40,0) -- (1.60,-.14);
  \draw (2,0) -- (3,0);
  \node[root,label=below:$\alpha_1$] at (0,0) {};
  \node[root,label=below:$\alpha_3$] at (1,0) {};
  \node[root,label=below:$\alpha_4$] at (2,0) {};
  \node[root,label=below:$\alpha_2$] at (3,0) {};
\end{tikzpicture}
\]\par\nobreak

\smallskip\noindent\textbf{Relations between simple coroots.}
\begin{align*}
\beta_1^\vee&=\alpha_3^\vee+2\alpha_4^\vee,&
\beta_2^\vee&=\alpha_1^\vee,\\
\beta_3^\vee&=\alpha_3^\vee,&
\beta_4^\vee&=\alpha_2^\vee+\alpha_4^\vee.
\end{align*}

\pagebreak[3]
\medskip\noindent\textbf{(8)} $G=E_{7(7)}$, where $K$ is of type $A_7$.\par\nobreak

\begin{samepage}
\smallskip\noindent\textbf{Data for $K$ and $\C$.}
\[
\Delta(\kfr,\tc)=\{\pm(e_i-e_j):i\ne j,\ 1\le i,j\le8\}.
\]
The elements of $\Pi(\C)$ are $\beta_i=e_i-e_{i+1}$ for $1\le i\le7$.
The fundamental weights in $\Gamma(\C)$ are
\[
 \omega_i^K=\sum_{j=1}^i e_j-\frac{i}{8}\sum_{j=1}^8 e_j
 \qquad(1\le i\le7).
\]
Here $\omega_1^K\in\Gamma(\C)$ corresponds to $\beta_1\in\Pi(\C)$, and $\rho_K=(\tfrac72,\tfrac52,\tfrac32,\tfrac12,-\tfrac12,-\tfrac32; -\tfrac52,-\tfrac72)$.

For $K=\SU(8)/\{I_8,-I_8\}$, 
\[
 L=\left\{\sum_{i=1}^7 a_i\omega_i^K:
 a_i\in\Z,\quad a_1+a_3+a_5+a_7\equiv0\pmod2\right\}.
\]
\end{samepage}

Here $Z=\{1,[\mathrm i I_8]\}$ (modulo $\{I_8,-I_8\}$) and $\wh Z=\{\tri,\sgn\}$. For weights in this lattice, we have
\[
 \chi(\tau)=
 \begin{cases}
 \tri & \text{if }\sum_{i=1}^7 i a_i\equiv0\pmod4,\\
 \sgn & \text{if }\sum_{i=1}^7 i a_i\equiv2\pmod4
 \end{cases}
 \qquad\left(\mu(\tau)=\sum_{i=1}^7 a_i\omega_i^K\right).
\]
The first congruence defines $L^\tri$ in $L$, and the second defines $L^\sgn=\omega_2^K+L^\tri$.

\smallskip\noindent\textbf{Data for the restricted root system and $\D_0$.}
\[
\Delta(\g,\tc)=\Delta(\kfr,\tc)\cup\left\{\frac12\sum_{i=1}^8\epsilon_i e_i:\epsilon_i=\pm1,\ \sum_{i=1}^8\epsilon_i=0\right\}.
\]
The elements of $\Pi(\D_0)$ are
\begin{align*}
\alpha_1&=\tfrac12(-,+,+,+,-,-,-,+), & \alpha_2&=\tfrac12(+,-,-,+,+,-,-,+),\\
\alpha_3&=\tfrac12(+,-,-,+,-,+,+,-), & \alpha_4&=\tfrac12(-,+,+,-,+,-,+,-),\\
\alpha_5&=\tfrac12(+,-,+,-,-,+,-,+), & \alpha_6&=\tfrac12(-,+,-,+,+,+,-,-),\\
\alpha_7&=\tfrac12(+,+,-,-,-,-,+,+).
\end{align*}
The weighted half-sum is
\begin{align*}
\rho=2\rho_K+2\omega_1^K&=(7,5,3,1,-1,-3,-5,-7)+\tfrac28(7,-1,-1,-1,-1,-1,-1,-1)\\
&=\tfrac14(35,19,11,3,-5,-13,-21,-29).
\end{align*}\nopagebreak
\[
\begin{tikzpicture}[baseline=-.55ex,x=1.13cm,y=1cm,line width=.55pt,
  root/.style={circle,draw,fill=white,minimum size=6pt,inner sep=0pt}]
  \node[anchor=east] at (-.50,0) {$E_7$};
  \draw (2,0) -- (2,.75);
  \draw (0,0) -- (1,0);
  \draw (1,0) -- (2,0);
  \draw (2,0) -- (3,0);
  \draw (3,0) -- (4,0);
  \draw (4,0) -- (5,0);
  \node[root,label=right:$\alpha_2$] at (2,0.75) {};
  \node[root,label=below:$\alpha_1$] at (0,0) {};
  \node[root,label=below:$\alpha_3$] at (1,0) {};
  \node[root,label=below:$\alpha_4$] at (2,0) {};
  \node[root,label=below:$\alpha_5$] at (3,0) {};
  \node[root,label=below:$\alpha_6$] at (4,0) {};
  \node[root,label=below:$\alpha_7$] at (5,0) {};
\end{tikzpicture}
\]\par\nobreak

\smallskip\noindent\textbf{Relations between simple coroots.}
\begin{align*}
\beta_1^\vee&=\alpha_2^\vee+\alpha_3^\vee+\alpha_4^\vee+\alpha_5^\vee,& 
\beta_2^\vee&=\alpha_6^\vee+\alpha_7^\vee,\\
\beta_3^\vee&=\alpha_4^\vee+\alpha_5^\vee,& 
\beta_4^\vee&=\alpha_1^\vee+\alpha_3^\vee,\\
\beta_5^\vee&=\alpha_2^\vee+\alpha_4^\vee,& 
\beta_6^\vee&=\alpha_5^\vee+\alpha_6^\vee,\\
\beta_7^\vee&=\alpha_3^\vee+\alpha_4^\vee.
\end{align*}

\pagebreak[3]
\medskip\noindent\textbf{(9)} $G=E_{8(8)}$, where $K$ is of type $D_8$.\par\nobreak

\smallskip\noindent\textbf{Data for $K$ and $\C$.}
\[
\Delta(\kfr,\tc)=\{\pm e_i\pm e_j:i\ne j,\ 1\le i,j\le8\}.
\]
The elements of $\Pi(\C)$ are $\beta_i=e_i-e_{i+1}$ for $1\le i\le7$ and $\beta_8=e_7+e_8$.
For the compact system of type $D_8$, the fundamental weights in $\Gamma(\C)$ are
\[
 \omega_i^K=\sum_{j=1}^i e_j\quad(1\le i\le6),\qquad
 \omega_7^K=\tfrac12\sum_{j=1}^8 e_j-e_8,\qquad
 \omega_8^K=\tfrac12\sum_{j=1}^8 e_j .
\]
Here $\omega_1^K\in\Gamma(\C)$ corresponds to $\beta_1\in\Pi(\C)$.
The compact half-sum is $\rho_K=(7,6,5,4,3,2,1,0)$.

\[
 L=\left\{\sum_{i=1}^8 a_i\omega_i^K:
 a_i\in\Z,\quad a_1+a_3+a_5+a_7\equiv0\pmod2\right\}.
\]
Here $Z=\{1\}$, $\wh Z=\{\tri\}$, and $L^\tri=L$.

\smallskip\noindent\textbf{Data for the restricted root system and $\D_0$.}
\[
\Delta(\g,\tc)=\Delta(\kfr,\tc)\cup\left\{\frac12\sum_{i=1}^8\epsilon_i e_i:\epsilon_i=\pm1,\ \prod_{i=1}^8\epsilon_i=1\right\}.
\]
The elements of $\Pi(\D_0)$ are
\begin{align*}
\alpha_1&=\tfrac12(-,+,+,+,-,-,-,+), & \alpha_2&=\tfrac12(+,-,-,+,+,-,-,+),\\
\alpha_3&=\tfrac12(+,-,-,+,-,+,+,-), & \alpha_4&=\tfrac12(-,+,+,-,+,-,+,-),\\
\alpha_5&=\tfrac12(+,-,+,-,-,+,-,+), & \alpha_6&=\tfrac12(-,+,-,+,+,+,-,-),\\
\alpha_7&=\tfrac12(+,+,-,-,-,-,+,+), & \alpha_8&=\tfrac12(-,-,+,+,+,+,+,+).
\end{align*}
The weighted half-sum for the restricted chamber is
\begin{align*}
\rho&=2\rho_K+2\omega_1^K\\
&=2(7,6,5,4,3,2,1,0)+2(1,0,0,0,0,0,0,0)\\
&=(16,12,10,8,6,4,2,0).
\end{align*}\nopagebreak
\[
\begin{tikzpicture}[baseline=-.55ex,x=1.13cm,y=1cm,line width=.55pt,
  root/.style={circle,draw,fill=white,minimum size=6pt,inner sep=0pt}]
  \node[anchor=east] at (-.50,0) {$E_8$};
  \draw (2,0) -- (2,.75);
  \draw (0,0) -- (1,0);
  \draw (1,0) -- (2,0);
  \draw (2,0) -- (3,0);
  \draw (3,0) -- (4,0);
  \draw (4,0) -- (5,0);
  \draw (5,0) -- (6,0);
  \node[root,label=right:$\alpha_2$] at (2,0.75) {};
  \node[root,label=below:$\alpha_1$] at (0,0) {};
  \node[root,label=below:$\alpha_3$] at (1,0) {};
  \node[root,label=below:$\alpha_4$] at (2,0) {};
  \node[root,label=below:$\alpha_5$] at (3,0) {};
  \node[root,label=below:$\alpha_6$] at (4,0) {};
  \node[root,label=below:$\alpha_7$] at (5,0) {};
  \node[root,label=below:$\alpha_8$] at (6,0) {};
\end{tikzpicture}
\]\par\nobreak

\smallskip\noindent\textbf{Relations between simple coroots.}
\begin{align*}
\beta_1^\vee&=\alpha_2^\vee+\alpha_3^\vee+\alpha_4^\vee+\alpha_5^\vee,& 
\beta_2^\vee&=\alpha_6^\vee+\alpha_7^\vee,\\
\beta_3^\vee&=\alpha_4^\vee+\alpha_5^\vee,& 
\beta_4^\vee&=\alpha_1^\vee+\alpha_3^\vee,\\
\beta_5^\vee&=\alpha_2^\vee+\alpha_4^\vee,& 
\beta_6^\vee&=\alpha_5^\vee+\alpha_6^\vee,\\
\beta_7^\vee&=\alpha_3^\vee+\alpha_4^\vee,& 
\beta_8^\vee&=\alpha_7^\vee+\alpha_8^\vee.
\end{align*}

\pagebreak[3]
\medskip\noindent\textbf{(10)} $G=F_{4(4)}$, where $K$ is of type $C_3\times A_1$.\par\nobreak

\smallskip\noindent\textbf{Data for $K$ and $\C$.}
\[
\Delta(\kfr,\tc)=\{\pm e_i\pm e_j\ne0:1\le i,j\le3\}\cup\{\pm2e_4\}.
\]
The elements of $\Pi(\C)$ are
\[
\beta_1=e_1-e_2,\quad \beta_2=e_2-e_3,\quad \beta_3=2e_3,\quad \beta_4=2e_4.
\]
The fundamental weights in $\Gamma(\C)$ are
\[
 \omega_i^K=\sum_{j=1}^i e_j\quad(1\le i\le3),\qquad \omega_4^K=e_4 .
\]
Their sum is
\[
\rho_K=(3,2,1;1).
\]

For $K=(\Sp(3)\times\Sp(1))/\langle(-I,-I)\rangle$, 
\[
 L=\left\{\sum_{i=1}^4 a_i\omega_i^K:
 a_i\in\Z,\quad a_1+a_3+a_4\equiv0\pmod2\right\}.
\]
Here $Z=\{1\}$, $\wh Z=\{\tri\}$, and $L^\tri=L$.

\smallskip\noindent\textbf{Data for the restricted root system and $\D_0$.}
\[
\Delta(\g,\tc)=\{\pm e_i\pm e_j\ne0:1\le i,j\le4\}\cup\left\{\sum_{i=1}^4\epsilon_i e_i:\epsilon_i=\pm1\right\}.
\]
The elements of $\Pi(\D_0)$ are
\begin{align*}
\alpha_1&=-e_1+e_2+e_3+e_4, & \alpha_2&=e_1-e_2+e_3-e_4,\\
\alpha_3&=-e_3+e_4, & \alpha_4&=e_2-e_4.
\end{align*}
The weighted half-sum is
\[
\rho=2\rho_K+e_1+e_4=(7,4,2,3).
\]\nopagebreak
\[
\begin{tikzpicture}[baseline=-.55ex,x=1.13cm,y=1cm,line width=.55pt,
  root/.style={circle,draw,fill=white,minimum size=6pt,inner sep=0pt}]
  \node[anchor=east] at (-.50,0) {$F_4$};
  \draw (0,0) -- (1,0);
  \draw (1,.045) -- (2,.045);
  \draw (1,-.045) -- (2,-.045);
  \draw (1.40,.14) -- (1.60,0) -- (1.40,-.14);
  \draw (2,0) -- (3,0);
  \node[root,label=below:$\alpha_1$] at (0,0) {};
  \node[root,label=below:$\alpha_2$] at (1,0) {};
  \node[root,label=below:$\alpha_3$] at (2,0) {};
  \node[root,label=below:$\alpha_4$] at (3,0) {};
\end{tikzpicture}
\]\par\nobreak

\smallskip\noindent\textbf{Relations between simple coroots.}
\begin{align*}
\beta_1^\vee&=2\alpha_2^\vee+\alpha_3^\vee,& 
\beta_2^\vee&=\alpha_3^\vee+\alpha_4^\vee,\\
\beta_3^\vee&=\alpha_1^\vee+\alpha_2^\vee,& 
\beta_4^\vee&=\alpha_1^\vee+\alpha_2^\vee+\alpha_3^\vee.
\end{align*}

\pagebreak[3]
\medskip\noindent\textbf{(11)} $G=G_{2(2)}$, where $K$ is of type $A_1\times A_1$. Take orthogonal coordinate vectors $e_s,e_l$ with $\lVert e_l\rVert^2=3\lVert e_s\rVert^2$.\par\nobreak

\begin{samepage}
\smallskip\noindent\textbf{Data for $K$ and $\C$.}
\[
\Delta(\kfr,\tc)=\{\pm2e_s,\pm2e_l\}.
\]
The elements of $\Pi(\C)$ are
\[
\beta_s=2e_s,\quad \beta_l=2e_l.
\]
With the ordering $\beta_1=\beta_s$, $\beta_2=\beta_l$, the fundamental
weights in $\Gamma(\C)$ are
\[
 \omega_1^K=e_s,\qquad \omega_2^K=e_l .
\]
Their sum is $\rho_K=e_s+e_l$.\par\nobreak

For $K=(\SU(2)\times\SU(2))/\langle(-I,-I)\rangle$, 
\[
 L=\left\{a_1\omega_1^K+a_2\omega_2^K:
 a_1,a_2\in\Z,\quad a_1+a_2\equiv0\pmod2\right\}.
\]
Here $Z=\{1\}$, $\wh Z=\{\tri\}$, and $L^\tri=L$.\par\nobreak

\smallskip\noindent\textbf{Data for the restricted root system and $\D_0$.}
\[
\Delta(\g,\tc)=\{\pm2e_s,\pm2e_l\}\cup\{\pm e_s\pm e_l\}\cup\{\pm3e_s\pm e_l\}.
\]
The elements of $\Pi(\D_0)$ are
\[
\alpha_1=-e_s+e_l,\quad \alpha_2=3e_s-e_l.
\]
The weighted half-sum is $\rho=2\rho_K+2e_s=4e_s+2e_l$.
\[
\begin{tikzpicture}[baseline=-.55ex,x=1.13cm,y=1cm,line width=.55pt,
  root/.style={circle,draw,fill=white,minimum size=6pt,inner sep=0pt}]
  \node[anchor=east] at (-.50,0) {$G_2$};
  \draw (0,.070) -- (1,.070);
  \draw (0,0) -- (1,0);
  \draw (0,-.070) -- (1,-.070);
  \draw (0.60,.14) -- (0.40,0) -- (0.60,-.14);
  \node[root,label=below:$\alpha_1$] at (0,0) {};
  \node[root,label=below:$\alpha_2$] at (1,0) {};
\end{tikzpicture}
\]\par\nobreak

\smallskip\noindent\textbf{Relations between simple coroots.}
\[
\beta_s^\vee=\alpha_1^\vee+3\alpha_2^\vee,\qquad 
\beta_l^\vee=\alpha_1^\vee+\alpha_2^\vee.
\]

\end{samepage}

\end{definition}

\vs

%%%%%%%%%%%%%%%%%%%%%%%%%%%%%%%%%%%%%%%%%%%%%%%%%%%%%%%%%%%%%%

\subsection{Proof of Proposition \ref{prop: why can we reduce to F}}\label{subsec: proof of prop Khat-to-F}

The proof of Proposition~\ref{prop: why can we reduce to F} rests on three lemmas.

% definition of adjacent
We first define adjacency in $\Pi(\D_0)$.
\begin{definition}\label{def:adjacent}
The elements of $\Pi(\D_0)$ correspond to the vertices of the Dynkin diagram for $\Pi(\D_0)$. Section~\ref{subsec: defining D_0} gives this correspondence for each group.

We call $\alpha_i,\alpha_j\in\Pi(\D_0)$ \emph{adjacent} if an edge joins the corresponding vertices in the Dynkin diagram for $\Pi(\D_0)$.

%Let $\E$ be a $\theta$-stable $(\g,\hc)$-Weyl chamber and let $\D$ be its associated restricted chamber as in Definition~\ref{def:restricted}. Two elements of $\Pi(\D)$ are said to be \emph{adjacent} if they are restrictions of two elements of $\Pi(\E)$ that are adjacent in the Dynkin diagram.
\end{definition}

% explaining adjacent via \Pi(E)
\begin{rmk}
    As in Section~\ref{sec: lambda_a and height}, we can write $\D_0$ in the form $\E\cap(\mf{t}^c_\mb{R})^*$ for some Weyl chamber $\E$ for $\Delta(\mf{g},\mf{h}^c)$. Then $\Pi(\D_0)=\{\gamma|_{\mf{t}^c_\mb{R}}|\gamma\in\Pi(\E)\}$.

    Two elements of $\Pi(\D_0)$ are adjacent if and only if they are the restrictions of two adjacent simple roots in $\Pi(\E)$ to $\mf{t}^c_\mb{R}$. Here two elements of $\Pi(\E)$ are adjacent if the corresponding vertices in the Dynkin diagram for $\Pi(\E)$ are joined by an edge.
\end{rmk}

\vs

The next lemma uses the relations between simple coroots given in Section~\ref{subsec: defining D_0}.
It explains why the choice of $\D_0$ matters. The stated property can fail for other chambers.
\begin{lemma}\label{lem: Ch3 Lemma 1}
For each $\beta\in\Pi(\C)$, one of the following holds.
\begin{enumerate}
\item There is an adjacent pair $\alpha_i,\alpha_j\in\Pi(\D_0)$ such that
\[
\beta^\vee\succcurlyeq\alpha_i^\vee,\ \alpha_j^\vee,\ (\alpha_i+\alpha_j)^{\vee},
\]

\item There is a compact root $\alpha_k\in\Pi(\D_0)$ (that is, $\alpha_k$ also belongs to $\Delta(\mf{k},\mf{t}^c)$) such that
\begin{equation*}
\beta^\vee\succcurlyeq\alpha_k^\vee
\end{equation*}
\end{enumerate}
Here $x\succcurlyeq y$ means that $x-y$ is a nonnegative integral linear combination of the coroots in $\{\gamma^\vee:\gamma\in\Pi(\D_0)\}$.
For every $w\in W(\g,\tc)=W(\g,\hc)^\theta$, the same conclusion holds if we replace $\D_0$ and $\Pi(\C)$ by $w^{-1}\D_0$ and $w^{-1}\Pi(\C)$, respectively. In this case, we define the order $\succcurlyeq$ using the simple coroots $\{\gamma^\vee:\gamma\in\Pi(w^{-1}\D_0)\}$.
\end{lemma}
\begin{proof}
For each group, the result follows directly from the relations in Section~\ref{subsec: defining D_0}.
\end{proof}

\vs

For the root system $\Delta(\mf{g},\mf{t}^c)$, the next lemma holds for every Weyl chamber $\D\subseteq\C$.
\begin{lemma}\label{lem: Ch3 Lemma 2}
Let $\D$ be a $(\g,\tc)$-chamber contained in $\C$. For any adjacent pair $\alpha_i,\alpha_j\in\Pi(\D)$, at least one of $\alpha_i$, $\alpha_j$, and $\alpha_i+\alpha_j$ belongs to $\Delta^+(\C)$. Thus at least one of the three coroots is a nonnegative integral linear combination of the elements of $\{\beta^\vee:\beta\in\Pi(\C)\}$.
\end{lemma}
\begin{proof}
Each element of $\Pi(\D)$ is a compact imaginary root, a noncompact imaginary root, or the restriction of a complex root. Such a restriction is the half-sum of a pair of complex roots. If either $\alpha_i$ or $\alpha_j$ is compact imaginary, the assertion follows at once. Suppose next that one of the two roots, say $\alpha_i=\frac12(\gamma+\theta\gamma)=\gamma|_{\mf{t}^c_\mb{R}}$, is the restriction of a complex root $\gamma$ in $\Delta(\mf{g},\mf{h}^c)$. Then $\g_\gamma\oplus\g_{\theta\gamma}$ (where $\mf{g}_\gamma\subseteq\mf{g}$ denotes the root space for $\gamma$) is a two-dimensional $\theta$-stable subspace of $\mf{g}$. Under the adjoint action of $\tc$, this subspace splits into two lines, one in $\kfr$ and one in $\p$, both of weight $\alpha_i$. Hence $\alpha_i$ is a compact root. Finally, suppose that both $\alpha_i$ and $\alpha_j$ are noncompact imaginary roots. Since they are adjacent, their sum is a compact imaginary root. This proves the lemma.
\end{proof}

\vs

Lemmas~\ref{lem: Ch3 Lemma 1} and~\ref{lem: Ch3 Lemma 2} show that if we move a vector $v\in\C+2\rho_k$ into $\D_0$ by an element of $W(\mf{g},\mf{t}^c)$, the resulting vector still lies in $\C+2\rho_K$.
\begin{lemma}\label{lem: Ch3 Lemma 3}
Let $v\in\C+2\rho_K$ lie in a Weyl chamber $\D_v$ for $\Delta(\mf{g},\mf{t}^c)$. If $w\in W(\g,\tc)$ sends $\D_v$ to $\D_0$, then $wv\in\C+2\rho_K$.
\end{lemma}
\begin{proof}
We apply Lemma~\ref{lem: Ch3 Lemma 1} with the order $\succcurlyeq$ defined by the simple coroots $\{\alpha^\vee:\alpha\in\Pi(\D_v)\}$. For each $\beta\in\Pi(\C)$, at least one of the following holds.
\begin{enumerate}
\item There is an adjacent pair $\alpha_i,\alpha_j\in\Pi(\D_v)$ such that
\[
w^{-1}\beta^\vee\succcurlyeq\alpha_i^\vee,\ \alpha_j^\vee,\ (\alpha_i+\alpha_j)^{\vee}.
\]
By Lemma~\ref{lem: Ch3 Lemma 2}, at least one of the three coroots on the right is a nonnegative integral linear combination of the elements of $\{\beta^\vee:\beta\in\Pi(\C)\}$.
\item There is a compact root $\alpha_k\in\Pi(\D_v)$ such that
\begin{equation*}
w^{-1}\beta^\vee\succcurlyeq\alpha_k^\vee
\end{equation*}
\end{enumerate} 
In either case, $w^{-1}\beta^\vee\succcurlyeq\sum_k c_k\beta_k^\vee$ for some $c_k\in\mb{Z}^+$.

Since $v\in\D_v$ and $v\in\C+2\rho_K$, we obtain
\[
\pair{v}{w^{-1}\beta^\vee}\geq\pair{v}{\sum_k c_k\beta_k^\vee}
=\sum_k c_k\pair{v}{\beta_k^\vee}\geq 2\sum_k c_k\geq2.
\]
Thus $\pair{wv}{\beta^\vee}=\pair{v}{w^{-1}\beta^\vee}\geq2$ for every $\beta\in\Pi(\C)$, as required.
\end{proof}
\pagebreak[3]
% proof of Proposition by Lemmas
\begin{proof}[Proof of Proposition~\ref{prop: why can we reduce to F}]
Let $\tau_1,\tau_2\in\wh{K}$. If $\mu(\tau_1)+2\rho_K$ and $\mu(\tau_2)+2\rho_K$ lie in the same $W(\g,\tc)$-orbit, then so do $\lambda_a(\tau_1)$ and $\lambda_a(\tau_2)$.
Viewed as elements of $(\mf{h}^c_\mb{R})^*$, the parameters $\lambda_a(\tau_1)$ and $\lambda_a(\tau_2)$ therefore lie in the same $W(\mf{g},\mf{h}^c)$-orbit, since $W(\mf{g},\mf{t}^c)=W(\mf{g},\mf{h}^c)^\theta$. Thus $h(\tau_1)=h(\tau_2)$.
Now choose a Weyl chamber $\D_1$ for $\Delta(\mf{g},\mf{t}^c)$ containing $\mu(\tau)+2\rho_K$, and choose $w\in W(\g,\tc)$ such that $w\D_1=\D_0$. To obtain the required height, it suffices to find $\tau'\in\Kh$ such that
\[
w(\mu(\tau)+2\rho_K)=\mu(\tau')+2\rho_K.
\]
We can find $\tau'$ if $w(\mu(\tau)+2\rho_K)-2\rho_K$ is a $K$-dominant integral weight.

To see that $w(\mu(\tau)+2\rho_K)-2\rho_K$ is $K$-dominant (that is, lies in $\C$), apply Lemma~\ref{lem: Ch3 Lemma 3} to $v=\mu(\tau)+2\rho_K$.
It is also $K$-integral. The actual weight lattice $L$ of $K$, listed for each group in Section~\ref{subsec: defining D_0}, may be a proper sublattice of the full weight lattice of $\Delta(\mf{k},\mf{t}^c)$. For each group, we can verify that the actual lattice is invariant under $W(\mf{g},\mf{t}^c)$ using the data in Section~\ref{subsec: defining D_0}.

Moreover, for every $\chi\in\wh{Z}$, the coset $L^\chi$ defined in Section~\ref{sec: lambda_a and height} and listed in Section~\ref{subsec: defining D_0} is invariant under $W(\mf{g},\mf{t}^c)$.
Let $\pi$ be the $K$-type with highest weight $2\rho_K$. The $K$-types with highest weights $\mu(\tau)+2\rho_K$ and $\mu(\tau')+2\rho_K$ have $Z$-characters $\chi(\tau)\cdot\chi(\pi)$ and $\chi(\tau')\cdot\chi(\pi)$, respectively. Since $\mu(\tau)+2\rho_K$ and $\mu(\tau')+2\rho_K$ lie in the same $W(\mf{g},\mf{t}^c)$-orbit, the two $K$-types have the same $Z$-character by the invariance of the cosets. Thus $\chi(\tau)\cdot\chi(\pi)=\chi(\tau')\cdot\chi(\pi)$. Canceling the common factor gives $\chi(\tau')=\chi(\tau)$.
\end{proof}

\vs

\clearpage

%%%%%%%%%%%%%%%%%%%%%%%%%%%%%%%%%%%%%%%%%%%%%%%%%%%%%%%%%%%%%%%%%%%%%%%%%%%%%%%%%%%%%%%%

\section{Translation and its effect on $M$-support}\label{sec: translation}

%Suppose $S$ is a set of $K$-types, with $\mu(S)$ the set of highest weights. 
%Shifting $\mu(S)$ by a $K$-dominant integral $\mu(\sigma)$ (i.e. adding $\mu(\sigma)$ to every member of $\mu(S)$) provides a new set of $K$-types, denoted as $T_\sigma S$.
%We will show in this section that $S$ has full $M$-support implies that $T_\sigma S$ has full $M$-support, given $\wh{M}_f(\sigma)\neq\varnothing$.
%Apply this result to fibers, we may use those $T_\sigma$ to relate the fibers and reduce the task of proving every fiber has full $M$-support to doing this for only a (relatively) small family of fibers.

Our goal is to prove Conjecture~\ref{conj: Conjecture-2}, which states that every fiber has full $M$-support.
Each group $G$ has infinitely many fibers. We therefore seek a way to check $M$-support on only finitely many of them.

We define \emph{translations} on sets of $K$-types. A translation adds a fixed $K$-dominant integral weight to each highest weight.
Under certain conditions, these translations preserve full $M$-support (Definition~\ref{def: full M-support}).
We use translations in different ways for the classical groups (Sections~\ref{sec: classical groups fiber reduction} and~\ref{sec: classical groups full M-support}) and the exceptional groups (Section~\ref{sec: exceptional groups}).

\vs

% the lemma about M-support and extremal component
We first study how adding highest weights affects $M$-support.
\begin{definition}\label{def: M-support and extremal component}
    Let $\tau_1,\tau_2\in\Kh$. Since $K$ is connected, there is a unique $K$-type in $\tau_1\otimes\tau_2$ with highest weight $\mu(\tau_1)+\mu(\tau_2)$. We denote it by $[\tau_1\otimes\tau_2]$ and call this $K$-type the \emph{extremal component} of $\tau_1\otimes\tau_2$.
\end{definition}

\begin{lemma}\label{lem: extremal component and M-support} For any $\tau_1,\tau_2\in\Kh$,
\[
\Mh_f(\tau_1)\cdot\Mh_f(\tau_2)\subseteq\Mh_f([\tau_1\otimes\tau_2]), \quad \chi(\tau_1)\cdot\chi(\tau_2)=\chi([\tau_1\otimes\tau_2]).
\]
\end{lemma}

\begin{proof}
For $i=1,2$, let $\delta_i\in\Mh_f(\tau_i)$. Then $\delta_i^{-1}\in\Mh_f(\tau_i^*)$. Choose a nonzero vector $f_i\in V_{\tau_i}^*$ such that $\tau_i^*(m)f_i=\delta_i^{-1}(m)f_i$ for all $m\in M$. Identify $V_{[\tau_1\otimes\tau_2]}$ with the subspace of $V_{\tau_1}\otimes V_{\tau_2}$ that realizes the extremal component, and set
\[
f_0=(f_1\otimes f_2)|_{V_{[\tau_1\otimes\tau_2]}}.
\]
We show that
\[
[\tau_1\otimes\tau_2]^*(m)f_0=(\delta_1\delta_2)^{-1}(m)f_0\qquad(m\in M).
\]

Let $\mathcal A_K$ be the algebra of complex-valued real-analytic functions on $K$, equipped with the left regular action
\[
(\pi(k)f)(k_0)=f(k^{-1}k_0),\qquad f\in\mathcal A_K.
\]
The action preserves pointwise multiplication. For each $i$, choose a highest weight vector $v_i\in V_{\tau_i}$ and define
\[
\iota_i:V_{\tau_i}^*\longrightarrow\mathcal A_K,\qquad (\iota_i f)(k)=f(\tau_i(k)v_i).
\]
This map is a homomorphism of $K$-representations since
\begin{align*}
(\iota_i(\tau_i^*(k')f))(k)
&=f(\tau_i(k')^{-1}\tau_i(k)v_i)\\
&=f(\tau_i(k'^{-1}k)v_i)=(\pi(k')\iota_i f)(k).
\end{align*}
The map $\iota_i$ is injective because $\{\tau_i(k)v_i:k\in K\}$ spans $V_{\tau_i}$. Similarly, the highest weight vector $v_1\otimes v_2$ of the extremal component defines an injective $K$-homomorphism
\[
\iota:V_{[\tau_1\otimes\tau_2]}^*\longrightarrow\mathcal A_K,
\qquad (\iota f)(k)=f(\tau_1(k)v_1\otimes\tau_2(k)v_2).
\]
By construction,
\begin{align*}
(\iota f_0)(k)
&=f_0([\tau_1\otimes\tau_2](k)(v_1\otimes v_2))\\
&=(f_1\otimes f_2)(\tau_1(k)v_1\otimes\tau_2(k)v_2)\\
&=f_1(\tau_1(k)v_1)f_2(\tau_2(k)v_2)\\
&=(\iota_1 f_1\cdot\iota_2 f_2)(k).
\end{align*}
It follows that
\begin{align*}
\iota([\tau_1\otimes\tau_2]^*(m)f_0)
&=\pi(m)\iota f_0\\
&=\pi(m)(\iota_1 f_1\cdot\iota_2 f_2)\\
&=(\pi(m)\iota_1 f_1)\cdot(\pi(m)\iota_2 f_2)\\
&=\iota_1(\tau_1^*(m)f_1)\cdot\iota_2(\tau_2^*(m)f_2)\\
&=(\delta_1\delta_2)^{-1}(m)(\iota_1 f_1\cdot\iota_2 f_2)\\
&=\iota((\delta_1\delta_2)^{-1}(m)f_0).
\end{align*}
The injectivity of $\iota$ gives the desired identity. Moreover, $f_0\ne0$ because the two nonzero analytic functions $\iota_i f_i$ have a nonzero product on the connected group $K$. This proves the inclusion.

To prove the identity for $Z$-characters, note that each
$z\in Z$ acts on $v_i$ by $\chi(\tau_i)(z)$ for $i=1,2$. It therefore acts on $v_1\otimes v_2$ by $\chi(\tau_1)(z)\chi(\tau_2)(z)=(\chi(\tau_1)\cdot\chi(\tau_2))(z)$.
\end{proof}

\vs

% definition of translation
To study how adding a fixed weight affects $M$-support, we define \emph{translation} by $\sigma\in\wh{K}$.
\begin{definition}\label{def: translation of a set of K-types}
For any $\sigma\in\wh{K}$, define
\begin{align*}
    T_\sigma:\wh{K}&\longrightarrow\wh{K}\\
    \tau&\longmapsto[\tau\otimes\sigma]
\end{align*}
\end{definition}

% full M-support is preserved under certain translation
The main result of this section follows from Lemma~\ref{lem: extremal component and M-support}.
\begin{proposition}\label{prop: full M-support is preserved under certain translation}
Let $S$ be a set of $K$-types, and let $\sigma$ be a $K$-type with $\Mh_f(\sigma)\ne\varnothing$. Then
\begin{equation*}
    S\text{ has full $M$-support}\Longrightarrow T_\sigma S\text{ has full $M$-support}
\end{equation*}
\end{proposition}

\begin{proof}
The second assertion of Lemma~\ref{lem: extremal component and M-support} gives
\begin{equation*}
    \chi(T_\sigma S)=\chi(\sigma)\cdot\chi(S).
\end{equation*}
Since $\wh{M}_f(\sigma)\neq\varnothing$, we also have
\begin{equation*}
    \wh{M}_f(\sigma)\cdot\wh{M}_f^\chi=\wh{M}_f^{\chi(\sigma)\cdot\chi}.
\end{equation*}

Suppose that $S$ has full $M$-support. By definition,
\begin{equation*}
    \wh{M}_f(S)\supseteq\bigsqcup_{\chi\in\chi(S)}\wh{M}_f^\chi.
\end{equation*}
The first assertion of the lemma now gives
\begin{align*}
    \wh{M}_f(T_\sigma S)
    &\supseteq\wh{M}_f(\sigma)\cdot\wh{M}_f(S)
    \supseteq\wh{M}_f(\sigma)\cdot\left(\bigsqcup_{\chi\in\chi(S)}\wh{M}_f^\chi\right)
    =\bigsqcup_{\chi\in\chi(S)}\left(\wh{M}_f(\sigma)\cdot\wh{M}_f^\chi\right)\\
    &=\bigsqcup_{\chi\in\chi(S)}\wh{M}_f^{\chi(\sigma)\cdot\chi}
    =\bigsqcup_{\chi\in\chi(\sigma)\cdot\chi(S)}\wh{M}_f^\chi
    =\bigsqcup_{\chi\in\chi(T_\sigma S)}\wh{M}_f^\chi.
\end{align*}
\end{proof}

\begin{remark}\label{rmk: remove the nonempty-support condition}
Suppose that $G$ is one of the groups listed in Section~\ref{sec: introduction} other than $E_{6(2)}$ and $\SU(p,q)$. Then every $K$-type has nonempty $M$-support, so we may omit the hypothesis $\wh{M}_f(\sigma)\neq\varnothing$ in Proposition~\ref{prop: full M-support is preserved under certain translation}.
\end{remark}

\vs

\clearpage

%%%%%%%%%%%%%%%%%%%%%%%%%%%%%%%%%%%%%%%%%%%%%%%%%%%%%%%%%%%%%%%%%%%%%%%%%

\section{Classical Groups: Reduction of fibers}\label{sec: classical groups fiber reduction}

We now apply the translations $T_\sigma:\wh{K}\to\wh{K}$ defined in Section~\ref{sec: translation}.
For each classical group listed in Section~\ref{sec: introduction}, we give a finite family of fibers $F_{\lambda_0}$ such that every fiber $F_\lambda$ is a translate of some $F_{\lambda_0}$. In other words, $F_\lambda=T_\sigma F_{\lambda_0}$ for some $\sigma\in\wh{K}$.
By Proposition~\ref{prop: full M-support is preserved under certain translation} and Remark~\ref{rmk: remove the nonempty-support condition}, every $F_\lambda$ has full $M$-support if each $F_{\lambda_0}$ in this family has full $M$-support.

\begin{nota}\label{nota: string}
Throughout this section, $c^l$ denotes the string obtained by repeating $c$ exactly $l$ times.
\end{nota}

%%%%%%%%%%%%%%%%%%%%%%%%%%%%%%%%%%%%%%%%%%%%%%

\subsection{Type $A$: $G=\SL(n,\R)$}\label{subsec: Type A reduction}
~

\smallskip\noindent\textbf{(i) The sets $\mu(F)$ and $\mu(F)+2\rho_K-\rho$.}
Let $r=\lfloor n/2\rfloor$. For both even and odd $n$, the shift is
$2\rho_K-\rho=\big((-1)^r\big)$ (see Notation~\ref{nota: string}). We have
\begin{align*}
 \mu(F)&=\{(x_1,\ldots,x_r)\in\Z^r:x_1\ge\cdots\ge x_r\ge0\},\\
 \mu(F)+2\rho_K-\rho&=\{(u_1,\ldots,u_r)\in\Z^r:u_1\ge\cdots\ge u_r\ge-1\}.
\end{align*}

\medskip\noindent\textbf{(ii) Projection onto $\D_0$.}
For $\tau\in F$ with $\mu(\tau)=(x_1,\ldots,x_r)$, the projection replaces each $-1$ in the shifted weight by $0$ and leaves the other entries unchanged. Thus
\[
 \lambda_a(\tau)=P_{\D_0}(x_1-1,\ldots,x_r-1)
 =\big(\max\{x_1-1,0\},\ldots,\max\{x_r-1,0\}\big).
\]

\medskip\noindent\textbf{(iii) Fibers.}\par\nobreak
For each $\lambda\in\D_0$ with $F_\lambda\neq\varnothing$,
there exist $c_l\geq c_{l-1}\geq\cdots\geq c_1\geq 0$ in $\mb{Z}^+$ such that
\begin{equation*}
    \lambda=(c_l^{r_l},\cdots,c_1^{r_1},0^{r_0})
\end{equation*}
(see Notation~\ref{nota: string}), where $r_i>0$ for $i=l,\cdots,1$.
Set $r_+=\sum_{i=1}^lr_i$.

\vs

For such a $\lambda$, the set $\mu(F_\lambda)$ of highest weights of the $K$-types in the fiber $F_\lambda$ is
\begin{equation*}
    \{(a_l^{r_l},\cdots,a_1^{r_1},1^t,0^{r_0-t}):t=0,\cdots,r_0\}
\end{equation*}
where $a_i:=c_i+1$.

\vs

\noindent\textbf{(iv) Translation of fibers.}\par\nobreak
\begin{proposition}\label{prop: Type A fiber reduction}
    For $\lambda=(c_l^{r_l},\cdots,c_1^{r_1},0^{r_0})$ as in part (iii), set $\lambda_0:=(1^{r_+},0^{r_0})$.
    Then $F_\lambda=T_\sigma F_{\lambda_0}$ for some $\sigma\in\wh{K}$.
\end{proposition}

\begin{proof}
By part (iii), $\mu(F_\lambda)$ is the set
\begin{equation*}
    \{(a_l^{r_l},\cdots,a_1^{r_1},1^t,0^{r_0-t}):t=0,\cdots,r_0\}
\end{equation*}
where $a_l\geq\cdots\geq a_1\geq2$.
Since $\mu(F_{\lambda_0})$ is the set
\begin{equation*}
\left\{(2^{r_+}, 1^t, 0^{r_0-t})|t=0,\cdots,r_0\right\},~
\end{equation*}
we obtain $F_\lambda=T_\sigma F_{\lambda_0}$,
where $\mu(\sigma)$ is the $K$-dominant integral weight
\begin{equation*}
    ((a_l-2)^{r_l},\cdots,(a_1-2)^{r_1},0^{r_0}).
\end{equation*}
\end{proof}

\vs

%%%%%%%%%%%%%%%%%%%%%%%%%%%%%%%%%%%%%%%%%%%%%%%%%%%%%%%%%%%%%%%%%%%%%%%

\subsection{Type $D$: $G=\mr{SO}_0(n,n)$ or $\mr{SO}_0(n,n+2)$}\label{subsec: Type D reduction}
~

\smallskip\noindent\textbf{(i) The sets $\mu(F)$ and $\mu(F)+2\rho_K-\rho$.}
For $G=\SO_0(p,q)$, let $r=\lfloor p/2\rfloor$ and $s=\lfloor q/2\rfloor$.
Write $z=(z_r^+,\ldots,z_1^+\mid z_s^-,\ldots,z_1^-)$ as in Subsection~\ref{subsec: defining D_0}.

\[
 \mu(F)=\left\{z\in\Z^{r+s}:
 \begin{array}{l}
 0\le z_1^+\le\cdots\le z_r^+,\quad |z_1^-|\le z_2^-\le\cdots\le z_s^-,\\
 z_1^-\ge0\quad\text{if $n$ is odd},\\
 |z_j^-|\le z_j^+\quad(1\le j\le r),\\
 z_j^+\le z_{j+1}^-+2\quad(1\le j<s)
 \end{array}\right\}.
\]
For either parity, $2\rho_K-\rho=\big((-1)^r\mid 0^s\big)$, so
\[
 \mu(F)+2\rho_K-\rho
 =\{(z_r^+-1,\ldots,z_1^+-1\mid z_s^-,\ldots,z_1^-):z\in\mu(F)\}.
\]

\medskip\noindent\textbf{(ii) Projection onto $\D_0$.}
For $z=\mu(\tau)\in\mu(F)$, form the list $u=(u_1,\ldots,u_{r+s})$ with
\[
 u_{2j-1}=|z_j^-|\quad(1\le j\le s),\qquad
 u_{2j}=z_j^+-1\quad(1\le j\le r).
\]
Simultaneously replace each descending pair of adjacent entries $(v,v-1)$ by $(v-\tfrac12,v-\tfrac12)$.
Set all negative entries to zero and denote the resulting list by $y$. The weight
$\lambda=\lambda_a(\tau)=P_{\D_0}(z+2\rho_K-\rho)$ has coordinates
\[
 \lambda_j^+=y_{2j}\quad(1\le j\le r),\qquad
 \lambda_j^-=\begin{cases}
 -y_1 & j=1\ \text{and}\ z_1^-<0,\\
 y_{2j-1} & \text{otherwise}
 \end{cases}
 \quad(1\le j\le s).
\]

\medskip\noindent\textbf{(iii) Fibers.}\par\nobreak
\begin{remark}
We consider only weights $\mu(\tau)$ with nonnegative last coordinate $z_1^-$.
When $n$ is even, changing the sign of the last coordinate gives the remaining cases.
\end{remark}

For each $\lambda\in\D_0$ with $F_\lambda\neq\varnothing$,
there exist $c_l\geq c_{l-1}\geq\cdots\geq c_1\geq 0$ in $\frac{1}{2}\mb{Z}^+$ such that
\begin{equation*}
    \lambda=(c_l^{r_l},\cdots,c_1^{r_1},0^{r_0}|c_l^{s_l},\cdots,c_1^{s_1},0^{s_0})
\end{equation*}
(see Notation~\ref{nota: string}), where the lengths $r_l,\cdots,r_1,r_0$ and $s_l,\cdots,s_1,s_0$ satisfy the following conditions.
\begin{enumerate}[(1)]
    \item $r_i, s_i>0$ for $i=l,\cdots,1$.
    \item $1\geq\sum_{j=0}^is_j-\sum_{j=0}^ir_j\geq0$ for $i=l,\cdots,0$. In particular, $1\geq s_i-r_i\geq0$ for $i=l,\cdots,0$.
    \item For each $i=l,\cdots,1$, if $c_i\notin\mb{Z}$ (equivalently, $c_i\in\mb{Z}+\frac{1}{2}$), then $r_i=s_i$.
\end{enumerate}
Set $r_+=\sum_{i=1}^lr_i$ and $s_+=\sum_{i=1}^ls_i$.

\vs

For such a $\lambda$, the set $\mu(F_\lambda)$ of highest weights of the $K$-types in the fiber $F_\lambda$ is
\begin{equation*}
    \{(a_l^{r_l},\cdots,a_1^{r_1},1^t,0^{r_0-t}|b_l^{s_l},\cdots,b_1^{s_1},0^{s_0}):t=0,\cdots,r_0\}
\end{equation*}
where we define $(a_i,b_i)$ by
\begin{equation*}
(a_i,b_i):=
\begin{cases}
(c_i+1,c_i) & \text{ if $c_i\in\mb{Z}$;} \\
(c_i+\frac{1}{2},c_i+\frac{1}{2})& \text{ if $c_i\notin\mb{Z}$ and $\sum_{j=0}^i(r_j+s_j)$ is even;}\\
(c_i+\frac{3}{2},c_i-\frac{1}{2})& \text{ if $c_i\notin\mb{Z}$ and $\sum_{j=0}^i(r_j+s_j)$ is odd.}
\end{cases}
\end{equation*}

\vs

\pagebreak[3]
\noindent\textbf{(iv) Translation of fibers.}\par\nobreak
\begin{proposition}\label{prop: Type D fiber reduction}
    If
    \begin{equation*}
        \lambda=(c_l^{r_l},\cdots,c_1^{r_1},0^{r_0}|c_l^{s_l},\cdots,c_1^{s_1},0^{s_0})  
    \end{equation*}
    is as in part (iii)
    and we set
    \begin{equation*}
        \lambda_0:=
        \begin{cases}
            \left(\left(\frac{1}{2}\right)^{r_+},0^{r_0}|\left(\frac{1}{2}\right)^{s_+},0^{s_0}\right) & \text{$r_0+s_0$ and $r+s$ have the same parity};\\
            \left(1,\left(\frac{1}{2}\right)^{r_+-1},0^{r_0}|\left(\frac{1}{2}\right)^{s_+},0^{s_0}\right) & \text{$r_0+s_0$ odd, $r+s$ even};\\
            \left(\left(\frac{1}{2}\right)^{r_+},0^{r_0}|1,\left(\frac{1}{2}\right)^{s_+-1},0^{s_0}\right) & \text{$r_0+s_0$ even, $r+s$ odd},
        \end{cases}
    \end{equation*}
    then $F_\lambda=T_\sigma F_{\lambda_0}$ for some $\sigma\in\wh{K}$.
\end{proposition}

\begin{proof}
By part (iii), $\mu(F_\lambda)$ is the set
\begin{equation*}
    \{(a_l^{r_l},\cdots,a_1^{r_1},1^t,0^{r_0-t}|b_l^{s_l},\cdots,b_1^{s_1},0^{s_0}):t=0,\cdots,r_0\}
\end{equation*}
with 
\[\begin{cases}
a_l\geq\cdots\geq a_1\geq1\text{ and }b_l\geq\cdots\geq b_1\geq1 & \text{$r_0+s_0$ is even};\\
a_l\geq\cdots\geq a_1\geq2\text{ and }b_l\geq\cdots\geq b_1\geq0 & \text{$r_0+s_0$ is odd},\\
\end{cases}\]
while $\mu(F_{\lambda_0})$ is the set
\begin{equation*}
\left\{(a^{r_+}, 1^t, 0^{r_0-t}| b^{s_+}, 0^{s_0})|t=0,\cdots,r_0\right\},~
(a,b)=
\begin{cases}
(1,1) & \text{$r_0+s_0$ is even};\\
(2,0) & \text{$r_0+s_0$ is odd}.
\end{cases}
\end{equation*}
Comparing these two sets gives $F_\lambda=T_\sigma F_{\lambda_0}$,
where $\mu(\sigma)$ is the $K$-dominant integral weight
\begin{equation*}
    ((a_l-a)^{r_l},\cdots,(a_1-a)^{r_1},0^{r_0}|(b_l-b)^{s_l},\cdots,(b_1-b)^{s_1},0^{s_0}).
\end{equation*}
\end{proof}

\vs

%%%%%%%%%%%%%%%%%%%%%%%%%%%%%%%%%%%%%%%%%%%%

\subsection{Type $B$: $G=\SO_0(n+1,n)$ for even $n$, $G=\SO_0(n,n+1)$ for odd $n$}\label{subsec: Type B reduction}

~

\smallskip\noindent\textbf{(i) The sets $\mu(F)$ and $\mu(F)+2\rho_K-\rho$.}
For $G=\SO_0(p,q)$, let $r=\lfloor p/2\rfloor$ and $s=\lfloor q/2\rfloor$.
Write $z=(z_r^+,\ldots,z_1^+\mid z_s^-,\ldots,z_1^-)$ as in Subsection~\ref{subsec: defining D_0}.
We omit empty index ranges.
Here $p$ is odd and $q$ is even. We have
\[
 \mu(F)=\left\{z\in\Z^{r+s}:
 \begin{array}{l}
 0\le z_1^+\le\cdots\le z_r^+,\quad 0\le z_1^-\le\cdots\le z_s^-,\\
 z_j^-\le z_j^++1\quad(1\le j\le r),\\
 z_j^+\le z_{j+1}^-+1\quad(1\le j<s)
 \end{array}\right\}.
\]
Since $2\rho_K-\rho=\big((-\tfrac12)^r\mid(-\tfrac12)^s\big)$, we obtain
\[
 \mu(F)+2\rho_K-\rho
 =\{(z_r^+-\tfrac12,\ldots,z_1^+-\tfrac12
 \mid z_s^--\tfrac12,\ldots,z_1^--\tfrac12):z\in\mu(F)\}.
\]

\medskip\noindent\textbf{(ii) Projection onto $\D_0$.}
For $z=\mu(\tau)\in\mu(F)$, form the list $u=(u_1,\ldots,u_{r+s})$ with
\[
 u_{2j-1}=z_j^--\tfrac12\quad(1\le j\le s),\qquad
 u_{2j}=z_j^+-\tfrac12\quad(1\le j\le r).
\]
Simultaneously replace each descending pair of adjacent entries $(v+\tfrac12,v-\tfrac12)$ by $(v,v)$.
Set all negative entries to zero and denote the resulting list by $y$. The weight
$\lambda=\lambda_a(\tau)=P_{\D_0}(z+2\rho_K-\rho)$ has coordinates
\[
 \lambda_j^+=y_{2j}\quad(1\le j\le r),\qquad
 \lambda_j^-=y_{2j-1}\quad(1\le j\le s).
\]

\pagebreak[3]
\medskip\noindent\textbf{(iii) Fibers.}\par\nobreak
For each $\lambda\in\D_0$ with $F_\lambda\neq\varnothing$,
there exist $c_l\geq c_{l-1}\geq\cdots\geq c_1\geq 0$ in $\frac{1}{2}\mb{Z}^+$ such that
\begin{equation*}
    \lambda=(c_l^{r_l},\cdots,c_1^{r_1},0^{r_0}|c_l^{s_l},\cdots,c_1^{s_1},0^{s_0})
\end{equation*}
(see Notation~\ref{nota: string}), where the multiplicities $r_l,\cdots,r_1,r_0$ and $s_l,\cdots,s_1,s_0$ satisfy the following conditions.
\begin{enumerate}[(1)]
    \item $r_i, s_i>0$ for $i=l,\cdots,1$.
    \item $1\geq\sum_{j=0}^is_j-\sum_{j=0}^ir_j\geq0$ for $i=l,\cdots,0$. In particular, $1\geq s_i-r_i\geq0$ for $i=l,\cdots,0$.
    \item For each $i=l,\cdots,1$, if $c_i\in\mb{Z}$ (compare the condition in type $D$), then $r_i=s_i$.
\end{enumerate}
Set $r_+=\sum_{i=1}^lr_i$ and $s_+=\sum_{i=1}^ls_i$.

\vs

For such a $\lambda$, the set $\mu(F_\lambda)$ of highest weights of the $K$-types in the fiber $F_\lambda$ is
\begin{equation*}
\begin{cases}
\{(a_l^{r_l},\cdots,a_1^{r_1},0^{r_0}|b_l^{s_l},\cdots,b_1^{s_1},1^t,0^{s_0-t}):t=0,\cdots,s_0\} & \text{when $r_0+s_0$ is even};\\
\{(a_l^{r_l},\cdots,a_1^{r_1},1^t,0^{r_0-t}|b_l^{s_l},\cdots,b_1^{s_1},0^{s_0}):t=0,\cdots,r_0\} & \text{when $r_0+s_0$ is odd},
\end{cases}
\end{equation*}
where we define $(a_i,b_i)$ by
\begin{equation*}
(a_i,b_i):=
\begin{cases}
(c_i+\frac{1}{2},c_i+\frac{1}{2}) & \text{ if $c_i\notin\mb{Z}$ (i.e. $c_i\in\mb{Z}+\frac{1}{2}$);} \\
(c_i+1,c_i)& \text{ if $c_i\in\mb{Z}$ and $\sum_{j=0}^i(r_j+s_j)$ is odd;}\\
(c_i,c_i+1)& \text{ if $c_i\in\mb{Z}$ and $\sum_{j=0}^i(r_j+s_j)$ is even.}
\end{cases}
\end{equation*}

\vs

\noindent\textbf{(iv) Translation of fibers.}\par\nobreak
\begin{proposition}\label{prop: Type B fiber reduction}
    If
    \begin{equation*}
        \lambda=(c_l^{r_l},\cdots,c_1^{r_1},0^{r_0}|c_l^{s_l},\cdots,c_1^{s_1},0^{s_0})  
    \end{equation*}
    is as in part (iii)
    and we set
    \begin{equation*}
        \lambda_0:=\left(\left(\frac{1}{2}\right)^{r_+},0^{r_0}\Bigg|\left(\frac{1}{2}\right)^{s_+},0^{s_0}\right)
    \end{equation*}
    then $F_\lambda=T_\sigma F_{\lambda_0}$ for some $\sigma\in\wh{K}$.
\end{proposition}

\begin{proof}
By part (iii), $\mu(F_\lambda)$ is the set
\begin{equation*}
\begin{cases}
\{(a_l^{r_l},\cdots,a_1^{r_1},0^{r_0}|b_l^{s_l},\cdots,b_1^{s_1},1^t,0^{s_0-t}):t=0,\cdots,s_0\} & \text{when $r_0+s_0$ is even};\\
\{(a_l^{r_l},\cdots,a_1^{r_1},1^t,0^{r_0-t}|b_l^{s_l},\cdots,b_1^{s_1},0^{s_0}):t=0,\cdots,r_0\} & \text{when $r_0+s_0$ is odd},
\end{cases}
\end{equation*}
where $a_l\geq\cdots\geq a_1\geq1\text{ and }b_l\geq\cdots\geq b_1\geq1$.
Since $\mu(F_{\lambda_0})$ is the set
\begin{equation*}
\begin{cases}
\{(1^{r_+},0^{r_0}|1^{s_+},1^t,0^{s_0-t}):t=0,\cdots,s_0\} & \text{when $r_0+s_0$ is even};\\
\{(1^{r_+},1^t,0^{r_0-t}|1^{s_+},0^{s_0}):t=0,\cdots,r_0\} & \text{when $r_0+s_0$ is odd},
\end{cases}
\end{equation*}
we obtain $F_\lambda=T_\sigma F_{\lambda_0}$,
where $\mu(\sigma)$ is the $K$-dominant integral weight
\begin{equation*}
    ((a_l-1)^{r_l},\cdots,(a_1-1)^{r_1},0^{r_0}|(b_l-1)^{s_l},\cdots,(b_1-1)^{s_1},0^{s_0}).
\end{equation*}
\end{proof}

\vs

%%%%%%%%%%%%%%%%%%%%%%%%%%%%%%%%%%%%%%%%%%%%

\pagebreak[3]
\subsection{Type $C$: $G=\Sp(2n,\R)$}\label{subsec: Type C reduction}

~

\smallskip\noindent\textbf{(i) The sets $\mu(F)$ and $\mu(F)+2\rho_K-\rho$.}
Let $r=\lceil n/2\rceil$ and $s=\lfloor n/2\rfloor$.
Write $x=(a_r,\ldots,a_1,-b_1,\ldots,-b_s)\in\Z^n$, omitting empty index ranges.
The set $\mu(F)$ consists of the weights $x$ satisfying
\[
 a_r\ge\cdots\ge a_1\ge-b_1\ge\cdots\ge-b_s
\]
and the inequalities in the appropriate row of the table below.
\[
\begin{array}{c|ccc}
 & \text{first entry} & 1\le j\le s & 1\le j<r\\ \hline
 n\ \text{even} & b_1\ge-1 & b_j\le a_j & a_j\le b_{j+1}+2\\
 n\ \text{odd}  & a_1\ge0  & a_j\le b_j+2 & b_j\le a_{j+1}
\end{array}
\]
The shift $2\rho_K-\rho$ is $\big((-1)^r,0^s\big)$ for both even and odd $n$. Thus
\[
 \mu(F)+2\rho_K-\rho=
 \{(a_r-1,\ldots,a_1-1,-b_1,\ldots,-b_s):x\in\mu(F)\}.
\]

\medskip\noindent\textbf{(ii) Projection onto $\D_0$.}
For $x=\mu(\tau)\in\mu(F)$, form the list $u=(u_1,\ldots,u_n)$ in the signed order
\[
\begin{array}{c|cc}
 & u_{2j-1}\ (1\le j\le r) & u_{2j}\ (1\le j\le s)\\ \hline
 n\ \text{even} & b_j & a_j-1\\
 n\ \text{odd}  & a_j-1 & b_j
\end{array}
\]
Simultaneously replace each descending pair of adjacent entries $(v,v-1)$ by $(v-\tfrac12,v-\tfrac12)$.
Set all negative entries to zero and denote the resulting list by $y$. Then
\[
 \lambda_a(\tau)=P_{\D_0}(x+2\rho_K-\rho)
 =\begin{cases}
 (y_{2r},y_{2r-2},\ldots,y_2,-y_1,-y_3,\ldots,-y_{2s-1}) & n\ \text{even},\\
 (y_{2r-1},y_{2r-3},\ldots,y_1,-y_2,-y_4,\ldots,-y_{2s}) & n\ \text{odd}.
 \end{cases}
\]

\medskip\noindent\textbf{(iii) Fibers.}\par\nobreak
For each $\lambda\in\D_0$ with $F_\lambda\neq\varnothing$,
there exist $c_l>c_{l-1}>\cdots>c_1>0$ in $\frac{1}{2}\mb{Z}^+$ such that
\begin{equation*}
\lambda=(c_l^{r_l},\cdots,c_1^{r_1},0^{r_0+s_0},(-c_1)^{s_1},\cdots,(-c_l)^{s_l})
\end{equation*}
(see Notation~\ref{nota: string}), where the multiplicities $r_l,\cdots,r_1,r_0$ and $s_l,\cdots,s_1,s_0$ satisfy the following conditions.
\begin{enumerate}[(1)]
\item $\sum_{i=0}^lr_i=r,\sum_{i=0}^ls_i=s$.
\item $r_i,s_i\geq0$ and $r_i+s_i>0$ for $i=l,\cdots,1$.
\item $1\geq\sum_{j=i}^lr_j-\sum_{j=i}^ls_j\geq0$ for $i=l,\cdots,0$. In particular, $1\geq r_i-s_i\geq-1$ for $i=l,\cdots,0$.
\item For each $i=l,\cdots,1$, if $c_i\notin\mb{Z}$ (equivalently, $c_i\in\mb{Z}+\frac{1}{2}$), then $r_i=s_i$.
\end{enumerate}
Set $r_+=\sum_{i=1}^lr_i$ and $s_+=\sum_{i=1}^ls_i$.

\vs

For such a $\lambda$, the set $\mu(F_\lambda)$ of highest weights of the $K$-types in the fiber $F_\lambda$ is
\begin{equation*}
\{(a_l^{r_l},\cdots,a_1^{r_1},1^t,0^{r_0+s_0-t},(-b_1)^{s_1},\cdots,(-b_l)^{s_l}):t=0,\cdots,r_0+s_0\}
\end{equation*}
where we define $(a_i,b_i)$ by
\begin{equation*}
(a_i,b_i):=
\begin{cases}
(c_i+1,c_i) & \text{ if $c_i\in\mb{Z}$;} \\
(c_i+\frac{1}{2},c_i+\frac{1}{2})& \text{ if $c_i\notin\mb{Z}$ and $\sum_{j=i}^l(r_j+s_j)$ is even;}\\
(c_i+\frac{3}{2},c_i-\frac{1}{2})& \text{ if $c_i\notin\mb{Z}$ and $\sum_{j=i}^l(r_j+s_j)$ is odd.}
\end{cases}
\end{equation*}

\vs

\pagebreak[3]
\noindent\textbf{(iv) Translation of fibers.}\par\nobreak
\begin{proposition}\label{prop: Type C fiber reduction}
If
\begin{equation*}
\lambda=(c_l^{r_l},\cdots,c_1^{r_1},0^{r_0+s_0},(-c_1)^{s_1},\cdots,(-c_l)^{s_l})
\end{equation*}
is as in part (iii)
and we set
\begin{equation*}
\lambda_0:=
\begin{cases}
\left(\left(\frac{1}{2}\right)^{r_+},0^{r_0+s_0},\left(-\frac{1}{2}\right)^{s_+}\right) & \text{$r_0+s_0$ and $r+s$ have the same parity};\\
\left(1,\left(\frac{1}{2}\right)^{r_+-1},0^{r_0+s_0},\left(-\frac{1}{2}\right)^{s_+}\right) & \text{$r_0+s_0$ and $r+s$ have different parity},
\end{cases}
\end{equation*}
then $F_\lambda=T_\sigma F_{\lambda_0}$ for some $\sigma\in\wh{K}$.
\end{proposition}

\begin{proof}
By part (iii), $\mu(F_\lambda)$ is the set
\begin{equation*}
\{(a_l^{r_l},\cdots,a_1^{r_1},1^t,0^{r_0+s_0-t},(-b_1)^{s_1},\cdots,(-b_l)^{s_l}):t=0,\cdots,r_0+s_0\}
\end{equation*}
with 
\[\begin{cases}
a_l\geq\cdots\geq a_1\geq1\text{ and }b_l\geq\cdots\geq b_1\geq1 & \text{$r_++s_+$ is even};\\
a_l\geq\cdots\geq a_1\geq2\text{ and }b_l\geq\cdots\geq b_1\geq0 & \text{$r_++s_+$ is odd},\\
\end{cases}\]
while $\mu(F_{\lambda_0})$ is the set
\begin{equation*}
\left\{(a^{r_+}, 1^t, 0^{r_0+s_0-t},(-b)^{s_+})|t=0,\cdots,r_0+s_0\right\},~
(a,b)=
\begin{cases}
(1,1) & \text{$r_++s_+$ is even};\\
(2,0) & \text{$r_++s_+$ is odd}.
\end{cases}
\end{equation*}
Comparing these two sets gives $F_\lambda=T_\sigma F_{\lambda_0}$,
where $\mu(\sigma)$ is the $K$-dominant integral weight
\begin{equation*}
    ((a_l-a)^{r_l},\cdots,(a_1-a)^{r_1},0^{r_0+s_0},(b-b_1)^{s_1},\cdots,(b-b_l)^{s_l}).
\end{equation*}
\end{proof}

\vs

%%%%%%%%%%%%%%%%%%%%%%%%%%%%%%%%%%%%%%%%%%%

\subsection{Summary}\label{subsec: classical-summary}

~

The table below summarizes the fibers $F_{\lambda_0}$ in Propositions~\ref{prop: Type A fiber reduction}, \ref{prop: Type D fiber reduction}, \ref{prop: Type B fiber reduction}, and~\ref{prop: Type C fiber reduction}.

We prove that each $F_{\lambda_0}$ has full $M$-support in Section~\ref{sec: classical groups full M-support}. For this proof, we express the $K$-types in these fibers in terms of some small $K$-types.

\begin{definition}
~
\begin{itemize}
\item For $G=\SL(n,\mb{R})$, let $r=\lfloor n/2\rfloor$. For $i=0,\cdots,r$, let $\pi_i$ denote the $K$-type with highest weight
\begin{equation*}
\mu(\pi_i)=(1^i,0^{r-i}).
\end{equation*}

\item For $G=\SO_0(p,q)$, let $r=\lfloor p/2\rfloor$ and $s=\lfloor q/2\rfloor$. For $i=0,\cdots,r$, let $\pi_i$ denote the $K$-type with highest weight
\begin{equation*}
\mu(\pi_i)=(1^i,0^{r-i}|0^s)
\end{equation*}
and for $j=0,\cdots,s$, let $\eta_j$ denote the $K$-type with highest weight
\begin{equation*}
\mu(\eta_j)=(0^r|1^j,0^{s-j}).
\end{equation*}

\item For $G=\Sp(2n,\mb{R})$ and $i=0,\cdots,n$, let $\pi_i$ denote the $K$-type with highest weight
\begin{equation*}
\mu(\pi_i)=(1^i,0^{n-i}).
\end{equation*}
The dual $\pi_i^*$ has highest weight
\begin{equation*}
\mu(\pi_i^*)=(0^{n-i},(-1)^i).
\end{equation*}

\end{itemize}
\end{definition}

\vs

\begingroup\small
\setlength{\tabcolsep}{4pt}
\renewcommand{\arraystretch}{1.65}
\begin{longtable}{@{}llll@{}}
\toprule
$G$ & $\lambda_0$ & Highest weights & Expression \\\midrule
\endhead
$\SL(n,\R)$ 
& \makecell[l]{$(1^u,0^{r-u})$\\$u\in\{0,\cdots,r\}$} 
& \makecell[l]{$(2^u,1^{v-u},0^{r-v})$\\$v=u,\cdots,r$} 
& \makecell[l]{$[\pi_u\otimes\pi_v]$\\$v=u,\cdots,r$}\\\addlinespace[7pt]

$\SO(n,n)$
& \makecell[l]{$\left(\left(\frac{1}{2}\right)^u,0^{r-u}|\left(\frac{1}{2}\right)^u,0^{r-u}\right)$\\$u\in\{0,\cdots,r\}$} 
& \makecell[l]{$\left(1^v,0^{r-v}|1^u,0^{r-u}\right)$\\$v=u,\cdots,r$} 
& \makecell[l]{$[\pi_v\otimes\eta_u]$\\$v=u,\cdots,r$} \\\addlinespace[5pt]

$\SO(n,n)$
& \makecell[l]{$\left(1,\left(\frac{1}{2}\right)^u,0^{r-u-1}|\left(\frac{1}{2}\right)^u,0^{r-u}\right)$\\$u\in\{0,\cdots,r-1\}$} 
& \makecell[l]{$\left(2^{u+1},1^{v-u-1},0^{r-v}|0^{u},0^{r-u}\right)$\\$v=u+1,\cdots,r$} 
& \makecell[l]{$[\pi_v\otimes\pi_{u+1}]$\\$v=u+1,\cdots,r$} \\\addlinespace[5pt]

$\SO(n,n+2)$
& \makecell[l]{$\left(\left(\frac{1}{2}\right)^{u},0^{r-u}|1,\left(\frac{1}{2}\right)^u,0^{r-u}\right)$\\$u\in\{0,\cdots,r\}$} 
& \makecell[l]{$\left(1^v,0^{r-v}|1^{u+1},0^{r-u}\right)$\\$v=u,\cdots,r$} 
& \makecell[l]{$[\pi_v\otimes\eta_{u+1}]$\\$v=u,\cdots,r$} \\\addlinespace[5pt]

$\SO(n,n+2)$
& \makecell[l]{$\left(\left(\frac{1}{2}\right)^u,0^{r-u}|\left(\frac{1}{2}\right)^u,0^{r+1-u}\right)$\\$u\in\{0,\cdots,r\}$} 
& \makecell[l]{$\left(2^u,1^{v-u},0^{r-v}|0^u,0^{r+1-u}\right)$\\$v=u,\cdots,r$} 
& \makecell[l]{$[\pi_v\otimes\pi_u]$\\$v=u,\cdots,r$} \\\addlinespace[7pt]

\makecell[l]{$\SO(n+1,n)$\\$n$ even}
& \makecell[l]{$\left(\left(\frac{1}{2}\right)^{u},0^{r-u}|\left(\frac{1}{2}\right)^u,0^{r-u}\right)$\\$u\in\{0,\cdots,r\}$} 
& \makecell[l]{$\left(1^u,0^{r-u}|1^v,0^{r-v}\right)$\\$v=u,\cdots,r$} 
& \makecell[l]{$[\pi_u\otimes\eta_v]$\\$v=u,\cdots,r$} \\\addlinespace[5pt]

\makecell[l]{$\SO(n+1,n)$\\$n$ even}
& \makecell[l]{$\left(\left(\frac{1}{2}\right)^{u+1},0^{r-u-1}|\left(\frac{1}{2}\right)^u,0^{r-u}\right)$\\$u\in\{0,\cdots,r-1\}$} 
& \makecell[l]{$\left(1^v,0^{r-v}|1^u,0^{r-u}\right)$\\$v=u+1,\cdots,r$} 
& \makecell[l]{$[\pi_v\otimes\eta_u]$\\$v=u+1,\cdots,r$} \\\addlinespace[5pt]

\makecell[l]{$\SO(n,n+1)$\\$n$ odd}
& \makecell[l]{$\left(\left(\frac{1}{2}\right)^{u},0^{r-u}|\left(\frac{1}{2}\right)^{u+1},0^{r-u}\right)$\\$u\in\{0,\cdots,r\}$} 
& \makecell[l]{$\left(1^u,0^{r-u}|1^{v},0^{r+1-v}\right)$\\$v=u+1,\cdots,r+1$} 
& \makecell[l]{$[\pi_u\otimes\eta_v]$\\$v=u+1,\cdots,r+1$} \\\addlinespace[5pt]

\makecell[l]{$\SO(n,n+1)$\\$n$ odd}
& \makecell[l]{$\left(\left(\frac{1}{2}\right)^u,0^{r-u}|\left(\frac{1}{2}\right)^u,0^{r+1-u}\right)$\\$u\in\{0,\cdots,r\}$} 
& \makecell[l]{$\left(1^v,0^{r-v}|1^u,0^{r+1-u}\right)$\\$v=u,\cdots,r$} 
& \makecell[l]{$[\pi_v\otimes\eta_u]$\\$v=u,\cdots,r$} \\\addlinespace[7pt]

$\Sp(2n,\mb{R})$
& \makecell[l]{$\left(\left(\frac{1}{2}\right)^u,0^{n-2u},\left(-\frac{1}{2}\right)^u\right)$\\$u\in\{0,\cdots,\lfloor n/2\rfloor\}$} 
& \makecell[l]{$\left(1^v,0^{n-u-v},(-1)^u\right)$\\$v=u,\cdots,n-u$} 
& \makecell[l]{$[\pi_v\otimes\pi_u^*]$\\$v=u,\cdots,n-u$} \\\addlinespace[5pt]

$\Sp(2n,\mb{R})$
& \makecell[l]{$\left(1,\left(\frac{1}{2}\right)^u,0^{n-2u-1},\left(-\frac{1}{2}\right)^u\right)$\\$u\in\{0,\cdots,\lfloor(n-1)/2\rfloor\}$} 
& \makecell[l]{$\left(2^{u+1},1^{v-u-1},0^{n-v}\right)$\\$v=u+1,\cdots,n-u$} 
& \makecell[l]{$[\pi_v\otimes\pi_{u+1}]$\\$v=u+1,\cdots,n-u$} \\

\bottomrule
\end{longtable}
\endgroup

\vs

\clearpage

%%%%%%%%%%%%%%%%%%%%%%%%%%%%%%%%%%%%%%%%%%%%%%%%%%%%%%%%%%%%%%%%%%%%%%%%%%%%%%%%%%%%%%%%%%%%%%%%%%%%%%%%%%%%%%%%

\let\hl\OriginalHL
\section{Classical Groups: Verification of Full $M$-support}\label{sec: classical groups full M-support}
We use the notation of Subsection~\ref{subsec: classical-summary}. In each row of the table, fix $u$ and let $v$ vary over the range in the last column. We show that each resulting fiber $F_{\lambda_0}$ has full $M$-support.

We first identify fine $M$-types with characters of a sign group. We then use exterior powers and the extremal components of their tensor products to prove that $\Mh_f(F_{\lambda_0})$ contains every fine $M$-type allowed by $\chi(F_{\lambda_0})$.

\subsection{Preliminaries for the classical groups}
\begin{definition}\label{def: Mfull and Mpos}~
\begin{itemize}
\item Let $\Mfull\simeq(\Z/2\Z)^n$ be the group of all tuples $(\epsilon_1,\ldots,\epsilon_n)$ with $\epsilon_i\in\{1,-1\}$.
Each character of $\Mfull$ is given by a subset $I\subseteq N:=\{1,\ldots,n\}$ via the formula
\[
\delta_I(\epsilon_1,\ldots,\epsilon_n)=\prod_{i\in I}\epsilon_i.
\]
For $a\in \{0,\ldots,n\}$, set $\mc{P}_a=\{\delta_I:|I|=a\}$.

\item Let $\Mpos\simeq(\Z/2\Z)^{n-1}$ be the subgroup of $\Mfull$ consisting of the tuples for which $\prod_i\epsilon_i=1$.
Every character of $\Mpos$ has the form $\xi_I:=\delta_I|_{\Mpos}$ for some $I\subseteq N$.
We have $\xi_I=\xi_J$ if and only if $I=J$ or $I=N\setminus J$.
For $a\in \{0,\cdots,n\}$, set
\[
\mc{Q}_a=\{\xi_I:|I|=a\}
=\mc{P}_a|_{\Mpos},
\]
and note that $\mc{Q}_a=\mc{Q}_{n-a}$.

\item Throughout this section, set $r=\lfloor n/2\rfloor$ and write
\[
E_n:=\{0\le i\le n:i\text{ even}\},\qquad
O_n:=\{0\le i\le n:i\text{ odd}\}.
\]

\end{itemize}

\end{definition}

\vs

\begin{lemma}\label{lem: product of orbits}
For any subsets $I,J\subseteq\{1,\ldots,n\}$, we have $\delta_I\delta_J=\delta_{I\triangle J}$ where $I\triangle J:=(I\cup J)\setminus(I\cap J)$. Moreover,
\[
\mc{P}_c\subseteq\mc{P}_a\cdot\mc{P}_b\qquad\text{for all }c\in F_n(a,b),
\]
where
\[
F_n(a,b)=\{c\in\Z:|a-b|\le c\le\min(a+b,2n-a-b),\ c\equiv a+b\pmod2\},
\]
for $0\le a,b\le n$.
The restriction map $\widehat{\Mfull}\longrightarrow\widehat{\Mpos}$ is a group homomorphism. In particular,
\[
\mc{Q}_c\subseteq \mc{Q}_a\cdot\mc{Q}_b\qquad\text{for all }c\in \wt{F}_n(a,b),
\]
where $\widetilde F_n(a,b)=\{i,n-i:i\in F_n(a,b)\}$.
Both $F_n(a,b)$ and $\widetilde F_n(a,b)$ are symmetric in $a$ and $b$.
\end{lemma}
\begin{proof}
If $|I|=a$ and $|J|=b$, then $|I\triangle J|=a+b-2|I\cap J|$. The size of the intersection can be any integer from $\max(0,a+b-n)$ to $\min(a,b)$. Thus the possible sizes of the symmetric difference form exactly the set $F_n(a,b)$. By permuting the coordinates, we obtain all characters indexed by subsets of each such size. Restriction preserves products. Since complementary subsets define the same character of $\Mpos$, we also obtain the complementary sizes in $\widetilde F_n(a,b)$.
\end{proof}

\pagebreak[3]
\begin{lemma}\label{lem: union of orbits}
For $0\le u\le r=\lfloor n/2\rfloor$, we have
\begin{align*}
\bigcup_{v=u}^r\widetilde F_n(u,v)
&=\begin{cases}
E_n,&2u=n,\\
\{0,\ldots,n\},&2u<n,
\end{cases}\\
\bigcup_{v=u}^r\widetilde F_n(u+1,v)
&=\begin{cases}
O_n,&2u=n,\\
\{0,\ldots,n\},&2u<n.
\end{cases}
\end{align*}
For $0\le u\le\lfloor n/2\rfloor$, we have
\[
\bigcup_{v=u}^{n-u}F_n(u,v)
=\begin{cases}
E_n,&2u=n,\\
\{0,\ldots,n\},&2u<n.
\end{cases}
\]
For $0\le u\le\lfloor(n-1)/2\rfloor$, we have
\[
\bigcup_{v=u+1}^{n-u}F_n(u+1,v)
=\begin{cases}
E_n,&2u+1=n,\\
\{0,\ldots,n\},&2u+1<n.
\end{cases}
\]
\end{lemma}

\begin{proof}
As in the proof of Lemma~\ref{lem: product of orbits}, $F_n(|I|,v)$ is the set
of all possible values of $|I\triangle J|$ as $J\subseteq N$ ranges over the subsets of size $v$.
Replacing $J$ by $N\setminus J$ changes $v$ to $n-v$ and $|I\triangle J|$
to $n-|I\triangle J|$. Thus we may omit the tildes in the first two unions
if we let $v$ range from $u$ to $n-u$.

In each union, choose $I$ of size $u$ or $u+1$ to match the first
argument of $F_n$. If the range of $v$ contains at least two integers,
it contains both $|I|$ and $n-|I|$. Start with $J=N\setminus I$.
While $J\ne I$, add an element of $I\setminus J$ or remove an
element of $J\setminus I$. At the smallest allowed size, we can always
add an element because $|J|\le |I|$. At the largest, we can always remove
an element because $|J|\ge |I|$. Thus we can keep $|J|$ in the allowed range
while decreasing $|I\triangle J|$ from $n$ to $0$ by one at each step.

In the first three unions, the range consists of a single value when
$n=2u$. Then $F_n(u,u)=E_n$ and $F_n(u+1,u)=O_n$ by definition.
In the fourth union, the range consists of a single value when $n=2u+1$,
giving $F_n(u+1,u+1)=\{0,2,\ldots,2u\}=E_n$.
\end{proof}

\clearpage

%%%%%%%%%%%%%%%%%%%%%%%%%%%%%%%%%%%%%%%%%%%%%%%%%%%%%%%%%%

\subsection{Type $A$}

For $G=\SL(n,\R)$, we have $K=\SO(n)$, and we identify $M$ with $\Mpos$ in the natural way. The $W(\g,\afr)$-orbits in $\Mh_f$ are the sets $\mc{Q}_i$.

If $n$ is odd, then $Z=Z(G)\cap M=\{I\}$, so there is only one $Z$-character. If $n$ is even, then $Z=Z(G)\cap M=\{I,-I\}$, so there are two $Z$-characters, $\tri$ and $\sgn$. In this case,
\[
\Mh_f^\tri=\bigcup_{i\in E_n}\mc{Q}_i,\qquad
\Mh_f^\sgn=\bigcup_{i\in O_n}\mc{Q}_i.
\]

% M-support of some basic K-types for type A
\begin{lemma}\label{lem: Type A fine}
For $0\le i\le r$, we have $\mc{Q}_i\subseteq\Mh_f(\pi_i)$.
\end{lemma}

\begin{proof}
Let $e_1,\ldots,e_n$ be the standard basis of $\mathbb C^n$.
For $I=\{j_1<\cdots<j_i\}$, write $e_I=e_{j_1}\wedge\cdots\wedge e_{j_i}$,
with $e_\varnothing=1$. These vectors form a basis of
$\bigwedge^i\mathbb C^n$. The matrix $m=\operatorname{diag}(\epsilon_1,\ldots,\epsilon_n)\in M$
multiplies each $e_j$ by $\epsilon_j$, so
\[
m e_I=(\epsilon_{j_1}\cdots\epsilon_{j_i})e_I=\xi_I(m)e_I.
\]
As $I$ varies, we obtain all the characters in $\mc{Q}_i$. This proves the
claim when $2i<n$, since then $\pi_i=\bigwedge^i\mathbb C^n$.

When $2i=n$, $\pi_i$ is one of the two irreducible summands of this
exterior power. The orthogonal projection onto either summand commutes
with the action of $\SO(n)$ because this action is unitary. Any permutation of the
$e_j$, followed by a single sign change if necessary, gives a matrix
in $\SO(n)$. We can therefore send any $e_I$ to any other basis vector
up to sign. If the projection vanished on one $e_I$, it would vanish
on the entire basis. Thus the projection of each $e_I$ onto either
summand is nonzero, and $M$ acts on it by the same character
$\xi_I$.
\end{proof}

% M-support of extremal component for type A
\begin{lemma}\label{lem: Type A extremal component M-support}
For every $c\in\widetilde F_n(u,v)$,
\[
\mc{Q}_c\subseteq\Mh_f([\pi_u\otimes\pi_v]).
\]
\end{lemma}

\begin{proof}
By Lemmas~\ref{lem: extremal component and M-support}, \ref{lem: product of orbits}, and~\ref{lem: Type A fine},
\[
\mc{Q}_c\subseteq \mc{Q}_u\cdot\mc{Q}_v
\subseteq\Mh_f(\pi_u)\cdot\Mh_f(\pi_v)\subseteq\Mh_f([\pi_u\otimes\pi_v])
\]
for every $c\in\widetilde F_n(u,v)$.
\end{proof}

% what we need to prove for type A full M-support
\begin{proposition}\label{prop: Type A full M-support}
For $0\le u\le r$ and $\lambda_0=(1^u,0^{r-u})$, the fiber
\[
F_{\lambda_0}=\{[\pi_u\otimes\pi_v]:v=u,\ldots,r\}
\]
has full $M$-support.
\end{proposition}

\begin{proof}
By Lemmas~\ref{lem: union of orbits} and~\ref{lem: Type A extremal component M-support}, the union
\[
\Mh_f(F_{\lambda_0})=\bigcup_{v=u}^r\Mh_f([\pi_u\otimes\pi_v])
\]
contains $\mc{Q}_c$ for every
\[
c\in\bigcup_{v=u}^r\widetilde F_n(u,v)=\begin{cases}
E_n,&2u=n,\\
\{0,\ldots,n\},&2u<n.
\end{cases}
\]
If $2u<n$, the union contains all of $\Mh_f$. If $2u=n$, only $v=u$ occurs,
and $-I$ acts on $[\pi_u\otimes\pi_u]$ by $(-1)^{2u}=1$.
Thus $\chi(F_{\lambda_0})=\{\tri\}$, and the even indices give precisely
$\Mh_f^\tri$. This proves the proposition.
\end{proof}

\vs

\clearpage

%%%%%%%%%%%%%%%%%%%%%%%%%%%%%%%%%%%%%%%%%%%%%%%%%%%%%%%%%%%%%%%%%%%%

\subsection{Type $D$}
Let $G=\SO_0(p,q)$ and $K=\SO(p)\times\SO(q)$, where $(p,q)=(n,n)$ or $(n,n+2)$.

Set $s=\lfloor q/2\rfloor$. Since $M/M^\circ\simeq\Mpos$, we identify
$\Mh_f$ with $\widehat{\Mpos}$. The $W(\g,\afr)$-orbits are the sets $\mc{Q}_i$.
If $n$ is odd, then $Z=\{I\}$. If $n$ is even, then $Z=\{I,-I\}$ and
\[
\Mh_f^\tri=\bigcup_{i\in E_n}\mc{Q}_i,\qquad
\Mh_f^\sgn=\bigcup_{i\in O_n}\mc{Q}_i.
\]

% M-support of some basic K-types for types D
\begin{lemma}\label{lem: Type D fine}
For $0\le i\le r$, we have $\Mh_f(\pi_i)=\mc{Q}_i$.
For $0\le i\le s$, we have
\[
\Mh_f(\eta_i)=\bigcup_{k\in D_i}\mc{Q}_k,\qquad
D_i=\begin{cases}
\{i\},&q=n,\\
\{i-2,i\}\cap\{0,\ldots,n\},&q=n+2.
\end{cases}
\]
\end{lemma}

\begin{proof}
For each $\SO(n)$ factor, $M$ acts on $\mathbb C^n$ by the signs
$\epsilon_1,\ldots,\epsilon_n$. As in Lemma~\ref{lem: Type A fine},
we obtain exactly $\mc{Q}_i$ for $\pi_i$ and, when $q=n$, for $\eta_i$.

If $q=n+2$, then $M$ acts by the same signs on $e_1,\ldots,e_n$ and by
rotations on the last two coordinates. To find the fine $M$-types in
$\bigwedge^i\mathbb C^{n+2}$, we determine which vectors are fixed by $M^\circ$.
A half-turn sends $e_I$ to $-e_I$ if $I$ contains exactly one of $n+1,n+2$,
so the coefficient of any such basis vector in a fixed vector is zero. If $I$ contains neither index, we obtain
$\mc{Q}_i$. If it contains both, rotations fix $e_{n+1}\wedge e_{n+2}$,
and the remaining $i-2$ indices give $\mc{Q}_{i-2}$ for $i\ge2$.

When $2i=q$, the projection argument shows that both summands contain
all these characters (see Lemma~\ref{lem: Type A fine}). Thus the sign change in
Subsection~\ref{subsec: Type D reduction} leaves the $M$-support of
$\eta_s$ unchanged.
\end{proof}

% M-support of extremal components for types D
\begin{lemma}\label{lem: Type D extremal component M-support}
With $D_i$ as in Lemma~\ref{lem: Type D fine}, we have
\begin{align*}
\mc{Q}_c&\subseteq\Mh_f([\pi_i\otimes\pi_j])
&&\text{for }c\in\widetilde F_n(i,j),\\
\mc{Q}_c&\subseteq\Mh_f([\pi_i\otimes\eta_j])
&&\text{for }c\in\bigcup_{k\in D_j}\widetilde F_n(i,k).
\end{align*}
\end{lemma}

\begin{proof}
By Lemmas~\ref{lem: product of orbits} and~\ref{lem: Type D fine}, for
$k\in D_j$ and $c\in\widetilde F_n(i,k)$ we have
\[
\mc{Q}_c\subseteq\mc{Q}_i\cdot\mc{Q}_k
\subseteq\Mh_f(\pi_i)\cdot\Mh_f(\eta_j)
\subseteq\Mh_f([\pi_i\otimes\eta_j]),
\]
where the last inclusion follows from Lemma~\ref{lem: extremal component and M-support}.
The same argument with $\pi_j$ in place of $\eta_j$ and with $k=j$ proves the first assertion.
\end{proof}

\begin{proposition}\label{prop: Type D full M-support}
Each of the following fibers has full $M$-support.
\begin{enumerate}[label=\textup{(\arabic*)}]
\item When $(p,q)=(n,n)$ and $0\le u\le r$,
$F_{\lambda_0}=\{[\pi_v\otimes\eta_u]:v=u,\ldots,r\}$.
\item When $(p,q)=(n,n)$ and $0\le u\le r-1$,
$F_{\lambda_0}=\{[\pi_v\otimes\pi_{u+1}]:v=u+1,\ldots,r\}$.
\item When $(p,q)=(n,n+2)$ and $0\le u\le r$,
$F_{\lambda_0}=\{[\pi_v\otimes\eta_{u+1}]:v=u,\ldots,r\}$.
\item When $(p,q)=(n,n+2)$ and $0\le u\le r$,
$F_{\lambda_0}=\{[\pi_v\otimes\pi_u]:v=u,\ldots,r\}$.
\end{enumerate}
\end{proposition}

\begin{proof}
In~(2), we have $\mu([\pi_v\otimes\pi_{u+1}])=(2^{u+1},1^{v-u-1},0^{r-v}\mid 0^r)$.

Set $u'=u+1$ in~(2) and $u'=u$ in the other cases. Since $u\in D_u$ in~(1)
and $u+1\in D_{u+1}$ in~(3), Lemma~\ref{lem: Type D extremal component M-support} implies
that $\mc{Q}_c\subseteq\Mh_f(F_{\lambda_0})$ for every
\[
c\in\begin{cases}
\displaystyle\bigcup_{v=d}^r\widetilde F_n(u',v),&\text{in (1), (2) and (4)},\\
\displaystyle\bigcup_{v=d}^r\widetilde F_n(u'+1,v),&\text{in (3)}.
\end{cases}
\]
If $2u'<n$, the union gives all of $\Mh_f$ by Lemma~\ref{lem: union of orbits}.
If $2u'=n$, only $v=u'=r$ occurs. In~(1), (2), and~(4), $-I$ acts by
$(-1)^{2u'}=1$, and the union is $E_n$. In~(3), $-I$ acts by
$(-1)^{2u'+1}=-1$, and the union is $O_n$. The even and odd indices give
precisely $\Mh_f^\tri$ and $\Mh_f^\sgn$, respectively.
\end{proof}

\newpage

%%%%%%%%%%%%%%%%%%%%%%%%%%%%%%%%%%%%%%%%%%%%%%%%%%%%%%%%%%%%%%%%%%%%%%%%%

\subsection{Type $B$}
Let $G=\SO_0(p,q)$ and $K=\SO(p)\times\SO(q)$, where $(p,q)=(n+1,n)$ for even $n$ and $(n,n+1)$ for odd $n$.

% \wh{M}_f = \wh{M}_{pos}
We identify $M$ with $\Mpos$ and hence $\wh{M}_f$ with $\widehat{\Mpos}$.
Under this identification, the $W(\mf{g},\mf{a})$-orbits in $\wh{M}_f$ are the sets $\mc{Q}_i$ for $i=0,\cdots,n$.

% analyzing Z-character and corresponding fine M-types.
In both cases, $Z=Z(G)\cap M$ is the trivial group $\{I\}$.

% M-support of some basic K-types for types B
\begin{lemma}\label{lem: Type B fine}
Let $D_i=\{i-1,i\}\cap\{0,\ldots,n\}$.

When $n$ is even and $(p,q)=(n+1,n)$,
$\Mh_f(\eta_i)=\mc{Q}_i$ and $\Mh_f(\pi_i)=\bigcup_{k\in D_i}\mc{Q}_k$.

When $n$ is odd and $(p,q)=(n,n+1)$,
$\Mh_f(\pi_i)=\mc{Q}_i$ and $\Mh_f(\eta_i)=\bigcup_{k\in D_i}\mc{Q}_k$.
\end{lemma}

\begin{proof}
On $\mathbb C^n$, $M$ acts by the signs $\epsilon_1,\ldots,\epsilon_n$.
On $\mathbb C^{n+1}$, it acts in the same way on the first $n$ basis
vectors and fixes $e_{n+1}$. Thus the characters that occur in $\bigwedge^i\mathbb C^n$
are precisely those in $\mc{Q}_i$. In $\bigwedge^i\mathbb C^{n+1}$,
the basis vectors $e_I$ with $n+1\notin I$ give the same characters.
If $n+1\in I$, only the remaining $i-1$ indices contribute signs. This gives
exactly $\mc{Q}_{i-1}$ for $i\ge1$.

If an exterior power splits into two summands, the projection argument
in Lemma~\ref{lem: Type A fine} shows that each character occurs in
both. The factor $\SO(n+1)$ corresponds to $\pi_i$ for even $n$ and
to $\eta_i$ for odd $n$.
\end{proof}

% M-support of extremal components for types B
\begin{lemma}\label{lem: Type B extremal component M-support}
With $D_i$ as in Lemma~\ref{lem: Type B fine}, we have
\[
\mc{Q}_c\subseteq\Mh_f([\pi_i\otimes\eta_j])
\quad\text{for }\quad
c\in\begin{cases}
\displaystyle\bigcup_{k\in D_i}\widetilde F_n(k,j),&n\text{ even},\\
\displaystyle\bigcup_{k\in D_j}\widetilde F_n(i,k),&n\text{ odd}.
\end{cases}
\]
\end{lemma}

\begin{proof}
Suppose $n$ is even. For $k\in D_i$ and $c\in\widetilde F_n(k,j)$,
Lemmas~\ref{lem: product of orbits}, \ref{lem: Type B fine}, and~\ref{lem: extremal component and M-support} give
\[
\mc{Q}_c\subseteq\mc{Q}_k\cdot\mc{Q}_j
\subseteq\Mh_f(\pi_i)\cdot\Mh_f(\eta_j)
\subseteq\Mh_f([\pi_i\otimes\eta_j]).
\]
When $n$ is odd, the same argument applies with $k\in D_j$ and
$c\in\widetilde F_n(i,k)$.
\end{proof}

\begin{proposition}\label{prop: Type B full M-support}
Each of the following fibers has full $M$-support.
\begin{enumerate}[label=\textup{(\arabic*)}]
\item When $n$ is even and $0\le u\le r$,
$F_{\lambda_0}=\{[\pi_u\otimes\eta_v]:v=u,\ldots,r\}$.
\item When $n$ is even and $0\le u\le r-1$,
$F_{\lambda_0}=\{[\pi_v\otimes\eta_u]:v=u+1,\ldots,r\}$.
\item When $n$ is odd and $0\le u\le r$,
$F_{\lambda_0}=\{[\pi_u\otimes\eta_v]:v=u+1,\ldots,r+1\}$.
\item When $n$ is odd and $0\le u\le r$,
$F_{\lambda_0}=\{[\pi_v\otimes\eta_u]:v=u,\ldots,r\}$.
\end{enumerate}
\end{proposition}

\begin{proof}
Since $Z=\{I\}$, it suffices to show that $\Mh_f(F_{\lambda_0})$ contains every $\mc{Q}_c$.

In~(1) and~(4), we use $u\in D_u$ in
Lemma~\ref{lem: Type B extremal component M-support}. Then, by
Lemma~\ref{lem: union of orbits}, the support contains $\mc{Q}_c$ for every
\[
c\in\bigcup_{v=u}^r\widetilde F_n(u,v)
=\begin{cases}
E_n,&2u=n,\\
\{0,\ldots,n\},&2u<n.
\end{cases}
\]
If $2u=n$ in~(1), we also use $r-1\in D_r$ to obtain the odd indices, since
$\widetilde F_n(r-1,r)=O_n$.

In~(2) and~(3), the degree $v$ varies in the $\SO(n+1)$ factor.
Set $r'=\lceil n/2\rceil$, so that $r'=r$ in~(2) and $r'=r+1$ in~(3).
By Lemma~\ref{lem: Type B extremal component M-support},
the support contains $\mc{Q}_c$ for every
\[
c\in\bigcup_{v=u+1}^{r'}\ \bigcup_{j\in D_v}\widetilde F_n(u,j)
=\bigcup_{j=u}^{r'}\widetilde F_n(u,j)
\supseteq\bigcup_{j=u}^r\widetilde F_n(u,j)=\{0,\ldots,n\}.
\]
In both cases, $D_v=\{v-1,v\}$ and $2u<n$. The last equality follows
from Lemma~\ref{lem: union of orbits}, even at the endpoint $u=r$ in~(3).
\end{proof}

\newpage

%%%%%%%%%%%%%%%%%%%%%%%%%%%%%%%%%%%%%%%%%%%%%%%%%%%%%%%%%%%%%%%%%%%%%%%%%

\subsection{Type $C$}
For $G=\Sp(2n,\R)$, we have $K\simeq\U(n)$, and we identify $M$ with $\Mfull$ in the natural way. The $W(\g,\afr)$-orbits in $\Mh$ are the sets $\mc{P}_i$ for $i=0,\cdots,n$.

Since $Z=Z(G)\cap M=\{I,-I\}$, there are two $Z$-characters, $\tri$ and $\sgn$. We have
\[
\Mh_f^\tri=\bigcup_{i\in E_n}\mc{P}_i,\qquad
\Mh_f^\sgn=\bigcup_{i\in O_n}\mc{P}_i.
\]

\smallskip

% M-support of some basic K-types for type C
\begin{lemma}\label{lem: Type C fine}
$\mc{P}_i=\Mh_f(\pi_i)=\Mh_f(\pi_i^*)$.
\end{lemma}

\begin{proof}
The vectors $e_{j_1}\wedge\cdots\wedge e_{j_i}$ with
$1\le j_1<\cdots<j_i\le n$ form a basis of
$\pi_i=\bigwedge^i\mathbb C^n$. For $I=\{j_1,\ldots,j_i\}$, the matrix
$m=\operatorname{diag}(\epsilon_1,\ldots,\epsilon_n)\in M$ multiplies
the corresponding basis vector by
\[
\epsilon_{j_1}\cdots\epsilon_{j_i}=\delta_I(m).
\]
Thus $\Mh_f(\pi_i)=\mc{P}_i$. On the dual basis, $m$ acts by the reciprocals of these
eigenvalues. Since each eigenvalue is $1$ or $-1$, the same
characters occur in $\pi_i^*$.
\end{proof}

% M-support of extremal component for type C
\begin{lemma}\label{lem: Type C extremal component M-support}
For every $c\in F_n(i,j)$,
\[
\mc{P}_c\subseteq\Mh_f([\pi_i\otimes\pi_j])\text{ and }\mc{P}_c\subseteq\Mh_f([\pi_i\otimes\pi_j^*]).
\]
\end{lemma}

\begin{proof}
By Lemmas~\ref{lem: extremal component and M-support}, \ref{lem: product of orbits}, and~\ref{lem: Type C fine},
\[
\mc{P}_c\subseteq \mc{P}_i\cdot\mc{P}_j
\subseteq\Mh_f(\pi_i)\cdot\Mh_f(\pi_j)\subseteq\Mh_f([\pi_i\otimes\pi_j])
\]
for every $c\in F_n(i,j)$. The argument also applies to $\pi_j^*$ because $\Mh_f(\pi_j^*)=\Mh_f(\pi_j)$.
\end{proof}

\smallskip

\begin{proposition}\label{prop: Type C full M-support}
Each of the following fibers has full $M$-support.
\begin{enumerate}[label=\textup{(\arabic*)}]
\item For $0\le u\le\lfloor n/2\rfloor$,
$F_{\lambda_0}=\{[\pi_v\otimes\pi_u^*]:v=u,\ldots,n-u\}$.
\item For $0\le u\le\lfloor(n-1)/2\rfloor$,
$F_{\lambda_0}=\{[\pi_v\otimes\pi_{u+1}]:v=u+1,\ldots,n-u\}$.
\end{enumerate}
\end{proposition}

\begin{proof}
Set $u'=u$ in~(1) and $u'=u+1$ in~(2). In both cases, $v$ ranges from $u'$ to $n-u$.
The element $-I$ acts by $(-1)^{u'}$ on both $\pi_{u'}$ and $\pi_{u'}^*$, so it acts by
$(-1)^{v+u'}$ on the corresponding extremal component. If $u'=n-u$, only
$v=u'$ occurs. Otherwise, the range of $v$ contains two consecutive integers. Thus
\[
\chi(F_{\lambda_0})=\begin{cases}
\{\tri\},&u'=n-u,\\
\{\tri,\sgn\},&u'<n-u.
\end{cases}
\]
By Lemmas~\ref{lem: Type C extremal component M-support} and~\ref{lem: union of orbits},
$\Mh_f(F_{\lambda_0})$ contains $\mc{P}_c$ for every
\[
c\in\bigcup_{v=u'}^{n-u}F_n(u',v)=
\begin{cases}
E_n,&u'=n-u,\\
\{0,\ldots,n\},&u'<n-u.
\end{cases}
\]
In each case, $\Mh_f(F_{\lambda_0})$ contains every orbit $\mc{P}_c$ allowed by
$\chi(F_{\lambda_0})$. This proves the proposition.
\end{proof}

\vs

\clearpage

%%%%%%%%%%%%%%%%%%%%%%%%%%%%%%%%%%%%%%%%%%%%%%%%%%%%%%%%%%%%%%%%%%%%%%%%%%%%%%%%%%%%%%%%

\section{Exceptional Groups}\label{sec: exceptional groups}

Recall from the definition of full $M$-support (Definition~\ref{def: full M-support}) that if every $K$-type in $S$ has full $M$-support, then $S$ has full $M$-support.
In particular, if each $K$-type in a fiber $F_\lambda$ has full $M$-support, then $F_\lambda$ has full $M$-support.
Thus, to prove that all fibers have full $M$-support, we need only check those that contain a $K$-type without full $M$-support.

For each exceptional group in Section~\ref{sec: introduction}, we list all $K$-types in $F$ without full $M$-support and check the fibers that contain them.

To find these $K$-types in $F$, we use the effect of translation on $M$-support.
Proposition~\ref{prop: full M-support is preserved under certain translation} gives
\begin{equation}
\text{$\tau$ has full $M$-support and $\sigma$ has non-empty $M$-support} \Longrightarrow \text{$T_\sigma\tau$ has full $M$-support.}\tag{$\ast$}
\end{equation} 

\begin{itemize}[leftmargin=*]
\item 
For $G=E_{8(8)}$, $E_{7(7)}$, $E_{6(6)}$, $F_{4(4)}$, or $G_{2(2)}$, every $K$-type has nonempty $M$-support. Thus $(\ast)$ becomes
\begin{equation*}
\text{Suppose $\tau$ has full $M$-support, then $T_\sigma\tau$ has full $M$-support for any $\sigma\in\wh{K}$.}
\end{equation*}
In terms of highest weights, this means that
\begin{equation*}
    \text{$\tau$ has full $M$-support}\Longrightarrow\text{everyone in  $\mu^{-1}(L_\C+\mu(\tau))$ has full $M$-support}.
\end{equation*}
(Recall definitions in Section \ref{sec: lambda_a and height}: $L$ is the actual weight lattice of $K$, and $\mu:\wh{K}\to L_\C:=L\cap\C$ is a bijection sending a $K$-type to its highest weight.)

Let $U$ be a set of $K$-types, each with full $M$-support. Then every $K$-type without full $M$-support lies in $\mu^{-1}(C_U)$, where
\begin{equation*}
    C_U:=L_\C\setminus\bigcup_{\tau\in U}(L_\C+\mu(\tau)).
\end{equation*}
For each such $G$, we can choose $U$ so that $F\cap\mu^{-1}(C_U)$ is finite. Thus only finitely many $K$-types in $F$ lack full $M$-support, leaving only finitely many fibers to check.

\item
For $G=E_{6(2)}$, some $K$-types have empty $M$-support.
In fact, $\wh{M}^\chi=\varnothing$ whenever $\chi\neq\tri$. Thus every $K$-type with nontrivial $Z$-character has full $M$-support.
To find all $K$-types without full $M$-support, we may therefore restrict attention to $K$-types with trivial $Z$-character.
We adapt the preceding argument by replacing $L_\C$ with $L_\C^{\tri}=L_\C\cap L^{\tri}$.
For any $K$-type $\tau$ with trivial $Z$-character, we have
\begin{equation*}
    \text{$\tau$ has full $M$-support}\Longrightarrow\text{everyone in  $\mu^{-1}(L_\C^\tri+\mu(\tau))$ has full $M$-support}.
\end{equation*}
Since $L^\tri$ is a sublattice of $L$, the set $L_\C^\tri$ is closed under addition. Hence $L_\C^\tri+\mu(\tau)$ is contained in $L_\C^\tri$.
Let $U$ be a set of $K$-types, each with trivial $Z$-character and full $M$-support. Then every $K$-type without full $M$-support lies in $\mu^{-1}(C^\tri_U)$, where
\begin{equation*}
    C^\tri_U:=L_\C^\tri\setminus\bigcup_{\tau\in U}(L_\C^\tri+\mu(\tau)).
\end{equation*}
Again, we can choose $U$ so that $F\cap\mu^{-1}(C^\tri_U)$ is finite. Only finitely many $K$-types in $F$ can therefore lack full $M$-support, so we need to check only finitely many fibers.

\end{itemize}

For each group below, we choose a set $U$ of $K$-types, each with full $M$-support. For each $K$-type in $\mu^{-1}(C_U)\cap F$, we list the fiber containing it and verify that the fiber has full $M$-support. We also list the $K$-types in $\mu^{-1}(C_U)$ that lie outside $F$. 

We compute the $M$-supports using \texttt{atlas} \cite{AvLTV20}.
The command \texttt{all\_parameters\_gamma(G,0*rho(G))} returns the isomorphism classes of principal series representations $I(\delta,\nu)$ with $\delta$ fine and $\nu=0$. As explained in Section~\ref{sec: introduction}, each class corresponds to a $W(\g,\afr)$-orbit in $\wh{M}_f$.

\vs

%%%%%%%%%%%%%%%%%%%%%%%%%%%%%%%%%%%%%%%%%%%%%%%%%%%%%%%%%%%%%%%%%%%%%%%

\subsection{$G_{2(2)}$}
There are two $W(\g,\afr)$-orbits in $\wh{M}_f=\wh{M}$. The entries with indices $0,1$ in the output of \texttt{all\_parameters\_gamma(G,0*rho(G))} in \texttt{atlas} correspond to the orbits $O_{0},O_{1}$, respectively.
Since $Z$ is trivial, $\wh{M}_f^{tri}=O_{0}\cup O_{1}$.

\medskip

The $K$-types in $\mu^{-1}(C_U)$ are marked by $\star$.

\begingroup\footnotesize\setlength{\tabcolsep}{5pt}
\setlength{\LTpre}{6pt}\setlength{\LTpost}{0pt}\renewcommand{\arraystretch}{1.30}

\begin{longtable}{|c|c|}\hline
\makecell*{\textbf{Highest weight}\\\textbf{(in terms of $\omega^K_i$)}} & \textbf{Highest weight}\\\hline\endhead
$4\omega^K_2$ & $(0,4)$\\\hline
$\omega^K_1+\omega^K_2$ & $(1,1)$\\\hline
$4\omega^K_1$ & $(4,0)$\\\hline
\noalign{\nobreak\vskip 3pt}
\caption*{Highest weights of $K$-types in $U$}\\
\end{longtable}\endgroup

\begingroup\footnotesize\setlength{\tabcolsep}{5pt}
\setlength{\LTpre}{6pt}\setlength{\LTpost}{0pt}\renewcommand{\arraystretch}{1.30}
\begin{longtable}{|c|c|c|c|}\hline
\textbf{$\lambda$} & \makecell*{\textbf{Highest weight}\\\textbf{(in terms of $\omega^K_i$)}} & \textbf{Highest weight} & \textbf{$M$-support}\\\hline\endhead
$(0,0)$ & $0$ & $(0,0)\quad\star$ & $O_0$\\*\cline{2-4}
$\vphantom{0}$ & $2\omega^K_1$ & $(2,0)\quad\star$ & $O_1$\\\hline
\noalign{\nobreak\vskip 3pt}
\caption*{Fibers meeting $\mu^{-1}(C_U)\cap F$}\\
\end{longtable}\endgroup
\begingroup\footnotesize\setlength{\tabcolsep}{5pt}
\setlength{\LTpre}{6pt}\setlength{\LTpost}{0pt}\renewcommand{\arraystretch}{1.30}
\begin{longtable}{|c|c|c|}\hline
\makecell*{\textbf{Highest weight}\\\textbf{(in terms of $\omega^K_i$)}} & \textbf{Highest weight} & \textbf{$M$-support}\\\hline\endhead
$2\omega^K_2$ & $(0,2)\quad\star$ & $O_1$\\\hline
\noalign{\nobreak\vskip 3pt}
\caption*{$K$-types in $\mu^{-1}(C_U)$ but not in $F$}\\
\end{longtable}\endgroup

%%%%%%%%%%%%%%%%%%%%%%%%%%%%%%%%%%%%%%%%%%%%%%%%%%%%%%%%%%%%%%%%%%%%%%%%%%%
\clearpage
\subsection{$F_{4(4)}$}
There are three $W(\g,\afr)$-orbits in $\wh{M}_f=\wh{M}$. The entries with indices $0,1,2$ in the output of \texttt{all\_parameters\_gamma(G,0*rho(G))} in \texttt{atlas} correspond to the orbits $O_{0},O_{1},O_{2}$, respectively.
Since $Z$ is trivial, $\wh{M}_f^{tri}=O_{0}\cup O_{1}\cup O_{2}$.

\begingroup\footnotesize\setlength{\tabcolsep}{5pt}
\setlength{\LTpre}{6pt}\setlength{\LTpost}{0pt}\renewcommand{\arraystretch}{1.30}
% Atlas support $I_0,\;I_1,\;I_2$ in every row.
\begin{longtable}{|c|c|}\hline
\makecell*{\textbf{Highest weight}\\\textbf{(in terms of $\omega^K_i$)}} & \textbf{Highest weight}\\\hline\endhead
$\omega^K_2+4\omega^K_4$ & $(1,1,0;4)$\\\hline
$\omega^K_3+\omega^K_4$ & $(1,1,1;1)$\\\hline
$2\omega^K_1+2\omega^K_4$ & $(2,0,0;2)$\\\hline
$\omega^K_1+\omega^K_2+\omega^K_4$ & $(2,1,0;1)$\\\hline
$\omega^K_1+\omega^K_3$ & $(2,1,1;0)$\\\hline
$2\omega^K_2$ & $(2,2,0;0)$\\\hline
$2\omega^K_3$ & $(2,2,2;0)$\\\hline
$3\omega^K_1+\omega^K_4$ & $(3,0,0;1)$\\\hline
$2\omega^K_1+\omega^K_2$ & $(3,1,0;0)$\\\hline
$4\omega^K_1$ & $(4,0,0;0)$\\\hline
\noalign{\nobreak\vskip 3pt}
\caption*{Highest weights of $K$-types in $U$}\\
\end{longtable}\endgroup

Here $C_U$ is infinite, but $\mu^{-1}(C_U)\cap F$ is finite.
More precisely, $C_U$ consists of two strings and three additional points.
\[
\begin{aligned}C_U&=\{(0,0,0;2n):n\ge0\}\sqcup\{(1,0,0;2n+1):n\ge0\}
\\&\quad\sqcup\{(1,1,0;0),(1,1,0;2),(2,0,0;0)\}.\end{aligned}
\]

\begingroup\footnotesize\setlength{\tabcolsep}{5pt}
\setlength{\LTpre}{6pt}\setlength{\LTpost}{0pt}\renewcommand{\arraystretch}{1.30}
\begin{longtable}{|c|c|c|c|}\hline
\textbf{$\lambda$} & \makecell*{\textbf{Highest weight}\\\textbf{(in terms of $\omega^K_i$)}} & \textbf{Highest weight} & \textbf{$M$-support}\\\hline\endhead
$(0,0,0;0)$ & $0$ & $(0,0,0;0)\quad\star$ & $O_0$\\*\cline{2-4}
$\vphantom{0}$ & $2\omega^K_4$ & $(0,0,0;2)\quad\star$ & $O_1$\\*\cline{2-4}
$\vphantom{0}$ & $\omega^K_1+\omega^K_4$ & $(1,0,0;1)\quad\star$ & $O_2$\\\hline
$(\tfrac{1}{2},\tfrac{1}{2},0;0)$ & $\omega^K_2$ & $(1,1,0;0)\quad\star$ & $O_0\sqcup O_2$\\*\cline{2-4}
$\vphantom{0}$ & $2\omega^K_1$ & $(2,0,0;0)\quad\star$ & $O_1\sqcup O_2$\\\hline
$(\tfrac{1}{2},\tfrac{1}{2},\tfrac{1}{2};\tfrac{1}{2})$ & $\omega^K_2+2\omega^K_4$ & $(1,1,0;2)\quad\star$ & $O_1\sqcup O_2$\\*\cline{2-4}
$\vphantom{0}$ & $\omega^K_3+\omega^K_4$ & $(1,1,1;1)$ & $O_0\sqcup O_1\sqcup O_2$\\\hline
\noalign{\nobreak\vskip 3pt}
\caption*{Fibers meeting $\mu^{-1}(C_U)\cap F$}\\
\end{longtable}\endgroup

\begingroup\footnotesize\setlength{\tabcolsep}{5pt}
\setlength{\LTpre}{6pt}\setlength{\LTpost}{0pt}\renewcommand{\arraystretch}{1.30}
\begin{longtable}{|c|c|c|c|}\hline
\textbf{Range} & \makecell*{\textbf{Highest weight}\\\textbf{(in terms of $\omega^K_i$)}} & \textbf{Highest weight} & \textbf{$M$-support}\\\hline\endhead
$n\ge 2$ & $2n\omega^K_4$ & $(0,0,0;2n)\quad\star$ & $O_0\sqcup O_1$\\\hline
$n\ge 1$ & $\omega^K_1+(2n+1)\omega^K_4$ & $(1,0,0;2n+1)\quad\star$ & $O_2$\\\hline
\noalign{\nobreak\vskip 3pt}
\caption*{$K$-types in $\mu^{-1}(C_U)$ but not in $F$}\\
\end{longtable}\endgroup

%%%%%%%%%%%%%%%%%%%%%%%%%%%%%%%%%%%%%%%%%%%%%%%%%%%%

\clearpage
\subsection{$E_{6(6)}$}
There are three $W(\g,\afr)$-orbits in $\wh{M}_f=\wh{M}$. The entries with indices $0,1,2$ in the output of \texttt{all\_parameters\_gamma(G,0*rho(G))} in \texttt{atlas} correspond to the orbits $O_{0},O_{1},O_{2}$, respectively.
Since $Z$ is trivial, $\wh{M}_f^{tri}=O_{0}\cup O_{1}\cup O_{2}$.

\begingroup\footnotesize\setlength{\tabcolsep}{5pt}
\setlength{\LTpre}{6pt}\setlength{\LTpost}{0pt}\renewcommand{\arraystretch}{1.29}
% Atlas support $I_0,\;I_1,\;I_2$ in every row.
\begin{longtable}{|c|c|}\hline
\makecell*{\textbf{Highest weight}\\\textbf{(in terms of $\omega^K_i$)}} & \textbf{Highest weight}\\\hline\endhead
$2\omega^K_2$ & $(2,2,0,0)$\\\hline
$2\omega^K_3$ & $(2,2,2,0)$\\\hline
$2\omega^K_4$ & $(2,2,2,2)$\\\hline
$2\omega^K_1+\omega^K_4$ & $(3,1,1,1)$\\\hline
$\omega^K_1+\omega^K_2+\omega^K_3$ & $(3,2,1,0)$\\\hline
$\omega^K_1+\omega^K_3+\omega^K_4$ & $(3,2,2,1)$\\\hline
$4\omega^K_1$ & $(4,0,0,0)$\\\hline
$3\omega^K_1+\omega^K_3$ & $(4,1,1,0)$\\\hline
\noalign{\nobreak\vskip 3pt}
\caption*{Highest weights of $K$-types in $U$}\\
\end{longtable}\endgroup

\begingroup\footnotesize\setlength{\tabcolsep}{5pt}
\setlength{\LTpre}{6pt}\setlength{\LTpost}{0pt}\renewcommand{\arraystretch}{1.29}
\begin{longtable}{|c|c|c|c|}\hline
\textbf{$\lambda$} & \makecell*{\textbf{Highest weight}\\\textbf{(in terms of $\omega^K_i$)}} & \textbf{Highest weight} & \textbf{$M$-support}\\\hline\endhead
$(0,0,0,0)$ & $0$ & $(0,0,0,0)\quad\star$ & $O_0$\\*\cline{2-4}
$\vphantom{0}$ & $\omega^K_2$ & $(1,1,0,0)\quad\star$ & $O_1$\\*\cline{2-4}
$\vphantom{0}$ & $2\omega^K_1$ & $(2,0,0,0)\quad\star$ & $O_2$\\\hline
$(1,1,0,0)$ & $2\omega^K_2$ & $(2,2,0,0)$ & $O_0\sqcup O_1\sqcup O_2$\\*\cline{2-4}
$\vphantom{0}$ & $2\omega^K_1+\omega^K_2$ & $(3,1,0,0)\quad\star$ & $O_1\sqcup O_2$\\\hline
$(\tfrac{1}{2},\tfrac{1}{2},\tfrac{1}{2},\tfrac{1}{2})$ & $\omega^K_4$ & $(1,1,1,1)\quad\star$ & $O_0\sqcup O_2$\\*\cline{2-4}
$\vphantom{0}$ & $\omega^K_1+\omega^K_3$ & $(2,1,1,0)\quad\star$ & $O_1\sqcup O_2$\\\hline
$(1,1,1,1)$ & $\omega^K_2+\omega^K_4$ & $(2,2,1,1)\quad\star$ & $O_1\sqcup O_2$\\*\cline{2-4}
$\vphantom{0}$ & $2\omega^K_1+\omega^K_4$ & $(3,1,1,1)$ & $O_0\sqcup O_1\sqcup O_2$\\\hline
\noalign{\nobreak\vskip 3pt}
\caption*{Fibers meeting $\mu^{-1}(C_U)\cap F$}\\
\end{longtable}\endgroup

Here every $K$-type in $\mu^{-1}(C_U)$ belongs to $F$.

%%%%%%%%%%%%%%%%%%%%%%%%%%%%%%%%%%%%%%%%%%%%%%%%%%%%

\clearpage
\subsection{$E_{7(7)}$}
The four $W(\g,\afr)$-orbits in $\wh{M}_f=\wh{M}$ are $O_0,O_{12},O_3,O_{45}$.
The corresponding index sets in the \texttt{atlas} list
\texttt{all\_parameters\_gamma(G,0*rho(G))} are, respectively,
$\{0\},\{1,2\},\{3\},\{4,5\}$.
The group $Z$ has order 2. Write $\wh{Z}=\{tri,sgn\}$. Then $\wh{M}_f^{tri}=O_{0}\cup O_{3}$ and $\wh{M}_f^{sgn}=O_{12}\cup O_{45}$.

\begingroup\footnotesize\setlength{\tabcolsep}{5pt}
\setlength{\LTpre}{6pt}\setlength{\LTpost}{0pt}\renewcommand{\arraystretch}{1.33}
% Atlas support $I_0,\;I_3$ in rows 1, 2, 3, 8, 9, 15, 18, 22.
% Atlas support $I_1,\;I_2,\;I_4,\;I_5$ in rows 4, 5, 6, 7, 10, 11, 12, 13, 14, 16, 17, 19, 20, 21.
\begin{longtable}{|c|c|}\hline
\makecell*{\textbf{Highest weight}\\\textbf{(in terms of $\omega^K_i$)}} & \textbf{Highest weight}\\\hline\endhead
$\omega^K_4$ & $(\tfrac{1}{2},\tfrac{1}{2},\tfrac{1}{2},\tfrac{1}{2},-\tfrac{1}{2},-\tfrac{1}{2};-\tfrac{1}{2},-\tfrac{1}{2})$\\\hline
$2\omega^K_6$ & $(\tfrac{1}{2},\tfrac{1}{2},\tfrac{1}{2},\tfrac{1}{2},\tfrac{1}{2},\tfrac{1}{2};-\tfrac{3}{2},-\tfrac{3}{2})$\\\hline
$4\omega^K_7$ & $(\tfrac{1}{2},\tfrac{1}{2},\tfrac{1}{2},\tfrac{1}{2},\tfrac{1}{2},\tfrac{1}{2};\tfrac{1}{2},-\tfrac{7}{2})$\\\hline
$\omega^K_3+\omega^K_7$ & $(\tfrac{3}{4},\tfrac{3}{4},\tfrac{3}{4},-\tfrac{1}{4},-\tfrac{1}{4},-\tfrac{1}{4};-\tfrac{1}{4},-\tfrac{5}{4})$\\\hline
$2\omega^K_5$ & $(\tfrac{3}{4},\tfrac{3}{4},\tfrac{3}{4},\tfrac{3}{4},\tfrac{3}{4},-\tfrac{5}{4};-\tfrac{5}{4},-\tfrac{5}{4})$\\\hline
$\omega^K_5+\omega^K_6+\omega^K_7$ & $(\tfrac{3}{4},\tfrac{3}{4},\tfrac{3}{4},\tfrac{3}{4},\tfrac{3}{4},-\tfrac{1}{4};-\tfrac{5}{4},-\tfrac{9}{4})$\\\hline
$\omega^K_5+3\omega^K_7$ & $(\tfrac{3}{4},\tfrac{3}{4},\tfrac{3}{4},\tfrac{3}{4},\tfrac{3}{4},-\tfrac{1}{4};-\tfrac{1}{4},-\tfrac{13}{4})$\\\hline
$\omega^K_2+\omega^K_6$ & $(1,1,0,0,0,0;-1,-1)$\\\hline
$\omega^K_3+\omega^K_5$ & $(1,1,1,0,0,-1;-1,-1)$\\\hline
$\omega^K_1+\omega^K_5$ & $(\tfrac{5}{4},\tfrac{1}{4},\tfrac{1}{4},\tfrac{1}{4},\tfrac{1}{4},-\tfrac{3}{4};-\tfrac{3}{4},-\tfrac{3}{4})$\\\hline
$\omega^K_1+\omega^K_6+\omega^K_7$ & $(\tfrac{5}{4},\tfrac{1}{4},\tfrac{1}{4},\tfrac{1}{4},\tfrac{1}{4},\tfrac{1}{4};-\tfrac{3}{4},-\tfrac{7}{4})$\\\hline
$\omega^K_1+3\omega^K_7$ & $(\tfrac{5}{4},\tfrac{1}{4},\tfrac{1}{4},\tfrac{1}{4},\tfrac{1}{4},\tfrac{1}{4};\tfrac{1}{4},-\tfrac{11}{4})$\\\hline
$\omega^K_2+\omega^K_5+\omega^K_7$ & $(\tfrac{5}{4},\tfrac{5}{4},\tfrac{1}{4},\tfrac{1}{4},\tfrac{1}{4},-\tfrac{3}{4};-\tfrac{3}{4},-\tfrac{7}{4})$\\\hline
$2\omega^K_3$ & $(\tfrac{5}{4},\tfrac{5}{4},\tfrac{5}{4},-\tfrac{3}{4},-\tfrac{3}{4},-\tfrac{3}{4};-\tfrac{3}{4},-\tfrac{3}{4})$\\\hline
$2\omega^K_2$ & $(\tfrac{3}{2},\tfrac{3}{2},-\tfrac{1}{2},-\tfrac{1}{2},-\tfrac{1}{2},-\tfrac{1}{2};-\tfrac{1}{2},-\tfrac{1}{2})$\\\hline
$\omega^K_1+\omega^K_2+\omega^K_7$ & $(\tfrac{7}{4},\tfrac{3}{4},-\tfrac{1}{4},-\tfrac{1}{4},-\tfrac{1}{4},-\tfrac{1}{4};-\tfrac{1}{4},-\tfrac{5}{4})$\\\hline
$\omega^K_1+\omega^K_3+\omega^K_6$ & $(\tfrac{7}{4},\tfrac{3}{4},\tfrac{3}{4},-\tfrac{1}{4},-\tfrac{1}{4},-\tfrac{1}{4};-\tfrac{5}{4},-\tfrac{5}{4})$\\\hline
$2\omega^K_1+2\omega^K_7$ & $(2,0,0,0,0,0;0,-2)$\\\hline
$\omega^K_1+\omega^K_2+\omega^K_3$ & $(\tfrac{9}{4},\tfrac{5}{4},\tfrac{1}{4},-\tfrac{3}{4},-\tfrac{3}{4},-\tfrac{3}{4};-\tfrac{3}{4},-\tfrac{3}{4})$\\\hline
$3\omega^K_1+\omega^K_7$ & $(\tfrac{11}{4},-\tfrac{1}{4},-\tfrac{1}{4},-\tfrac{1}{4},-\tfrac{1}{4},-\tfrac{1}{4};-\tfrac{1}{4},-\tfrac{5}{4})$\\\hline
$3\omega^K_1+\omega^K_3$ & $(\tfrac{13}{4},\tfrac{1}{4},\tfrac{1}{4},-\tfrac{3}{4},-\tfrac{3}{4},-\tfrac{3}{4};-\tfrac{3}{4},-\tfrac{3}{4})$\\\hline
$4\omega^K_1$ & $(\tfrac{7}{2},-\tfrac{1}{2},-\tfrac{1}{2},-\tfrac{1}{2},-\tfrac{1}{2},-\tfrac{1}{2};-\tfrac{1}{2},-\tfrac{1}{2})$\\\hline
\noalign{\nobreak\vskip 3pt}
\caption*{Highest weights of $K$-types in $U$}\\
\end{longtable}\endgroup
\clearpage

\begingroup\footnotesize\setlength{\tabcolsep}{5pt}
\setlength{\LTpre}{6pt}\setlength{\LTpost}{0pt}\renewcommand{\arraystretch}{1.5}
\begin{longtable}{|c|c|c|c|}\hline
\textbf{$\lambda$} & \makecell*{\textbf{Highest weight}\\\textbf{(in terms of $\omega^K_i$)}} & \textbf{Highest weight} & \textbf{$M$-support}\\\hline\endhead
$(0,0,0,0,0,0;0,0)$ & $0$ & $(0,0,0,0,0,0;0,0)\quad\star$ & $O_0$\\*\cline{2-4}
$\vphantom{0}$ & $\omega^K_2$ & $(\tfrac{3}{4},\tfrac{3}{4},-\tfrac{1}{4},-\tfrac{1}{4},-\tfrac{1}{4},-\tfrac{1}{4};-\tfrac{1}{4},-\tfrac{1}{4})\quad\star$ & $O_{12}$\\*\cline{2-4}
$\vphantom{0}$ & $\omega^K_1+\omega^K_7$ & $(1,0,0,0,0,0;0,-1)\quad\star$ & $O_3$\\*\cline{2-4}
$\vphantom{0}$ & $2\omega^K_1$ & $(\tfrac{7}{4},-\tfrac{1}{4},-\tfrac{1}{4},-\tfrac{1}{4},-\tfrac{1}{4},-\tfrac{1}{4};-\tfrac{1}{4},-\tfrac{1}{4})\quad\star$ & $O_{45}$\\\hline
$(\tfrac{3}{4},\tfrac{3}{4},-\tfrac{1}{4},-\tfrac{1}{4},-\tfrac{1}{4},-\tfrac{1}{4};-\tfrac{1}{4},-\tfrac{1}{4})$ & $2\omega^K_2$ & $(\tfrac{3}{2},\tfrac{3}{2},-\tfrac{1}{2},-\tfrac{1}{2},-\tfrac{1}{2},-\tfrac{1}{2};-\tfrac{1}{2},-\tfrac{1}{2})$ & $O_0\sqcup O_3$\\*\cline{2-4}
$\vphantom{0}$ & $2\omega^K_1+\omega^K_2$ & $(\tfrac{5}{2},\tfrac{1}{2},-\tfrac{1}{2},-\tfrac{1}{2},-\tfrac{1}{2},-\tfrac{1}{2};-\tfrac{1}{2},-\tfrac{1}{2})\quad\star$ & $O_3$\\\hline
$(\tfrac{1}{2},\tfrac{1}{2},0,0,0,0;-\tfrac{1}{2},-\tfrac{1}{2})$ & $\omega^K_2+\omega^K_6$ & $(1,1,0,0,0,0;-1,-1)$ & $O_0\sqcup O_3$\\*\cline{2-4}
$\vphantom{0}$ & $\omega^K_1+\omega^K_2+\omega^K_7$ & $(\tfrac{7}{4},\tfrac{3}{4},-\tfrac{1}{4},-\tfrac{1}{4},-\tfrac{1}{4},-\tfrac{1}{4};-\tfrac{1}{4},-\tfrac{5}{4})$ & $O_{12}\sqcup O_{45}$\\*\cline{2-4}
$\vphantom{0}$ & $2\omega^K_1+\omega^K_6$ & $(2,0,0,0,0,0;-1,-1)\quad\star$ & $O_3$\\\hline
$(\tfrac{1}{4},\tfrac{1}{4},\tfrac{1}{4},\tfrac{1}{4},-\tfrac{1}{4},-\tfrac{1}{4};-\tfrac{1}{4},-\tfrac{1}{4})$ & $\omega^K_4$ & $(\tfrac{1}{2},\tfrac{1}{2},\tfrac{1}{2},\tfrac{1}{2},-\tfrac{1}{2},-\tfrac{1}{2};-\tfrac{1}{2},-\tfrac{1}{2})$ & $O_0\sqcup O_3$\\*\cline{2-4}
$\vphantom{0}$ & $\omega^K_1+\omega^K_5$ & $(\tfrac{5}{4},\tfrac{1}{4},\tfrac{1}{4},\tfrac{1}{4},\tfrac{1}{4},-\tfrac{3}{4};-\tfrac{3}{4},-\tfrac{3}{4})$ & $O_{12}\sqcup O_{45}$\\*\cline{2-4}
$\vphantom{0}$ & $\omega^K_1+\omega^K_3$ & $(\tfrac{3}{2},\tfrac{1}{2},\tfrac{1}{2},-\tfrac{1}{2},-\tfrac{1}{2},-\tfrac{1}{2};-\tfrac{1}{2},-\tfrac{1}{2})\quad\star$ & $O_3$\\\hline
\noalign{\nobreak\vskip 3pt}
\caption*{Fibers meeting $\mu^{-1}(C_U)\cap F$}\\
\end{longtable}\endgroup

\begingroup\footnotesize\setlength{\tabcolsep}{5pt}
\setlength{\LTpre}{6pt}\setlength{\LTpost}{0pt}\renewcommand{\arraystretch}{1.5}
\begin{longtable}{|c|c|c|}\hline
\makecell*{\textbf{Highest weight}\\\textbf{(in terms of $\omega^K_i$)}} & \textbf{Highest weight} & \textbf{$M$-support}\\\hline\endhead
$\omega^K_6$ & $(\tfrac{1}{4},\tfrac{1}{4},\tfrac{1}{4},\tfrac{1}{4},\tfrac{1}{4},\tfrac{1}{4};-\tfrac{3}{4},-\tfrac{3}{4})\quad\star$ & $O_{12}$\\\hline
$2\omega^K_7$ & $(\tfrac{1}{4},\tfrac{1}{4},\tfrac{1}{4},\tfrac{1}{4},\tfrac{1}{4},\tfrac{1}{4};\tfrac{1}{4},-\tfrac{7}{4})\quad\star$ & $O_{45}$\\\hline
$\omega^K_5+\omega^K_7$ & $(\tfrac{1}{2},\tfrac{1}{2},\tfrac{1}{2},\tfrac{1}{2},\tfrac{1}{2},-\tfrac{1}{2};-\tfrac{1}{2},-\tfrac{3}{2})\quad\star$ & $O_3$\\\hline
$\omega^K_6+2\omega^K_7$ & $(\tfrac{1}{2},\tfrac{1}{2},\tfrac{1}{2},\tfrac{1}{2},\tfrac{1}{2},\tfrac{1}{2};-\tfrac{1}{2},-\tfrac{5}{2})\quad\star$ & $O_3$\\\hline
$\omega^K_2+2\omega^K_7$ & $(1,1,0,0,0,0;0,-2)\quad\star$ & $O_3$\\\hline
\noalign{\nobreak\vskip 3pt}
\caption*{$K$-types in $\mu^{-1}(C_U)$ but not in $F$}\\
\end{longtable}\endgroup

%%%%%%%%%%%%%%%%%%%%%%%%%%%%%%%%%%%%%%%%%%%%%%%%%%%%%%%%%%%%%

\clearpage
\subsection{$E_{8(8)}$}
There are three $W(\g,\afr)$-orbits in $\wh{M}_f=\wh{M}$. The entries with indices $0,1,2$ in the output of \texttt{all\_parameters\_gamma(G,0*rho(G))} in \texttt{atlas} correspond to the orbits $O_{0},O_{1},O_{2}$, respectively.
Since $Z$ is trivial, $\wh{M}_f^{tri}=O_{0}\cup O_{1}\cup O_{2}$.

\begingroup\footnotesize\setlength{\tabcolsep}{5pt}
\setlength{\LTpre}{6pt}\setlength{\LTpost}{0pt}\renewcommand{\arraystretch}{1.26}
% Atlas support $I_0,\;I_1,\;I_2$ in every row.
\begin{longtable}{|c|c|}\hline
\makecell*{\textbf{Highest weight}\\\textbf{(in terms of $\omega^K_i$)}} & \textbf{Highest weight}\\\hline\endhead
$\omega^K_4$ & $(1,1,1,1,0,0,0,0)$\\\hline
$\omega^K_6$ & $(1,1,1,1,1,1,0,0)$\\\hline
$2\omega^K_8$ & $(1,1,1,1,1,1,1,1)$\\\hline
$\omega^K_2+\omega^K_8$ & $(\tfrac{3}{2},\tfrac{3}{2},\tfrac{1}{2},\tfrac{1}{2},\tfrac{1}{2},\tfrac{1}{2},\tfrac{1}{2},\tfrac{1}{2})$\\\hline
$\omega^K_3+\omega^K_7$ & $(\tfrac{3}{2},\tfrac{3}{2},\tfrac{3}{2},\tfrac{1}{2},\tfrac{1}{2},\tfrac{1}{2},\tfrac{1}{2},-\tfrac{1}{2})$\\\hline
$\omega^K_5+\omega^K_7$ & $(\tfrac{3}{2},\tfrac{3}{2},\tfrac{3}{2},\tfrac{3}{2},\tfrac{3}{2},\tfrac{1}{2},\tfrac{1}{2},-\tfrac{1}{2})$\\\hline
$2\omega^K_7+\omega^K_8$ & $(\tfrac{3}{2},\tfrac{3}{2},\tfrac{3}{2},\tfrac{3}{2},\tfrac{3}{2},\tfrac{3}{2},\tfrac{3}{2},-\tfrac{1}{2})$\\\hline
$\omega^K_1+\omega^K_5$ & $(2,1,1,1,1,0,0,0)$\\\hline
$\omega^K_1+\omega^K_7+\omega^K_8$ & $(2,1,1,1,1,1,1,0)$\\\hline
$2\omega^K_2$ & $(2,2,0,0,0,0,0,0)$\\\hline
$\omega^K_2+2\omega^K_7$ & $(2,2,1,1,1,1,1,-1)$\\\hline
$2\omega^K_3$ & $(2,2,2,0,0,0,0,0)$\\\hline
$\omega^K_3+\omega^K_5$ & $(2,2,2,1,1,0,0,0)$\\\hline
$2\omega^K_5$ & $(2,2,2,2,2,0,0,0)$\\\hline
$4\omega^K_7$ & $(2,2,2,2,2,2,2,-2)$\\\hline
$\omega^K_1+\omega^K_2+\omega^K_7$ & $(\tfrac{5}{2},\tfrac{3}{2},\tfrac{1}{2},\tfrac{1}{2},\tfrac{1}{2},\tfrac{1}{2},\tfrac{1}{2},-\tfrac{1}{2})$\\\hline
$\omega^K_1+\omega^K_3+\omega^K_8$ & $(\tfrac{5}{2},\tfrac{3}{2},\tfrac{3}{2},\tfrac{1}{2},\tfrac{1}{2},\tfrac{1}{2},\tfrac{1}{2},\tfrac{1}{2})$\\\hline
$\omega^K_1+3\omega^K_7$ & $(\tfrac{5}{2},\tfrac{3}{2},\tfrac{3}{2},\tfrac{3}{2},\tfrac{3}{2},\tfrac{3}{2},\tfrac{3}{2},-\tfrac{3}{2})$\\\hline
$2\omega^K_1+2\omega^K_7$ & $(3,1,1,1,1,1,1,-1)$\\\hline
$\omega^K_1+\omega^K_2+\omega^K_3$ & $(3,2,1,0,0,0,0,0)$\\\hline
$3\omega^K_1+\omega^K_7$ & $(\tfrac{7}{2},\tfrac{1}{2},\tfrac{1}{2},\tfrac{1}{2},\tfrac{1}{2},\tfrac{1}{2},\tfrac{1}{2},-\tfrac{1}{2})$\\\hline
$4\omega^K_1$ & $(4,0,0,0,0,0,0,0)$\\\hline
$3\omega^K_1+\omega^K_3$ & $(4,1,1,0,0,0,0,0)$\\\hline
\noalign{\nobreak\vskip 3pt}
\caption*{Highest weights of $K$-types in $U$}\\
\end{longtable}\endgroup
\clearpage

\begingroup\footnotesize\setlength{\tabcolsep}{5pt}
\setlength{\LTpre}{6pt}\setlength{\LTpost}{0pt}\renewcommand{\arraystretch}{1.5}
\begin{longtable}{|c|c|c|c|}\hline
\textbf{$\lambda$} & \makecell*{\textbf{Highest weight}\\\textbf{(in terms of $\omega^K_i$)}} & \textbf{Highest weight} & \textbf{$M$-support}\\\hline\endhead
$(0,0,0,0,0,0,0,0)$ & $0$ & $(0,0,0,0,0,0,0,0)\quad\star$ & $O_0$\\*\cline{2-4}
$\vphantom{0}$ & $\omega^K_2$ & $(1,1,0,0,0,0,0,0)\quad\star$ & $O_1$\\*\cline{2-4}
$\vphantom{0}$ & $2\omega^K_1$ & $(2,0,0,0,0,0,0,0)\quad\star$ & $O_2$\\\hline
$(\tfrac{1}{4},\tfrac{1}{4},\tfrac{1}{4},\tfrac{1}{4},\tfrac{1}{4},\tfrac{1}{4},\tfrac{1}{4},\tfrac{1}{4})$ & $\omega^K_8$ & $(\tfrac{1}{2},\tfrac{1}{2},\tfrac{1}{2},\tfrac{1}{2},\tfrac{1}{2},\tfrac{1}{2},\tfrac{1}{2},\tfrac{1}{2})\quad\star$ & $O_0\sqcup O_1$\\*\cline{2-4}
$\vphantom{0}$ & $\omega^K_1+\omega^K_7$ & $(\tfrac{3}{2},\tfrac{1}{2},\tfrac{1}{2},\tfrac{1}{2},\tfrac{1}{2},\tfrac{1}{2},\tfrac{1}{2},-\tfrac{1}{2})\quad\star$ & $O_1\sqcup O_2$\\\hline
$(\tfrac{1}{2},\tfrac{1}{2},\tfrac{1}{2},\tfrac{1}{2},\tfrac{1}{2},\tfrac{1}{2},\tfrac{1}{2},\tfrac{1}{2})$ & $\omega^K_2+\omega^K_8$ & $(\tfrac{3}{2},\tfrac{3}{2},\tfrac{1}{2},\tfrac{1}{2},\tfrac{1}{2},\tfrac{1}{2},\tfrac{1}{2},\tfrac{1}{2})$ & $O_0\sqcup O_1\sqcup O_2$\\*\cline{2-4}
$\vphantom{0}$ & $2\omega^K_1+\omega^K_8$ & $(\tfrac{5}{2},\tfrac{1}{2},\tfrac{1}{2},\tfrac{1}{2},\tfrac{1}{2},\tfrac{1}{2},\tfrac{1}{2},\tfrac{1}{2})\quad\star$ & $O_1\sqcup O_2$\\\hline
$(\tfrac{3}{4},\tfrac{3}{4},\tfrac{1}{4},\tfrac{1}{4},\tfrac{1}{4},\tfrac{1}{4},\tfrac{1}{4},\tfrac{1}{4})$ & $2\omega^K_2$ & $(2,2,0,0,0,0,0,0)$ & $O_0\sqcup O_1\sqcup O_2$\\*\cline{2-4}
$\vphantom{0}$ & $2\omega^K_1+\omega^K_2$ & $(3,1,0,0,0,0,0,0)\quad\star$ & $O_1\sqcup O_2$\\\hline
$(\tfrac{1}{2},\tfrac{1}{2},\tfrac{1}{2},\tfrac{1}{2},0,0,0,0)$ & $\omega^K_4$ & $(1,1,1,1,0,0,0,0)$ & $O_0\sqcup O_1\sqcup O_2$\\*\cline{2-4}
$\vphantom{0}$ & $\omega^K_1+\omega^K_3$ & $(2,1,1,0,0,0,0,0)\quad\star$ & $O_1\sqcup O_2$\\\hline
\noalign{\nobreak\vskip 3pt}
\caption*{Fibers meeting $\mu^{-1}(C_U)\cap F$}\\
\end{longtable}\endgroup

\begingroup\footnotesize\setlength{\tabcolsep}{5pt}
\setlength{\LTpre}{6pt}\setlength{\LTpost}{0pt}\renewcommand{\arraystretch}{1.5}
\begin{longtable}{|c|c|c|}\hline
\makecell*{\textbf{Highest weight}\\\textbf{(in terms of $\omega^K_i$)}} & \textbf{Highest weight} & \textbf{$M$-support}\\\hline\endhead
$2\omega^K_7$ & $(1,1,1,1,1,1,1,-1)\quad\star$ & $O_1\sqcup O_2$\\\hline
\noalign{\nobreak\vskip 3pt}
\caption*{$K$-types in $\mu^{-1}(C_U)$ but not in $F$}\\
\end{longtable}\endgroup

%%%%%%%%%%%%%%%%%%%%%%%%%%%%%%%%%%%%%%%%%%%%%%%%%%%%%%%%%

\clearpage
\subsection{$E_{6(2)}$}
There are two $W(\g,\afr)$-orbits in $\wh{M}_f$. The entries with indices $0,1$ in the output of \texttt{all\_parameters\_gamma(G,0*rho(G))} in \texttt{atlas} correspond to the orbits $O_{0},O_{1}$, respectively.
The group $Z$ has order 3. We have $\wh{M}_f^{tri}=O_{0}\cup O_{1}$. Moreover, $\wh{M}_f^{\chi}=\varnothing$ whenever $\chi\neq\tri$.

\begingroup\footnotesize\setlength{\tabcolsep}{5pt}
\setlength{\LTpre}{6pt}\setlength{\LTpost}{0pt}\renewcommand{\arraystretch}{1.5}
% Atlas support $I_0,\;I_1$ in every row.
\begin{longtable}{|c|c|}\hline
\makecell*{\textbf{Highest weight}\\\textbf{(in terms of $\omega^K_i$)}} & \textbf{Highest weight}\\\hline\endhead
$4\omega^K_6$ & $(0,0,0,0,0,0;2,-2)$\\\hline
$\omega^K_3+\omega^K_6$ & $(\tfrac{1}{2},\tfrac{1}{2},\tfrac{1}{2},-\tfrac{1}{2},-\tfrac{1}{2},-\tfrac{1}{2};\tfrac{1}{2},-\tfrac{1}{2})$\\\hline
$\omega^K_4+\omega^K_5+\omega^K_6$ & $(\tfrac{1}{2},\tfrac{1}{2},\tfrac{1}{2},\tfrac{1}{2},-\tfrac{1}{2},-\tfrac{3}{2};\tfrac{1}{2},-\tfrac{1}{2})$\\\hline
$3\omega^K_5+\omega^K_6$ & $(\tfrac{1}{2},\tfrac{1}{2},\tfrac{1}{2},\tfrac{1}{2},\tfrac{1}{2},-\tfrac{5}{2};\tfrac{1}{2},-\tfrac{1}{2})$\\\hline
$\omega^K_1+\omega^K_5$ & $(1,0,0,0,0,-1;0,0)$\\\hline
$\omega^K_2+\omega^K_4$ & $(1,1,0,0,-1,-1;0,0)$\\\hline
$\omega^K_2+2\omega^K_5$ & $(1,1,0,0,0,-2;0,0)$\\\hline
$2\omega^K_3$ & $(1,1,1,-1,-1,-1;0,0)$\\\hline
$\omega^K_3+\omega^K_4+\omega^K_5$ & $(1,1,1,0,-1,-2;0,0)$\\\hline
$\omega^K_3+3\omega^K_5$ & $(1,1,1,0,0,-3;0,0)$\\\hline
$3\omega^K_4$ & $(1,1,1,1,-2,-2;0,0)$\\\hline
$2\omega^K_4+2\omega^K_5$ & $(1,1,1,1,-1,-3;0,0)$\\\hline
$\omega^K_4+4\omega^K_5$ & $(1,1,1,1,0,-4;0,0)$\\\hline
$6\omega^K_5$ & $(1,1,1,1,1,-5;0,0)$\\\hline
$\omega^K_1+\omega^K_2+\omega^K_6$ & $(\tfrac{3}{2},\tfrac{1}{2},-\tfrac{1}{2},-\tfrac{1}{2},-\tfrac{1}{2},-\tfrac{1}{2};\tfrac{1}{2},-\tfrac{1}{2})$\\\hline
$\omega^K_1+2\omega^K_4+\omega^K_6$ & $(\tfrac{3}{2},\tfrac{1}{2},\tfrac{1}{2},\tfrac{1}{2},-\tfrac{3}{2},-\tfrac{3}{2};\tfrac{1}{2},-\tfrac{1}{2})$\\\hline
$2\omega^K_2+\omega^K_5+\omega^K_6$ & $(\tfrac{3}{2},\tfrac{3}{2},-\tfrac{1}{2},-\tfrac{1}{2},-\tfrac{1}{2},-\tfrac{3}{2};\tfrac{1}{2},-\tfrac{1}{2})$\\\hline
$2\omega^K_1+\omega^K_4$ & $(2,0,0,0,-1,-1;0,0)$\\\hline
$\omega^K_1+\omega^K_2+\omega^K_3$ & $(2,1,0,-1,-1,-1;0,0)$\\\hline
$\omega^K_1+\omega^K_3+2\omega^K_4$ & $(2,1,1,0,-2,-2;0,0)$\\\hline
$3\omega^K_2$ & $(2,2,-1,-1,-1,-1;0,0)$\\\hline
$2\omega^K_2+\omega^K_3+\omega^K_5$ & $(2,2,0,-1,-1,-2;0,0)$\\\hline
$3\omega^K_1+\omega^K_6$ & $(\tfrac{5}{2},-\tfrac{1}{2},-\tfrac{1}{2},-\tfrac{1}{2},-\tfrac{1}{2},-\tfrac{1}{2};\tfrac{1}{2},-\tfrac{1}{2})$\\\hline
$3\omega^K_1+\omega^K_3$ & $(3,0,0,-1,-1,-1;0,0)$\\\hline
$2\omega^K_1+2\omega^K_2$ & $(3,1,-1,-1,-1,-1;0,0)$\\\hline
$4\omega^K_1+\omega^K_2$ & $(4,0,-1,-1,-1,-1;0,0)$\\\hline
$6\omega^K_1$ & $(5,-1,-1,-1,-1,-1;0,0)$\\\hline
\noalign{\nobreak\vskip 3pt}
\caption*{Highest weights of $K$-types in $U$}\\
\end{longtable}\endgroup
\clearpage\begingroup\footnotesize\setlength{\tabcolsep}{5pt}
\setlength{\LTpre}{6pt}\setlength{\LTpost}{0pt}\renewcommand{\arraystretch}{1.5}
\begin{longtable}{|c|c|c|c|}\hline
\textbf{$\lambda$} & \makecell*{\textbf{Highest weight}\\\textbf{(in terms of $\omega^K_i$)}} & \textbf{Highest weight} & \textbf{$M$-support}\\\hline\endhead
$(0,0,0,0,0,0;0,0)$ & $0$ & $(0,0,0,0,0,0;0,0)\quad\star$ & $O_0$\\*\cline{2-4}
$\vphantom{0}$ & $2\omega^K_6$ & $(0,0,0,0,0,0;1,-1)\quad\star$ & $O_1$\\\hline
\noalign{\nobreak\vskip 3pt}
\caption*{Fibers meeting $\mu^{-1}(C_U^\tri)\cap F$}\\
\end{longtable}\endgroup

Every $K$-type in $\mu^{-1}(C^\tri_U)$ belongs to $F$.

\vs

%%%%%%%%%%%%%%%%%%%%%%%%%%%%%%%%%%%%%%%%%%%%%%%%%%%%%%%%%%%%%%%%%%%

\section*{Acknowledgement}

I would like to express my sincere gratitude to my supervisor Prof. Kayue Daniel WONG for his generous support and guidance throughout this research.

\vs

\section*{About the use of AI tool}

ChatGPT helped refine the language of this manuscript and write code for the computations. It also suggested ways to present several proofs more clearly. The author have reviewed and verified all of ChatGPT’s output and take sole responsibility for the content of this paper.


\begin{thebibliography}{9}


\bibitem{V1}
D.~A. Vogan, Jr., \emph{Representations of Real Reductive Lie Groups},
Progress in Mathematics, vol.~15, Birkh\"auser, Boston, MA, 1981.

\bibitem{V2}
D.~A. Vogan, Jr., \emph{Restricting real group reps to K}, MIT Lie Groups Seminar, September 11, 2024.

\bibitem{AvLTV20}
J.~Adams, M.~van Leeuwen, P.~Trapa and D.~Vogan,
{\em Unitary representations of real reductive groups}, Ast{\'erisque} \textbf{417} (2020).

\bibitem{SRV98}
S.~A. Salamanca-Riba and D.~A. Vogan, Jr.,
\textit{On the classification of unitary representations of reductive Lie groups},
Ann. of Math. \textbf{148} (1998), 1067--1133.

\bibitem{DDY20}
J. Ding, C.-P. Dong and L. Yang,
\textit{Dirac series for some real exceptional Lie groups},
J. Algebra \textbf{559} (2020), 379--407.

\bibitem{DD23}
Y.-H. Ding and C.-P. Dong,
\textit{Dirac series of $E_{7(-25)}$},
J. Algebra \textbf{614} (2023), 670--694.

\bibitem{W24}
K.~D. Wong,
\textit{On some conjectures of the unitary dual of $U(p,q)$},
Adv. Math. \textbf{442} (2024), Paper No. 109584.


\end{thebibliography}
\end{document}